\documentclass[11pt,a4paper]{article}
\usepackage{geometry}
\usepackage{amsmath}
\usepackage{amsfonts}
\usepackage{amsthm}
\usepackage{amssymb}
\usepackage{bm}
\usepackage{mathtools}
\usepackage{enumitem}
\usepackage{color}
\usepackage[usenames,dvipsnames,table]{xcolor}
\usepackage{xspace}
\usepackage{amssymb}
\usepackage[colorlinks=true,allcolors=blue]{hyperref}
\usepackage[capitalize]{cleveref}
\usepackage[toc]{appendix}
\usepackage{relsize}
\usepackage{tikz}
\usetikzlibrary{positioning,arrows.meta,calc,fit,backgrounds}

\theoremstyle{plain}
\newtheorem{thm}{Theorem}[section]
\newtheorem{lem}[thm]{Lemma}
\newtheorem{prop}[thm]{Proposition}

\theoremstyle{definition}
\newtheorem{Def}[thm]{Definition}
\newtheorem{rmk}[thm]{Remark}

\crefname{thm}{Theorem}{Theorems}
\crefname{lem}{Lemma}{Lemmata}
\crefname{prop}{Proposition}{Propositions}
\crefname{corol}{Corollary}{Corollaries}
\crefname{rmk}{Remark}{Remarks}
\crefname{Def}{Definition}{Definitions}

\numberwithin{equation}{section}

\DeclareMathOperator*{\argmax}{arg\,max}
\DeclareMathOperator{\tr}{Tr}
\newcommand{\N}{\mathbb{N}}
\newcommand{\F}{\mathbb{F}}
\newcommand{\R}{\mathbb{R}}
\newcommand{\Pp}{\mathbb{P}}
\newcommand{\E}{\mathbb{E}}

\newcommand{\Fpazo}{\mathcal{F}}

\newcommand{\Lip}{\textnormal{Lip}}

\newcommand{\Vpazo}{\mathcal{V}}
\newcommand{\Bpazo}{\mathcal{B}}
\newcommand{\Lpazo}{\mathcal{L}}
\newcommand{\licorm}[1]{\textnormal{licorm}}
\newcommand{\Licorm}[1]{\textnormal{\textbf{licorm}}}

\newcommand{\Ppazo}{\mathcal{P}}
\newcommand{\efrak}{\mathfrak{e}}

\newcommand{\Hpazo}{\mathcal{H}}
\newcommand{\Spazo}{\mathcal{S}}

\newcommand{\bH}{\mathbf{H}}
\newcommand{\bF}{\mathbf{F}}
\newcommand{\norm}[2]{ \left \lVert {#1}  \right \rVert_{#2}}
\newcommand{\module}[1]{\left \lvert {#1} \right \rvert}
\newcommand{\loc}{\mathrm{loc}}

\DeclareMathOperator{\dom}{dom}

\DeclareMathOperator{\epi}{epi}
\DeclareMathOperator{\conv}{conv}
\renewcommand{\epsilon}{\varepsilon}
\newcommand{\bx}{\mathbf{x}}
\newcommand{\by}{\mathbf{y}}
\newcommand{\bff}{\mathbf{f}}
\newcommand{\bg}{\mathbf{g}}
\newcommand{\bp}{\mathbf{p}}
\newcommand{\bq}{\mathbf{q}}
\newcommand{\bsigma}{\boldsymbol{\sigma}}
\newcommand{\bphi}{\boldsymbol{\varphi}}

\newcounter{assumptions}

\title{Lipschitz continuous near-optimal Markov policies in risk-averse stochastic control}
\author{Jules Berry\thanks{Université Paris-Saclay, CNRS, CentraleSupélec, Laboratoire des signaux et systèmes, 91190, Gif-sur-Yvette, France. Emails: {\fontfamily{cmtt}\selectfont jules.berry@centralesupelec.fr}, {\fontfamily{cmtt}\selectfont riccardo.bonalli@centralesupelec.fr}.} \and Riccardo Bonalli\footnotemark[1] \and Laurent Pfeiffer\thanks{
Unité de Mathématiques Appliquées, ENSTA, Institut Polytechnique de Paris, 91120 Palaiseau, France. Email: {\fontfamily{cmtt}\selectfont laurent.pfeiffer@ensta.fr}.}}
\date{\today}

\begin{document}
\maketitle
\begin{abstract}
 We study risk-averse stochastic optimal control problems in which the state cost is evaluated through a law-invariant coherent risk measure $\rho$ and the control effort in expectation. Optimal relaxed controls of such time-inconsistent problems can be chosen Markov in the state and the accumulated running cost, but their regularity is unknown. We show that, for every $\epsilon > 0$, there exists a feedback which is Lipschitz continuous in the state and the accumulated cost, $1/2$-H\"older continuous in time, with constants of order $O(1/\epsilon)$, and which is also $O(\epsilon)$-optimal. Importantly, this feedback is optimal for the problem in which $\rho$ is replaced by its Moreau envelope, and it is given by the gradient of a classical solution to a degenerate Hamilton--Jacobi--Bellman equation.


\end{abstract}
\tableofcontents

\section*{Introduction}
One prominent approach to risk-averse stochastic optimization consists in evaluating costs through risk measures instead of expectations. The goal is to account not only for the average cost but also for the likelihood and the severity of large losses. A typical example of risk measure is the Conditional Value-at-Risk (CVaR) at level $\beta \in (0,1)$ which, roughly speaking, is the expectation of the $(1-\beta) \cdot 100\%$ worst scenarios \cite{Rockafellar2000}. Risk measures are used for instance to determine capital requirements in finance \cite{BCBS2019} and for safety analysis in control \cite{Chapman2021}. See also the monographs \cite{R2013,SDR2021} and references therein for further details. One important class of risk measures which is broadly used in applications is that of law-invariant coherent risk measures (licorms), i.e., coherent risk measures in the sense of \cite{Artzner1999} whose value only depends on the law of their argument. For instance, the CVaR is a licorm. Yet, many other licorms play a crucial role in terms of problem modelling, such as entropic-type risk measures in finance \cite{AJ2012}.

In this paper we work with general licorms. More precisely, for a finite licorm\linebreak $\rho \colon L^1(\Omega,\Fpazo,\Pp) \to \R$ and $W$ an $n$-dimensional Brownian motion on a filtered probability space $(\Omega,\Fpazo,\F,\Pp)$, we are interested in investigating the regularity of near-optimal feedback controls of the problem
\begin{equation}\label{eq:problem_intro}
 \begin{gathered}
   \inf_u \ \rho \left(\varphi(x(T)) + \int^T_0 L(t,x(t))\, \mathrm{d}t \right) + \E \left[ \int^T_0 \psi(t,u(t))\, \mathrm{d}t \right] \\
   \text{s.t.} \quad \begin{cases}
                       \mathrm{d}x(t) = f(t,x(t),u(t))\, \mathrm{d}t + \sigma(x(t))\, \mathrm{d}W(t), \\
                       x(0) = x_0 .
                      \end{cases}
 \end{gathered}
\end{equation}
Here, the infimum is taken over $\F$-progressively measurable processes $u$ with values in a compact set $U \subset \R^m$. Here, $f \colon [0,T] \times \R^n \times U \to \R^n$ is a controlled drift, $\sigma \colon \R^n \to \R^{n \times n}$ is an uncontrolled diffusion matrix, and $\varphi \colon \R^n \to \R$, $L \colon [0,T] \times \R^n \to \R$ and $\psi \colon [0,T] \times U \to \R$ are the terminal cost, the running state cost and the running control cost, respectively. Problem \eqref{eq:problem_intro} balances the expected control effort with the state cost, which is evaluated through $\rho$ rather than in expectation. For instance, if $L$ penalizes the proximity of a drone to obstacles, the CVaR of the accumulated penalty focuses on the worst trajectories, which the expectation may neglect \cite{LBP2023}. As is customary, we also consider the weak formulation of \eqref{eq:problem_intro}, in which the probability space, the filtration and the Brownian motion are part of the control, and controls are relaxed, i.e., measure-valued \cite{Karoui1987}, in order to prove existence of solutions to \eqref{eq:problem_intro}.

Regularity, in terms of Lipschitzianity, of feedbacks matters for many reasons. Two are key for numerical implementation. First, when $\sigma$ is uniformly nondegenerate and $f$ is bounded, the stochastic differential equation
\begin{equation}\label{eq:closed_loop_intro}
 \begin{cases}
   \mathrm{d}x(t) = f\big(t,x(t),u(t,x(t),y(t))\big)\, \mathrm{d}t + \sigma(x(t))\, \mathrm{d}W(t),\\ \mathrm{d}y(t) = L(t,x(t))\, \mathrm{d}t,
 \end{cases}
\end{equation}
with a merely measurable feedback $u(t,x,y)$ is well posed in the weak sense by Girsanov's theorem. However, since no noise acts on $y$, the classical strong well-posedness results for stochastic differential equations with measurable drift and nondegenerate noise \cite{Zvonkin1974,Veretennikov1981} do not apply. Strong solvability may also be recovered if the drift is sufficiently smooth in the directions where the diffusion is degenerate \cite{V1984}, but these results do not apply either with a feedback that is merely measurable. Moreover the results available for degenerate equations of kinetic type require a H\"ormander-type condition together with H\"older or Sobolev regularity of the drift with respect to the degenerate variable \cite{C2017,FFPV2017}. We are not aware of results ensuring strong well-posedness for merely measurable feedbacks in our setting. Second, in standard stochastic control problems, regularity of the feedback helps to ensure appropriate convergence of numerical approximations. In a similar vein, a feedback which is Lipschitz continuous in $(x,y)$ and $1/2$-H\"older continuous in $t$ yields the strong order $1/2$ of the Euler--Maruyama scheme for \eqref{eq:closed_loop_intro} (see, e.g., \cite{KloedenPlaten1992}).

In standard stochastic control problems, regularity of feedbacks is obtained through the regularity of the solutions of the Hamilton--Jacobi--Bellman equation, obtained by dynamic programming.
Two major challenges hinder the analysis in the risk-averse setting. First, since $\rho$ is applied to the cost of the whole trajectory, \eqref{eq:problem_intro} is time-inconsistent and does not satisfy a dynamic programming principle in the state $x$ alone \cite{Miller2017}. This means that a solution to \eqref{eq:problem_intro} computed at the initial time $t =0$ at the initial position $x_0$ may not remain optimal at time $\tau \in (0,T)$ and position $x(\tau)$. As a consequence, optimal controls depend in general on the past of the trajectory. This dependence can be encoded through the accumulated running cost $y(t) \triangleq \int_0^t L(s,x(s))\, \mathrm{d}s$. Indeed, Isoh\"at\"al\"a and Haskell \cite{Iso2023} showed that, under mild assumptions, optimal relaxed controls to \eqref{eq:problem_intro} exist and can be chosen Markov in the extended state, i.e., given as deterministic functions of $(t,x(t),y(t))$. However, these feedbacks are a priori merely measurable, and their regularity has not been investigated. Second, we expect a loss of regularity of optimal feedbacks near terminal time due to the lack of differentiability of general licorms. We solve this issue by regularization via a Moreau envelope.

A first natural approach may consist in regularizing the measurable optimal feedback directly. However, it is not clear that the optimal measurable feedback can be constructed in practice without some form of regularization of the problem. Moreover, our approach is more informative, providing a characterization of these near-optimal feedbacks and a quantification of the trade-off between regularity and suboptimality.

\subsection*{Main results}

Through a controlled approximation of licorms, whose error can be made arbitrarily small, we aim at proving that near-optimal risk-averse controls are generalized feedbacks $u(t,x,y)$ that enjoy $t$-H\"older and $(x,y)$-Lipschitz regularity. This regularity is what enables practical numerical resolution of risk-averse optimal control problems, as previously described. Specifically, our approach relies on the Moreau envelope of $\rho$ \cite{Kouri2020}, defined for $\epsilon > 0$ by
\[
 \rho_\epsilon(X) \triangleq \inf_{Z} \left\{ \rho(X - Z) + \frac{1}{2\epsilon} \E \left[Z^2\right] \right\},
\]
which is a law-invariant convex risk measure. In \eqref{eq:problem_intro}, we replace the cost by its regularization
\begin{equation}\label{eq:problem_intro_epsilon}
 \inf_u \ \rho_\epsilon \left(\varphi(x(T)) + \int^T_0 L(t,x(t))\, \mathrm{d}t \right) + \E \left[ \int^T_0 \psi(t,u(t))\, \mathrm{d}t \right].
\end{equation}
Our main result, \cref{thm:main}, holds under assumptions \ref{h:ADD} and \ref{h:ACF} below and states that, for every $\epsilon > 0$, there exists an optimal feedback $u_\epsilon \colon [0,T] \times \R^n \times \R \to U$ for the regularized problem such that
\[
 \module{u_\epsilon(t,x,y) - u_\epsilon(t',x',y')} \leq C\left(1 + \epsilon^{-1} \right) \left(\sqrt{\module{t - t'}} + \module{x - x'} + \module{y - y'} \right)
\]
for some $C > 0$ depending only on the data of the problem. Moreover, the control $u_\epsilon(t,x_\epsilon(t),y_\epsilon(t))$ is $O(\epsilon)$-optimal for \eqref{eq:problem_intro}, with an explicit factor determined by the risk measure. Finally, the feedback is essentially given by $u_\epsilon(t,x,y) = F(t,x,\nabla_x V(t,x,y))$, where
\[
F(t,x,p) \triangleq \underset{u \in U}{\arg\max} \ \left \{f(t,x,u) \cdot p - \psi(t,u) \right \}
\]
and $V$ solves the degenerate Hamilton--Jacobi--Bellman (HJB) equation
\begin{equation}\label{eq:HJB_intro}
 \begin{cases}
  \partial_t V + \tr\left( A(x) D^2_x V \right) + \Hpazo\left( t , x , \nabla_x V \right) + L(t,x) \partial_y V = 0 \; \; \textnormal{on $(0,T) \times \R^{n+1}$}, \\
  V(T,x,y) = - \Theta_\epsilon(\varphi(x) + y),
 \end{cases}
\end{equation}
with $A(x) \triangleq \frac{1}{2} \sigma(x) \sigma^\top(x)$ and $\Hpazo(t,x,p) \triangleq \sup_{u \in U} \left \{ f(t,x,u) \cdot p - \psi(t,u) \right\}.$
Here, $\Theta_\epsilon \colon \R \to \R$ is convex, nondecreasing and Lipschitz continuous, with $\epsilon^{-1}$-Lipschitz continuous derivative. It depends on the law of the optimal terminal state $(x(T), y(T))$, so that its computation requires solving a fixed-point problem, which will not be used in this work.

The proof relies on three ingredients with the main difficulty and novelty lying in the third one.
\begin{enumerate}[label={\rm(\roman*)}, leftmargin=*]
 \item \emph{Moreau envelopes of licorms.} Extending \cite{R2013}, we derive an optimal transport representation of $\rho_\epsilon$ and show that its G\^ateaux derivative takes a feedback form, which results in the function $\Theta_\epsilon$ in the optimal control problem.
 \item \emph{A risk-averse Pontryagin maximum principle in general filtrations.} We extend the Pontryagin maximum principle (PMP) of \cite{Bonalli2023}, established for coherent risk measures and the natural filtration of the driving Brownian motion, to convex and continuous risk measures and general filtrations. The latter extension is needed because the filtration stemming from a weak control may not be generated by the driving Brownian motion. The adjoint equation then becomes a backward stochastic differential equation (BSDE) driven by $W$ and by a martingale strongly orthogonal to $W$. The PMP then allows us to express a solution to \eqref{eq:problem_intro_epsilon} in the form
 \[
    u(t) = F(t,x(t),p(t)),
 \]
 with $p$ the solution of the adjoint equation. Using a Feynman--Kac argument for the BSDE, we then identify the adjoint process $p$ with $\nabla_x V$ along optimal trajectories, where $V$ solves the HJB equation \eqref{eq:HJB_intro}.
 \item \emph{Classical solvability of a degenerate HJB equation.} We prove that \eqref{eq:HJB_intro} admits a unique classical solution, whose gradient $\nabla V$ is Lipschitz continuous in $(x,y)$ and $1/2$-H\"older continuous in $t$. Note that equation \eqref{eq:HJB_intro} is degenerate, since no diffusion acts on $y$, so that the standard theory for uniformly parabolic equations does not apply. Moreover, although \eqref{eq:HJB_intro} has Kolmogorov type structure \cite{BZ2013}, we do not assume any H\"ormander type condition. Instead, in order to obtain the desired regularity, we use a vanishing viscosity procedure. The required estimates, which are uniform in the viscosity parameter, combine Bernstein's method, used to control $\nabla_x V$ and the mixed derivatives $\nabla_x \partial_y V$, with a semiconcavity estimate and the uniform ellipticity in $x$, used to control $D^2_x V$. Schauder estimates in $(t,x)$, in which $y$ acts as a parameter, then yield the classical regularity. The smoothness of the terminal condition, provided by the Moreau envelope, is crucial here. Indeed, $V$ may fail in general to be differentiable in $y$ for every $t \in [0,T]$ as illustrated by the example preceding \cref{thm:vanishing_viscosity}.
\end{enumerate}

\subsection*{Related works}\label{sec:related}

\paragraph*{Time-inconsistent risk-averse control.} Besides the state augmentation of \cite{Iso2023}, two main approaches to \eqref{eq:problem_intro} have been developed. The first one, due to Miller and Yang \cite{Miller2017}, applies to risk measures of the form $\rho(X) = \inf_{z \in \R} \E[g(X,z)]$, which include the CVaR \cite{Rockafellar2000}. The problem is recast as a bilevel problem whose inner problem is a risk-neutral control problem. In the presence of a running cost, as in \eqref{eq:problem_intro}, this inner problem is posed on the augmented state $(x,y)$ and its HJB equation is degenerate. The authors then perturb the dynamics by an independent Brownian motion to restore uniform parabolicity. Regular near-optimal feedbacks can then be obtained for the perturbed system, but with constants depending on the perturbation. In contrast, we keep the original dynamics, regularize $\rho$ itself, and derive estimates which are uniform in the vanishing viscosity, so that our Lipschitz feedbacks are near-optimal for \eqref{eq:problem_intro}. Moreover, \cite{Miller2017} relies on the infimum structure of $\rho$ which does not hold in general for licorms. The second approach bypasses dynamic programming through first-order necessary optimality conditions in the form of risk-averse PMPs, which were obtained in \cite{Isohatala2022} for continuously Fr\'echet differentiable risk measures and in \cite{Bonalli2023} for coherent ones.\medskip

\paragraph*{Mean-field control.} By law invariance, \eqref{eq:problem_intro} can be seen as a mean-field control problem in which the law of the state only enters the terminal cost (see \cite{Carmona2018} and references therein). The probabilistic approach to such problems relies on a stochastic maximum principle, in which the terminal condition of the adjoint equation involves the derivative of the cost with respect to the measure. Since licorms are typically not differentiable, this framework does not apply directly to \eqref{eq:problem_intro}. At least formally, it does apply to the regularized problem \eqref{eq:problem_intro_epsilon}, since the Moreau envelope $\rho_\epsilon$ is differentiable with a Lipschitz continuous derivative. However, we do not use existing mean-field versions of the PMP in our analysis. Indeed, to the best of our knowledge, these are formulated on the filtration generated by the driving Brownian motion, possibly augmented with an independent initial $\sigma$-algebra \cite{CarmonaDelarue2015,Carmona2018}, whereas our optimal weak controls live on general filtrations. Moreover, the results covering nonconvex control sets require second-order differentiability with respect to the measure \cite{BuckdahnLiMa2016}, which $\rho_\epsilon$ lacks. Instead, we extend the risk-averse PMP of \cite{Bonalli2023} to convex risk measures and general filtrations; this PMP only involves the first-order derivative of $\rho_\epsilon$.

\subsection*{Organization of the paper}

\Cref{sec:licorm} is devoted to licorms and their Moreau envelopes, and \cref{sec:preliminaries} to our assumptions and to the precise statement of our main result, \cref{thm:main}. The PMP and its connection with HJB equations are discussed in \cref{sec:probAndPMP}, and the HJB equation is studied in \cref{section:hjb}. \Cref{thm:main} is proved in \cref{sec:proofMain}. Finally, \cref{section:PMP_gen} contains the proof of the PMP, and \cref{section:estimates_HJ} and \cref{section:bernstein} contain auxiliary estimates for Hamilton--Jacobi equations.

\subsection*{Notations}

\paragraph*{General notation.}
We denote by $x \cdot y = \langle x, y \rangle$ the Euclidean inner product of $x, \, y \in \R^d$, by $A : B \triangleq \tr(A^\top B)$ the Frobenius inner product of matrices $A, \, B$ of the same size, and by $\module{\cdot}$ the associated Euclidean and Frobenius norms. For $a, \, b \in \R^d$, we denote by $a \otimes b \triangleq a b^\top \in \R^{d \times d}$ their tensor product. We denote by $\Spazo(d)$ the set of $d \times d$ symmetric matrices, endowed with the usual partial order, i.e., $A \leq B$ if $B - A$ is positive semidefinite, and by $I_d$, or simply $I$, the $d \times d$ identity matrix. We write $\overline \R \triangleq [-\infty,+\infty]$, $\R_+ \triangleq [0,+\infty)$ and $a \wedge b \triangleq \min\{a,b\}$ for $a, \, b \in \R$. We denote by $B_{\R^d}(0,R)$ and $\bar B_{\R^d}(0,R)$ the open and closed balls of radius $R > 0$ centered at $0$ in $\R^d$, and by $d_{\mathcal{H}}$ the Hausdorff distance between compact subsets of a Euclidean space. We write $\norm{\cdot}{\infty}$ for the supremum norm of functions and the essential supremum norm of random variables, and $\Lip(g)$ for the Lipschitz constant of a Lipschitz continuous map $g$.

\paragraph*{Derivatives.}
For a function $g$ of $(t,x,y) \in [0,T] \times \R^n \times \R$, we write $\partial_t g$ and $\partial_y g$ for its partial derivatives with respect to $t$ and $y$, $\nabla_x g$ and $D^2_x g$ for its gradient and Hessian with respect to $x$, and $\nabla g$ and $D^2 g$ for its gradient and Hessian with respect to $(x,y)$. For a vector- or matrix-valued function $G$, we write $\partial_t G$ and $\partial_{x_i} G$ for its partial derivatives with respect to $t$ and $x_i$, $D_x G$ and $D_y G$ for its Jacobian matrices with respect to $x$ and $y$, and $D^2_x G$ for its second-order derivative with respect to $x$. For a matrix-valued function $\sigma \colon \R^n \to \R^{n \times n}$ and a matrix $q \in \R^{n \times n}$, we denote by $q : D\sigma(x) \in \R^n$ the vector with components $q : \partial_{x_i} \sigma(x)$, $1 \leq i \leq n$. Derivatives of functions of one real variable are denoted by $g'$ or $\frac{\mathrm{d}}{\mathrm{d}z} g$.

\paragraph*{Random variables, measures and convex analysis.}
For a random variable $X$, we denote by $\Pp_X$ its law, and we write $X \sim m$ whenever $\Pp_X = m$. We write $\E$, or $\E^{\Pp}$ when the probability measure needs to be specified, for the expectation, and a.s.\ for almost surely. Given a probability space $(\Omega,\Fpazo,\Pp)$, we write $L^p(\Omega) \triangleq L^p(\Omega,\Fpazo,\Pp)$ when no confusion may arise. For a convex function $g$ defined on a Banach space, we denote by $\dom(g)$, $g^*$ and $\partial g$ its domain, its Fenchel conjugate and its subdifferential, respectively. If $g \colon L^p(\Omega) \to \R$ is G\^ateaux differentiable at $X$, its G\^ateaux derivative is identified with an element $Dg(X) \in L^q(\Omega)$, so that the derivative of $g$ at $X$ in the direction $H$ is $\E[Dg(X) H]$. We denote by $\Bpazo(E)$ the Borel $\sigma$-algebra of a topological space $E$, by $\delta_u$ the Dirac mass at $u$, by $\mathrm{supp}(\mu)$ the support of a measure $\mu$, and by $\mathrm{d}t \otimes \mathrm{d}\Pp$ the product of the Lebesgue measure on $[0,T]$ and of $\Pp$.

\paragraph*{Probability measures and optimal transport.}
We denote by $\Ppazo(E)$ the set of Borel probability measures on a Polish space $E$, and by $g_\sharp \mu$ the pushforward of a measure $\mu$ through a measurable map $g$. For $p \in [1,\infty)$, $\Ppazo_p(\R)$ is the set of probability measures on $\R$ with finite moment of order $p$, endowed with the $p$-Wasserstein distance $W_p$, and $\Ppazo_\infty(\R)$ is the set of compactly supported probability measures on $\R$. For $m \in \Ppazo(\R)$ and $R \subset \Ppazo(\R)$, $\Pi(m,R)$ is the set of transport plans $\pi \in \Ppazo(\R^2)$ with first marginal $m$ and second marginal $\efrak^2_\sharp \pi \in R$, where $\efrak^2(x,y) \triangleq y$, and we write $\Pi(m,r) \triangleq \Pi(m,\{r\})$.

\paragraph*{Function spaces.}
Let $k, \, l, \, j \in \N$ and $\alpha \in (0,1)$. For subsets $E$ and $F$ of Euclidean spaces, $C^k_b(E;F)$ is the space of $F$-valued functions on $E$ which are $k$ times continuously differentiable and bounded together with their derivatives up to order $k$; we write $C_b \triangleq C^0_b$, and we omit $F$ when $F = \R$. Similarly, $C^\infty_b$ is the space of smooth functions which are bounded together with all their derivatives, $C^\infty_c$ is the space of smooth compactly supported functions, and $W^{k,\infty}$ is the Sobolev space of functions which are bounded together with their weak derivatives up to order $k$. For functions $g$ of $(t,x)$, we write $g \in L^\infty(W^{k,\infty})$ if $\norm{g}{L^\infty(W^{k,\infty})} \triangleq \sup_t \norm{g(t,\cdot)}{W^{k,\infty}} < +\infty$. For functions of $(t,x)$, $C^{k,l}$ is the space of functions that are $k$ times continuously differentiable with respect to $t$ and $l$ times with respect to $x$, and the same notation is used for functions of $(t,x,y)$, with $(x,y)$ as space variable. For functions of $(t,x,y)$, $C^{k,l,j}$ is the space of functions that are $k$ times continuously differentiable with respect to $t$, $l$ times with respect to $x$ and $j$ times with respect to $y$. In both cases, the subscript $b$ refers to the subspace of functions which are bounded together with these derivatives. We denote by $C^{\alpha/2,\alpha}$ the space of functions of $(t,x)$ which are $\alpha/2$-H\"older continuous in $t$ and $\alpha$-H\"older continuous in $x$, and by $C^{1+\alpha/2,2+\alpha}$ the parabolic H\"older space of functions $g$ of $(t,x)$ such that $\partial_t g$ and $D^2_x g$ belong to $C^{\alpha/2,\alpha}$ \cite{K1996}. The space $C^{1+\alpha/2,2+\alpha,2+\alpha}$ is defined similarly for functions of $(t,x,y)$, with $(x,y)$ as space variable. The subscript $\loc$ means that the corresponding property holds on compact subsets.

\paragraph*{Spaces of stochastic processes.}
Let $(\Omega,\Fpazo,\F,\Pp)$ be a filtered probability space and $k \in \N$. We denote by $L^2_\F([0,T] \times \Omega;\R^k)$ the space of $\R^k$-valued $\F$-progressively measurable processes $u$ such that $\E\big[\int_0^T \module{u(t)}^2 \,\mathrm{d}t\big] < +\infty$, by $L^\infty_\F([0,T] \times \Omega;\R^k)$ the space of bounded such processes, and by $L^2_{\Fpazo_T}(\Omega;\R^k)$, resp. $L^\infty_{\Fpazo_T}(\Omega;\R^k)$, the space of square integrable, resp. bounded, $\R^k$-valued $\Fpazo_T$-measurable random variables. Finally, $C^2_\F([0,T] \times \Omega;\R^k)$, resp.\ $S^2_\F([0,T] \times \Omega;\R^k)$, is the space of $\R^k$-valued $\F$-adapted processes $x$ with continuous, resp.\ c\`adl\`ag, sample paths such that $\E\big[\sup_{t \in [0,T]} \module{x(t)}^2\big] < +\infty$.

\section{Preliminaries on convex risk measures} \label{sec:licorm}

Risk measures consist of a subclass of functions mapping the space of random variables defined on some probability space $(\Omega,\Fpazo,\Pp)$ to the real line. These statistical functionals are powerful tools for modeling risk aversion in several applications. The theory of risk measures is commonly developed in the context of the following structural assumptions. Given $p \in [1,\infty)$ and a probability space $(\Omega,\Fpazo,\Pp)$, we consider the following properties of a function \linebreak $\rho \colon L^p(\Omega,\Fpazo,\Pp) \to \R$:
\begin{enumerate}[label={\rm(R\arabic*)}]
  \item \label{R_law} (Law invariance) for every $Z,\, Z' \in L^p(\Omega,\Fpazo,\Pp)$ we have $$\Pp_{Z} = \Pp_{Z'} \Longrightarrow \rho(Z) = \rho(Z');$$
  \item \label{R_convex} (Convexity) for every $Z_1, Z_2 \in L^p(\Omega,\Fpazo,\Pp)$ and $\lambda \in [0,1]$, it holds $$\rho(\lambda Z_1 + (1 - \lambda) Z_2) \le \lambda \rho(Z_1) + (1 - \lambda) \rho(Z_2);$$
  \item \label{R_monotone} (Monotonicity) for every $Z_1, Z_2 \in L^p(\Omega,\Fpazo,\Pp)$, we have $$Z_1 \le Z_2 \textnormal{ a.s. } \Longrightarrow \rho(Z_1) \le \rho(Z_2);$$
  \item \label{R_translation} (Translation invariance) for every $Z \in L^p(\Omega,\Fpazo,\Pp)$ and $\alpha \in \R$, it holds $$\rho(Z + \alpha) = \rho(Z) + \alpha;$$
  \item \label{R_homogeneous} (Positive homogeneity) for every $Z \in L^p(\Omega,\Fpazo,\Pp)$ and $\alpha > 0$, it holds $\rho(\alpha Z) = \alpha \rho(Z)$.
\end{enumerate}
By combining these axioms we can define the following classes of risk measures.
\begin{Def}[Risk measures]
Given $p \in [1,\infty)$ and a probability space $(\Omega,\Fpazo,\Pp)$, a function $\rho \colon L^p(\Omega,\Fpazo,\Pp) \to \R$ is called
\begin{enumerate}[label={\rm(\roman*)}]
 \item \emph{law-invariant} if it satisfies \ref{R_law};
 \item a \emph{convex risk measure} if it is convex, monotone and translation invariant, i.e., it satisfies \ref{R_convex}--\ref{R_translation};
 \item a \emph{coherent risk measure} if it is a positively homogeneous convex risk measure, i.e., it satisfies \ref{R_convex}--\ref{R_homogeneous};
 \item a \emph{licorm} if it is a law-invariant coherent risk measure, i.e., it satisfies \ref{R_law}--\ref{R_homogeneous}.
\end{enumerate}
\end{Def}
In particular, all the risk measures considered in this work are finite, i.e., $\dom(\rho) = L^p(\Omega,\Fpazo,\Pp)$.

\subsection{Properties of convex risk measures}

We first recall the following results.
\begin{thm}[{\cite[Theorems 6.5 and 6.8]{SDR2021}}]\label{thm:duality_convex_risk_measure}
 Let $p \in [1,\infty)$ and $\rho \colon L^p(\Omega,\Fpazo,\Pp) \to \R$ be a convex risk measure. Then the set $\mathfrak{Y} \triangleq \dom(\rho^*)$ is convex and satisfies
 \[
    \mathfrak{Y} \subset \left \{Y \in L^q(\Omega,\Fpazo,\Pp) :\, \E[Y] = 1 \textnormal{ and } Y \geq 0 \textnormal{ almost surely} \right\},
 \]
 with $1/p + 1/q = 1$, and
 \begin{equation}
    \rho(X) = \sup_{Y \in \mathfrak{Y}} \left \{ \E[XY] - \rho^*(Y) \right\}.
 \end{equation}
 Moreover, if $\rho$ is coherent, then $\rho^*$ is the indicator function of $\mathfrak{Y} = \partial \rho(0)$, which is weak-$\star$ closed, and
 \begin{equation}
  \rho(X)= \sup_{Y \in \mathfrak{Y}} \, \E[XY].
 \end{equation}
 Finally, if $\rho$ is coherent, then $\mathfrak{Y}$ is bounded in $L^q(\Omega,\Fpazo,\Pp)$.
 In particular, in this case, $\rho$ is $L_\rho$-Lipschitz continuous with $L_\rho = \sup_{Y \in \mathfrak{Y}} \norm{Y}{L^q}$.
\end{thm}

Moreover, we also have the following characterization of law-invariant convex risk measures.
\begin{thm}[{\cite[Theorem 9.4]{R2013}}]\label{thm:kusuoka}
 Let $p \in [1,\infty)$, $(\Omega, \Fpazo,\Pp)$ a nonatomic probability space, $\rho \colon L^p(\Omega,\Fpazo,\Pp) \to \R$ be a convex risk measure and $\mathfrak{Y} \triangleq \dom(\rho^*)$. Then the following are equivalent:
 \begin{enumerate}[label={\rm(\roman*)}]
  \item $\rho$ is law-invariant, i.e., satisfies \ref{R_law};
  \item \label{item:kusuoka_2} $\rho^*(Y) = \rho^*(\widetilde Y)$ whenever $\Pp_Y = \Pp_{\widetilde Y}$;
  \item \label{law_invariant_OT} we have $\rho(X) = \chi_R(\Pp_X)$, where $R \triangleq \left\{ r \in \Ppazo_q(\R) : \, \exists Y \in \mathfrak{Y} \textnormal{ s.t. } r = \Pp_Y \right\}$ and
  \[
    \chi_R(m) =  \sup_{\pi \in \Pi(m,R)} \left \{\int_{\R^2} xy \mathrm{d} \pi(x,y)- \rho^\circledast(\mathfrak{e}^2_\sharp \pi) \right\} \quad \textnormal{for all $m \in \Ppazo_p(\R)$},
  \]
  where $\rho^\circledast \colon \Ppazo_q(\R) \to \overline \R$ is defined by $\rho^\circledast(r) \triangleq \inf_{Y \sim r} \rho^*(Y)$.

 \end{enumerate}
 Moreover, if $\rho$ is a licorm, \ref{law_invariant_OT} holds with
 \[
  \chi_R(m) = \sup_{\pi \in \Pi(m,R)} \left \{\int_{\R^2} xy \mathrm{d} \pi(x,y) \right\} \quad \textnormal{for all $m \in \Ppazo_p(\R)$.}
  \]
\end{thm}

\begin{rmk}\label{rem:kusuoka}
 Notice that property \ref{item:kusuoka_2} in \cref{thm:kusuoka} implies that the set $\mathfrak{Y}$ is law-invariant since the latter is defined as the domain of $\rho^*$.
\end{rmk}

We continue by characterizing subdifferentials of convex risk measures.
\begin{prop}\label{prop:subdiff_risk_measure}
 Consider $p \in [1,\infty)$, $(\Omega, \Fpazo, \Pp)$ a nonatomic probability space, a convex risk measure $\rho \colon L^p(\Omega,\Fpazo,\Pp) \to \R$ and let $\mathfrak{Y} = \dom(\rho^*)$. Then $\partial \rho(X) \neq \varnothing$ for every $X \in L^p(\Omega,\Fpazo,\Pp)$ and
 \begin{equation}\label{eq:subdiff_1}
    \partial \rho(X) = \argmax_{Y \in \mathfrak{Y}} \left \{\E[XY] - \rho^*(Y) \right\}.
 \end{equation}
 Moreover, if $\rho$ is a licorm, then, for every $X \in L^p(\Omega)$, we have
 \begin{equation}\label{eq:subdiff_2}
    \partial \rho(X) = \argmax_{Y \in \mathfrak{Y}} \left \{\E[XY] \right\}
 \end{equation}
 and, for every $Y \in \partial \rho(X)$, there exists a nondecreasing, proper, convex and lower semi-continuous function $\Theta \colon \R \to \overline \R$, depending only on $\Pp_{(X,Y)}$, such that
 \begin{equation} \label{eq:monotony_subdiff}
Y(\omega) \in \partial \Theta(X(\omega)), \quad \text{for a.e. $\omega \in \Omega$} .
\end{equation}
In addition, if $p = 1$, the function $\Theta$ is $\Lip(\rho)$-Lipschitz continuous.
\end{prop}
\begin{proof}
  The subdifferentiability of $\rho$ on $L^p(\Omega,\Fpazo,\Pp)$, along with \eqref{eq:subdiff_1} and \eqref{eq:subdiff_2}, is proved in \cite[Theorem 6.10]{SDR2021}. For the rest of the proof, we assume that $\rho$ is a licorm, that $X \in L^p(\Omega,\Fpazo,\Pp)$ and that $Y \in \partial \rho(X)$. Denote $m = \mathbb{P}_X$, $r = \mathbb{P}_Y$, and $\bar \pi = \mathbb{P}_{(X,Y)}$. Notice that $Y \in \mathfrak{Y}$ so that $\text{supp}(r) \subseteq \R_+$. We claim that $\bar \pi$ solves the optimal transport problem
\begin{equation}\label{eq:prop_monotony_subdiff_1}
 \sup_{\pi \in \Pi(m,r)} \left\{ \int_{\R^2} xy \mathrm{d} \pi(x,y) \right\}.
\end{equation}
Indeed, using \eqref{eq:subdiff_2}, we have $\rho(X) = \E \left[XY \right]$. Moreover, using \cref{thm:kusuoka}, we deduce that
\begin{align*}
 0 & = \chi_R(m) - \rho(X) = \chi_R(m) - \E[XY] = \chi_R(m) - \int_{\R^{2}} xy \mathrm{d} \bar \pi(x,y) \\
 & \geq \int_{\R^{2}} xy\, \mathrm{d} \pi(x,y) - \int_{\R^{2}} xy \mathrm{d} \bar \pi(x,y)
\end{align*}
for all $\pi \in \Pi(m,r)$, which proves the claim. It then follows from \cite[Theorem 5.10.(ii)]{villani2009optimal} that there exists a convex function $g : \R_+ \to \R \cup \{ + \infty \}$, depending only on $\Pp_{(X,Y)}$, such that $g^*(x) + g(y)= x y$, for $\bar \pi$-a.e. $(x,y) \in \R \times \R_+$. Therefore, we have
\[
 y \in \partial g^*(x) \quad \textnormal{for $\bar \pi$-a.e. $(x,y) \in \R \times \R_+$}.
\]
The inclusion \eqref{eq:monotony_subdiff} immediately follows by setting $\Theta \triangleq g^*$. In addition, $\Theta$ is non-decreasing, as the Fenchel conjugate of a function supported in $\R_+$. Finally, if $p=1$, we have \linebreak $\norm{Y}{\infty} \leq \Lip(\rho)$, since $\rho$ is Lipschitz continuous. Therefore $\text{supp}(r) \subseteq [0,\Lip(\rho)]$ and $g$ can be taken as a function supported in $[0,\Lip(\rho)]$, which finally implies that $\Theta=g^*$ is $\Lip(\rho)$-Lipschitz. This concludes the proof.
\end{proof}

\subsection{The Moreau envelope of convex risk measures}

In the risk-averse stochastic control problem we consider in this work, the cost is evaluated through a licorm.  Yet, licorms are generally only directionally differentiable, making derivation of Lipschitz regularity of optimal feedback controls unlikely. Deriving such properties very likely must rely on upstream ``\`a la Moreau'' regularization of licorms \cite{Kouri2020}. In this section, we fix $p \in [1,2]$ and a nonatomic probability space $(\Omega,\Fpazo,\Pp)$ and write $L^p(\Omega) \triangleq L^p(\Omega,\Fpazo,\Pp)$.

For any $\varepsilon > 0$, the Moreau envelope $\rho_\epsilon \colon L^p(\Omega) \to \overline \R$ of a convex risk measure $\rho \colon L^p(\Omega) \to \R$ is defined by
\begin{equation} \label{def:moreau1}
\begin{split}
\rho_{\varepsilon}(X)  & \triangleq
\inf_{Z \in L^p(\Omega)}
\left\{
\rho(X-Z) + \frac{1}{2\varepsilon}
\E \left[ Z^2 \right] \right\}\\
& = \inf_{\widetilde{Z} \in L^p(\Omega)} \left\{ \rho(\widetilde{Z}) +
\frac{1}{2\varepsilon} \E \left[ (X-\widetilde{Z})^2 \right] \right\}.
\end{split}
\end{equation}
For the rest of this section, it will be convenient to consider the function $\Phi \colon L^p(\Omega) \rightarrow \overline \R$ defined by
\begin{equation} \label{eq:def_Phi_L2}
\Phi(Z) \triangleq
\frac{1}{2} \E \left[ Z^2 \right] , \quad Z \in L^p(\Omega),
\end{equation}
so that
\begin{equation}
\begin{split}
 \rho_\epsilon(X) & = \inf_{Z \in L^p(\Omega)} \left\{ \rho(X-Z) + \epsilon \Phi(\epsilon^{-1}Z) \right\} \\
 & = \inf_{Z \in L^p(\Omega)} \left\{ \rho(Z) + \epsilon \Phi(\epsilon^{-1}(X - Z)) \right\}.
 \end{split}
\end{equation}

\begin{lem} \label{lemma:diff_Phi}
The function $\Phi \colon L^p(\Omega) \rightarrow \overline \R $ defined by \eqref{eq:def_Phi_L2} is proper, convex and lower semi-continuous. Moreover, $\dom(\Phi) = L^2(\Omega)$ and
\begin{equation}\label{eq:Phi_subdiff}
\partial \Phi(Z)
= \begin{cases}
\begin{array}{cl}
\{ Z \} & \text{ if $Z \in L^q(\Omega)$},\\
\varnothing & \text{ otherwise,}
\end{array} \qquad Z \in L^p(\Omega),
\end{cases}
\end{equation}
where $1/p + 1/q = 1$.
\end{lem}

\begin{proof}
Clearly $\Phi$ is convex and proper with $\dom(\Phi) = L^2(\Omega)$. Let us show that $\Phi$ is lower semi-continuous. Let $(Z_n,\lambda_n)_{n \in \N} \subset \epi(\Phi)$ be such that $(Z_n,\lambda_n) \to (Z,\lambda)$ in $L^p(\Omega) \times \R$. In particular, there exists $\bar \lambda \in \R$ such that $\lambda_n \leq \bar \lambda$ for all $n \in \N$. It follows that $\norm{Z_n}{L^2}^2 = 2 \Phi(Z_n) \leq 2 \bar \lambda$ for all $n \in \N$. Therefore, up to extraction of a subsequence we have $Z_n \rightharpoonup \widetilde Z$ in $L^2(\Omega)$.  We then deduce from the weak lower semi-continuity of the $L^2$ norm that $\Phi(\widetilde Z) \leq \liminf_{n \to \infty} \Phi(Z_n) \leq \lambda$. Moreover, using Mazur's lemma \cite[Corollary 3.8]{Brezis}, there exists a sequence $\xi_n \in \conv \left\{ Z_k, \, k \geq n \right\}$ such that $\xi_n \to \tilde Z$ strongly in $L^2(\Omega)$ and, in particular, also in $L^p(\Omega)$. Since we also have $\xi_n \to Z$ in $L^p(\Omega)$, because $Z_n \to Z$ in $L^p(\Omega)$, we conclude that $\widetilde Z = Z$ and that $(Z,\lambda) \in \epi(\Phi)$. This proves that $\Phi$ is lower semi-continuous. It remains to prove \eqref{eq:Phi_subdiff}.
Take $Z \in \dom(\Phi)= L^2(\Omega)$ and $Y \in \partial \Phi(Z) \subset L^q(\Omega)$. For every $Z' \in L^2(\Omega)$ and $\delta > 0$ we have that
$$
\Phi(Z) + \delta \E \left[ ZZ' \right]
+ \frac{1}{2} \delta^2 \E \left[ (Z')^2 \right] = \Phi(Z+ \delta Z') \geq \Phi(Z) + \delta \E \left[ Y Z' \right],
$$
from which we easily deduce that $\E \left[ (Z-Y)Z' \right] \geq 0$. Replacing $Z'$ by $-Z'$, we additionally deduce that $\E \left[ (Z-Y)Z' \right]= 0$. So $Y=Z$. As a consequence, if $Z \notin L^q(\Omega)$, then $\partial \Phi(Z)= \varnothing$ and if $Z \in L^q(\Omega)$, $\partial \Phi(Z) \subseteq \{ Z \}$. In the latter case, we have $Z \in \partial \Phi(Z)$, so $\partial \Phi(Z)= \{ Z \}$. This concludes the proof.
\end{proof}
We can now state and prove the basic properties of Moreau envelopes of convex risk measures.
\begin{thm}[Basic properties of $\rho_{\varepsilon}$]
\label{thm:basic_prop_moreau}
Let $\rho \colon L^p(\Omega) \to \R$ be a convex risk measure. Then the following hold:
\begin{enumerate}[label={\rm(\roman*)}]
 \item \label{item:moreau_convex} its Moreau envelope $\rho_{\varepsilon}$ defined by \eqref{def:moreau1} is also a finite convex risk measure, i.e., $\rho_\epsilon$ satisfies \ref{R_convex}--\ref{R_translation};
 \item \label{item:moreau_existence} for any $X \in L^p(\Omega)$, there exists a unique $\overline Z \in L^2(\Omega)$ and a unique $\widetilde{Z} \in L^p(\Omega)$ such that
$$
\rho_{\varepsilon}(X)
= \rho(X- \overline Z) + \frac{1}{2\varepsilon} \E \left[ \overline Z^2 \right]
= \rho(\widetilde{Z}) + \frac{1}{2\varepsilon} \E \left[ (X-\widetilde{Z})^2 \right];
$$
\item \label{item:moreau_fenchel} we have $\rho_\epsilon^*(Y) = \rho^*(Y) + \frac{\epsilon}{2}\E\left[Y^2\right]$ for every $Y \in L^q(\Omega)$;
\item \label{item:moreau_law} if $\rho$ is law-invariant, so is $\rho_\epsilon$. Moreover, if $\rho$ is a licorm, then $\rho_\epsilon(X) = \chi_{R,\epsilon}(\Pp_X)$, where
\[
  \chi_{R,\epsilon}(m) \triangleq \sup_{\pi \in \Pi(m,R)} \left \{ \int_{\R^2} \left(xy - \frac{\epsilon}{2} y^2 \right) \mathrm{d} \pi(x,y) \right\};
\]
\item \label{item:moreau_lipschitz} if $\rho$ is a coherent risk measure, then $\rho_\epsilon$ is $\Lip(\rho)$-Lipschitz continuous. Moreover, if $\rho$ is a licorm, the mapping $\chi_{R,\epsilon}$ is $\Lip(\rho)$-Lipschitz continuous in the $p$-Wasserstein metric;
\item \label{item:moreau_estimate} for all $X \in L^p(\Omega)$, it holds that
\begin{equation}\label{eq:basic_prop_moreau_2}
\rho(X) - \frac{\varepsilon}{2} \inf_{Y \in \partial \rho(X)} \norm{Y}{L^2}^2 \leq \rho_{\varepsilon}(X) \leq \rho(X).
\end{equation}
In particular, if $\rho$ is coherent, then
$$
\rho(X) - \frac{\varepsilon \Lip(\rho)^p }{2} \leq \rho_{\varepsilon}(X) \leq \rho(X) \quad \textnormal{for all $X \in L^p(\Omega)$}.
$$
\end{enumerate}
\end{thm}

\begin{proof}
The verification that $\rho_\epsilon$ satisfies \ref{R_convex}--\ref{R_translation} is straightforward (see, e.g., \cite[Section 3.3]{Kouri2020}). Moreover, choosing $Z = 0$ in \eqref{def:moreau1}, we have $\rho_\epsilon(X) \leq \rho(X) < +\infty$ for every $X \in L^p(\Omega)$. On the other hand, for every $X \in L^p(\Omega)$ and using \cref{thm:duality_convex_risk_measure}, there exists $Y \in \mathfrak{Y}$ such that
\begin{equation}\label{eq:basic_prop_moreau_1}
\begin{split}
 \rho(X - Z) + \frac{1}{2 \epsilon} \norm{Z}{L^2}^2 & \geq \E\left[ (X-Z)Y \right] - \rho^*(Y) + \frac{1}{2\epsilon} \norm{Z}{L^2}^2 \\
 & \geq \frac{1}{4 \epsilon} \norm{Z}{L^2}^2 - \epsilon \norm{Y}{L^q}^2 - \norm{X}{L^p} \norm{Y}{L^q} - \module{\rho^*(Y)},
 \end{split}
\end{equation}
so that $\rho_\epsilon(X) > - \infty$ for all $X \in L^p(\Omega)$. Hence $\rho_\epsilon$ is finite, which proves \ref{item:moreau_convex}.

We now prove the existence of a unique minimizer. Let $X \in L^p(\Omega)$ and define \linebreak $\Psi_X \colon L^2(\Omega) \to \overline \R$ by
\[
  \Psi_X(Z) \triangleq \rho(X - Z) + \frac{1}{2\epsilon} \norm{Z}{L^2}^2,
\]
so that $\rho_\epsilon(X) = \inf_{Z \in L^2(\Omega)} \Psi_X(Z)$. Notice that $\Psi_X$ is proper, strictly convex and continuous, since $\rho$ is continuous on $L^p(\Omega)$ and $L^2(\Omega) \hookrightarrow L^p(\Omega)$. From \eqref{eq:basic_prop_moreau_1}, we deduce that $\Psi_X$ is coercive. Therefore, thanks to \cite[Theorem 2.5.1-(ii)]{zalinescu2002convex}, it admits a minimizer $\overline Z$, which is unique since $\Psi_X$ is strictly convex. It is then easy to verify that $\widetilde{Z} \triangleq X- \overline Z$ is the unique minimizer of $\rho(\cdot) + \frac{1}{2\varepsilon} \E \left[ (X- \cdot)^2 \right]$. This proves \ref{item:moreau_existence}.

Using \cite[Theorem 2.3.1-(ix)]{zalinescu2002convex}, we have $\rho_\epsilon^*(Y) = \rho^*(Y) + \frac{\epsilon}{2}\E\left[Y^2\right]$ for all $Y \in L^q(\Omega)$, which is \ref{item:moreau_fenchel}. If $\rho$ is also law-invariant, it follows from \cref{thm:kusuoka} that $\rho^*$ is also law-invariant. We deduce that $\rho_\epsilon^*$ is itself law-invariant and another application of \cref{thm:kusuoka} yields the law-invariance of $\rho_\epsilon$. In particular, if $\rho$ is a licorm, we have, using \cref{rem:kusuoka},
\begin{align*}
 \rho_\epsilon(X) & = \sup_{\widetilde X \sim \Pp_X} \rho_\epsilon(\widetilde X) =  \sup_{\widetilde X \sim \Pp_X} \sup_{Y \in L^q(\Omega)} \left\{ \E[\widetilde XY] - \rho_\epsilon^*(Y) \right\}\\
 & = \sup_{\widetilde X \sim \Pp_X} \sup_{Y \in L^q(\Omega)} \left\{ \E \left[\widetilde XY - \frac{\epsilon}{2} Y^2 \right] - \rho^*(Y) \right\} = \sup_{\widetilde X \sim \Pp_X} \sup_{Y \in \mathfrak{Y}} \left\{ \E \left[\widetilde X Y - \frac{\epsilon}{2} Y^2 \right] \right\} \\
 & = \sup_{\pi \in \Pi(\Pp_X,R)} \left\{\int_{\R^2} \left(xy - \frac{\epsilon}{2}y^2\right) \mathrm{d} \pi(x,y) \right\} = \chi_{R,\epsilon}(\Pp_X),
\end{align*}
proving \ref{item:moreau_law}.

Then, assuming that $\rho$ is a coherent risk measure, it follows from \cref{thm:duality_convex_risk_measure} that the mapping
$$
L^p(\Omega) \ni X
\mapsto \rho(X-Z) + \frac{1}{2\varepsilon} \E\left[ Z^2 \right] \in \R
$$
is $\Lip(\rho)$-Lipschitz with respect to $X$, uniformly in $Z$. Thus its infimum with respect to $Z$ is also $\Lip(\rho)$-Lipschitz continuous. In particular, if $\rho$ is a licorm, for every $m, \, m' \in \Ppazo_p(\R)$, we have
\begin{align*}
  \module{\chi_{R,\epsilon}(m) - \chi_{R,\epsilon}(m')} & = \inf_{X \sim m, \, X' \sim m'} \module{\rho_\epsilon(X) - \rho_\epsilon(X')} \leq \Lip(\rho) \left[\inf_{X \sim m, \, X' \sim m'} \norm{X - X'}{L^p} \right] \\ & = \Lip(\rho) W_p(m,m'),
\end{align*}
so that \ref{item:moreau_lipschitz} holds.
Let $Y \in \partial \rho(X)$, which belongs to $L^q(\Omega) \subset L^2(\Omega)$ since $p \leq 2$. For every $Z \in L^p(\Omega)$, we have $\rho(X - Z) \geq \rho(X) - \E[YZ]$ and, by Young's inequality, $- YZ + \frac{1}{2\epsilon} Z^2 \geq - \frac{\epsilon}{2} Y^2$, so that
\[
 \rho(X - Z) + \frac{1}{2\epsilon} \E\left[Z^2\right] \geq \rho(X) - \frac{\epsilon}{2} \norm{Y}{L^2}^2.
\]
Taking the infimum over $Z$ and then the supremum over $Y \in \partial \rho(X)$, and since we have already seen that $\rho_\epsilon(X) \leq \rho(X)$, we obtain \eqref{eq:basic_prop_moreau_2}. If, in addition, $\rho$ is coherent, then every $Y \in \partial \rho(X)$ belongs to $\mathfrak{Y}$ by \cref{prop:subdiff_risk_measure}, so that $Y \geq 0$, $\E[Y] = 1$ and $\norm{Y}{L^q} \leq \Lip(\rho)$. By interpolation between $L^1(\Omega)$ and $L^q(\Omega)$, we obtain
\[
 \norm{Y}{L^2} \leq \norm{Y}{L^1}^{1 - \frac{p}{2}} \norm{Y}{L^q}^{\frac{p}{2}} \leq \Lip(\rho)^{\frac{p}{2}},
\]
which yields the last estimate in \ref{item:moreau_estimate}.
\end{proof}

In the next theorem, we establish the G\^ateaux differentiability of $\rho_{\varepsilon}$ and obtain a feedback representation of the differential when $\rho$ is a licorm.

\begin{thm}[Differentiability properties of $\rho_{\varepsilon}$] \label{theo:diff_moreau}
Let $\rho \colon L^p(\Omega)\to \R$ be a convex risk measure and $\epsilon > 0$, the following properties hold.
\begin{enumerate}[label={\rm(\roman*)}]
\item The convex risk measure $\rho_{\varepsilon}$ is G\^ateaux differentiable on $L^p(\Omega)$.
\item For every $X_1, \, X_2 \in L^p(\Omega)$, we have
\begin{equation} \label{eq:grad_lip_moreau}
\module{\rho_{\varepsilon}(X_2) - \rho_{\varepsilon}(X_1)
- \E\left[ D\rho_{\varepsilon}(X_1)(X_2-X_1) \right] }
\leq \frac{1}{2\varepsilon}
\E \left[ (X_2-X_1)^2 \right] .
\end{equation}
\item If $\rho$ is a licorm, for every $X \in L^p(\Omega)$, there exists a continuously differentiable, non-decreasing, and convex function $\Theta_\epsilon \colon \R \to \R$ such that
$$
D \rho_{\varepsilon}(\widetilde X)(\omega) = \Theta_\epsilon'( \widetilde X(\omega)), \quad \text{for a.e. } \omega \in \Omega \textnormal{ and every $\widetilde X \sim \Pp_X$}.
$$
Moreover, we may choose $\Theta_\epsilon(0) = 0$.
Additionally, $\Theta_\epsilon'$ is $\frac{1}{\varepsilon}$-Lipschitz and, if $p=1$, $\Theta_\epsilon$ is $\Lip(\rho)$-Lipschitz continuous.
\end{enumerate}
\end{thm}

\begin{proof}
Let $X \in L^p(\Omega)$ and $\widetilde{Z}$ be the unique minimizer given in \cref{thm:basic_prop_moreau}. In particular, since $\rho_\epsilon$ is a finite convex risk measure by \cref{thm:basic_prop_moreau}-\ref{item:moreau_convex}, $\rho_\epsilon$ is continuous at $X$. Then $\widetilde{Z}$ minimizes $\rho(\cdot) + \frac{1}{\varepsilon} \Phi(X-\cdot)$, where $\Phi$ was defined in \eqref{eq:def_Phi_L2}, and we deduce from \cite[Corollary 2.4.7]{zalinescu2002convex} that
$$
\partial \rho_{\varepsilon}(X) = \partial \rho(\widetilde{Z}) \cap \epsilon^{-1} \partial \Phi(X-\widetilde{Z}) = \partial \rho(\widetilde{Z}) \cap \left \{ \epsilon^{-1}(X - \widetilde Z)\right\},
$$
where we have used \cref{lemma:diff_Phi}.
On the other hand, since $\rho_\epsilon$ is continuous at $X$, we have $\partial \rho_\epsilon(X) \neq \varnothing$, so that there exists $Y \in \partial \rho(\widetilde{Z})$ such that $Y = \epsilon^{-1}(X - \widetilde Z)$. Thus, we know that $\rho_{\varepsilon}$ is continuous at $X$ and that the sub-differential $ \partial \rho_{\varepsilon}(X)$ is a singleton. Therefore, $\rho_{\varepsilon}$ is G\^ateaux differentiable at $X$ and $D\rho_{\varepsilon}(X)=Y = \epsilon^{-1}(X - \widetilde Z)$, thanks to \cite[Corollary 2.4.10]{zalinescu2002convex}.

Moreover, if $\rho$ is coherent and law-invariant, due to \cref{prop:subdiff_risk_measure}, there exists a proper, convex, lower semi-continuous and nondecreasing function $\Theta \colon \R \to \overline \R$, which depends only on $\Pp_{(\widetilde Z, Y)}$ and is additionally $\Lip(\rho)$-Lipschitz continuous if $p=1$, such that $Y \in \partial \Theta(\widetilde{Z})$, almost surely. As a consequence, we have that $X-\widetilde{Z} \in \partial (\varepsilon \Theta)(\widetilde{Z})$ almost surely, and thus $\widetilde{Z} = \text{prox}_{\varepsilon \Theta}(X)$, where $\text{prox}_{\varepsilon \Theta}$ denotes the proximal operator of $\varepsilon \Theta$ (see \cite[Definition 12.23]{bauschke2017convex}).
We finally obtain that $Y = h(X)$,
with $\displaystyle h \triangleq \frac{1}{\varepsilon} \left( \text{Id}- \text{prox}_{\varepsilon \Theta} \right)$. We know from \cite[Proposition 12.29]{bauschke2017convex} that $h$ is $1/\varepsilon$-Lipschitz and that $h$ is the derivative of the Moreau envelope $\Theta_\epsilon \colon \R \to \R$ of $\Theta$, defined by
$$
\Theta_\epsilon(x) \triangleq \inf_{z \in \R} \left\{ \Theta(x-z) + \frac{1}{2\varepsilon} z^2 \right\}.
$$
Moreover, $\Theta_\epsilon$ is finite, convex and continuous by \cite[Proposition 12.15]{bauschke2017convex}, since $\Theta$ is proper, convex and lower semi-continuous. If $p=1$, $\Theta$ is $\Lip(\rho)$-Lipschitz, in which case $\Theta_\epsilon$ is also $\Lip(\rho)$-Lipschitz. We now prove that $D\rho_\epsilon(\widetilde X) = \Theta_\epsilon'(\widetilde X)$ for every $\widetilde X \in L^p(\Omega)$ such that $\Pp_{\widetilde X} = \Pp_X$. Up to adding a constant to $\Theta$, which does not modify $\Theta_\epsilon'$, we may assume that $\Theta_\epsilon(0) = 0$. Since $\Theta_\epsilon'(X) = Y \in \partial \rho_\epsilon(X)$, the Fenchel equality yields
\[
 \rho_\epsilon(X) + \rho_\epsilon^*(\Theta_\epsilon'(X)) = \E\left[X \Theta_\epsilon'(X)\right].
\]
Let $\widetilde X \sim \Pp_X$. Since $\Theta_\epsilon'$ is a deterministic Borel function, $(\widetilde X, \Theta_\epsilon'(\widetilde X))$ has the same law as $(X,\Theta_\epsilon'(X))$, and in particular $\Theta_\epsilon'(\widetilde X) \in L^q(\Omega)$. Moreover, $\rho_\epsilon$ and $\rho_\epsilon^*$ are law-invariant according to \cref{thm:kusuoka} and \cref{thm:basic_prop_moreau}. We deduce that
\[
 \rho_\epsilon(\widetilde X) + \rho_\epsilon^*(\Theta_\epsilon'(\widetilde X)) = \E\left[\widetilde X \Theta_\epsilon'(\widetilde X)\right],
\]
i.e., $\Theta_\epsilon'(\widetilde X) \in \partial \rho_\epsilon(\widetilde X) = \{D\rho_\epsilon(\widetilde X)\}$. Since this holds for every $\widetilde X \sim \Pp_X$, the function $\Theta_\epsilon$ may be chosen depending only on $\Pp_X$, for instance by fixing one representative $X$ of each law.

It remains to prove inequality \eqref{eq:grad_lip_moreau} (with $\rho$ not necessarily a licorm). Let us fix $X_1$ and $X_2$ in $L^p(\Omega)$. Let $\widetilde{Z}_1$ be the minimizer of Problem \eqref{def:moreau1} given in \cref{thm:basic_prop_moreau} for $X=X_1$. Let $Z_1= X_1-\widetilde{Z}_1$. Then, it holds that $D \rho_{\varepsilon}(X_1)= \frac{1}{\varepsilon} Z_1$. By defining $Z_2= Z_1+(X_2-X_1)$, we may compute
\begin{align*}
\rho_{\varepsilon}(X_2)
\leq {} & \rho(X_2-Z_2) + \frac{1}{2\varepsilon} \E\left[ Z_2^2 \right] \\
= {} & \rho(X_1-Z_1) + \frac{1}{2 \varepsilon} \E \left[
Z_1^2 + 2Z_1(Z_2-Z_1) + (Z_2- Z_1)^2
\right] \\
= {} & \rho_\epsilon(X_1) + \E \left[ D\rho_\epsilon(X_1)(X_2 - X_1) \right] + \frac{1}{2\epsilon} \E \left[(X_2- X_1)^2 \right].
\end{align*}
Since $\rho_{\varepsilon}$ is convex by \cref{thm:basic_prop_moreau}-\ref{item:moreau_convex}, we also have that
$$
\rho_{\varepsilon}(X_2) \geq \rho_{\varepsilon}(X_1) + \E\left[ D \rho_{\varepsilon} (X_1)(X_2-X_1) \right].
$$
Inequality \eqref{eq:grad_lip_moreau} immediately follows, and the theorem is proved.
\end{proof}

\section{Assumptions and statement of the main result} \label{sec:preliminaries}
We now come back to the risk-averse stochastic optimal control problem \eqref{eq:problem_intro}. In this section we state the assumptions and our main result, which is \cref{thm:main} below. Regarding the dynamics, we make the following assumptions.
\medskip

\noindent\textbf{Assumptions on Drift and Diffusion.}
\begin{enumerate}[label={\bf(ADD)},leftmargin=*]
 \item \label{h:ADD} We assume that the following hold.
\begin{enumerate}[label={\textrm{(\roman*)}},leftmargin=*,labelindent=-3em]
\item The set $U \subset \R^m$ is compact, the mapping $f \colon [0,T] \times \R^n \times U \to \R^n$ is bounded and continuous, and $\sigma \in C^3_b(\R^n;\R^{n \times n})$.

\item There exists $\sigma_{\min} > 0$ such that $\sigma_{\min}^2 I \le \sigma(x) \sigma^\top(x)$ for all $x \in \R^n$.

\item The partial derivatives $\partial_t f$, $D_x f$, $D^2_x f$ and $\partial_t D_x f$ exist and are continuous on \linebreak $[0,T] \times \R^n \times U$, and there exists $C_f > 0$ such that
\[
 \norm{\partial_t f}{\infty} + \norm{D_x f}{\infty} + \norm{D^2_x f}{\infty} + \norm{\partial_t D_x f}{\infty} \leq C_f
\]
and
\[
 \module{f(t,x,u) - f(t,x,v)} + \module{D_x f(t,x,u) - D_x f(t,x,v)} \leq C_f \module{u - v}
\]
for every $(t,x) \in [0,T] \times \R^n$ and $u, \, v \in U$.
\end{enumerate}
\end{enumerate}
Let $\mathcal{V}$ denote the set of positive Borel measures $\lambda$ on $[0,T] \times U$ whose first marginal is the Lebesgue measure over $[0,T]$ and such that $\lambda([0,T] \times U) = T$. Weak controls are classically defined through Young measures as follows \cite{Karoui1987}.

\begin{Def}[Weak controls] \label{def:weakControl}
A tuple $\mathfrak{u} \triangleq (\Omega,\Fpazo,\F \triangleq (\mathcal{F}_t)_{t \in [0,T]},\Pp,x,\lambda)$ is said to be a \textnormal{weak control} if:
\begin{enumerate}[label={\rm(\roman*)}]
    \item The tuple $(\Omega,\Fpazo,\F,\Pp)$ is a complete filtered probability space.

    \item The mapping $\lambda : \Omega \to \Vpazo$ is such that the random variable $\Omega \ni \omega \mapsto \lambda(\omega)([0,s] \times A) \in \R$ is $\Fpazo_t$-measurable for every $s \in [0,t]$, $t \in [0,T]$ and $A \in \Bpazo(U)$.

    \item The process $x : [0,T] \times \Omega \to \R^n$ is $\F$-adapted with continuous sample paths, additionally satisfying $\Pp( x(0) = x_0 ) = 1$, and such that the $\F$-adapted with continuous sample paths process
    $$
    t \in [0,T] \mapsto \phi(t,x(t)) - \phi(0,x(0)) - \int_{[0,t] \times U} \Lpazo \phi(s,x(s),u) \mathrm{d} \lambda(s,u)
    $$
    is a $(\Omega,\Fpazo,\F,\Pp)$-martingale for every $\phi \in C^{1,2}_b([0,T]\times\R^n,\R)$, where
    $$
    \Lpazo \phi(t,x,v) \triangleq \partial_t \phi(t,x) + \frac{1}{2} \tr\left(\sigma(x) \sigma^{\top}(x) D^2_x \phi(t,x) \right) +  f(t,x,v) \cdot \nabla_x \phi(t,x) .
    $$
\end{enumerate}
\end{Def}

For the rest of this work, we fix a reference nonatomic probability space $(\overline \Omega, \overline \Fpazo, \overline \Pp)$. For a finite law-invariant convex risk measure $\rho \colon L^1(\overline \Omega, \overline{\Fpazo}, \overline \Pp) \to \R$, \cref{thm:kusuoka} asserts the existence of a set $R \subset \Ppazo_\infty(\R)$ such that
\[
 \rho(Z) = \chi_R(\overline \Pp_Z) = \sup_{\pi \in \Pi(\overline \Pp_Z,R)} \left \{\int_{\R^2} xy \mathrm{d}\pi(x,y) - \rho^\circledast(\mathfrak{e}^2_\sharp \pi) \right\},
\]
for all $Z \in L^1(\overline \Omega, \overline{\Fpazo}, \overline \Pp)$.
Then, on an arbitrary probability space $(\Omega, \Fpazo,\Pp)$, we may define a version $\rho^\Pp \colon L^1(\Omega, \Fpazo,\Pp) \to \R$ of $\rho$ by
\[
  \rho^\Pp(Z) \triangleq \chi_R(\Pp_Z).
\]
The relaxed form of the optimal control problem \eqref{eq:problem_intro} then reads as follows:
{\makeatletter\tagsleft@true\makeatother
\begin{gather}\label{eq:OCP}\tag{OCP}
\begin{array}{c}
\displaystyle\underset{\mathfrak{u}}{\min} \,  \rho^{\Pp} \left( \varphi(x(T)) + \int^T_0 L(t,x(t)) \mathrm{d}t \right ) + \E^{\Pp} \left [ \int^T_0 \psi(t,u) \mathrm{d} \lambda(t,u) \right ] , \\
\textnormal{s.t.} \quad \textnormal{$\mathfrak{u} = (\Omega,\Fpazo,\F,\Pp,x,\lambda)$ is a weak control in the sense of \cref{def:weakControl},}
\end{array}
\end{gather}
}
We make the following assumptions on the cost functional.
\medskip

\noindent\textbf{Assumptions on Cost Functional.}

\begin{enumerate}[label={\bf(ACF)},leftmargin=*]

 \item \label{h:ACF} We assume that the following hold.
\begin{enumerate}[label={\rm{(\roman*)}},leftmargin=*,labelindent=-3em]
\item \label{ACF_regularity} We have $\varphi \in C^3_b(\R^n)$ and $L \in C^3_b([0,T] \times \R^n)$.

\item The function $\psi \colon [0,T] \times U \to \R$ is continuous, and $\partial_t \psi$ exists and is continuous on $[0,T] \times U$.

\item \label{ACF_bounds} \label{ACF:best_response} The drift mapping $f$ and the function $\psi$ are such that the mapping $F \colon [0,T] \times \R^{2 n} \to U$ solution to
$$
F(t,x,p) \triangleq \underset{u \in U}{\arg\max} \ \left \{f(t,x,u) \cdot p - \psi(t,u) \right \}, \quad t \in [0,T] , \quad x, \, p \in \R^n
$$
is uniquely well-defined and there exists $L_F > 0$ such that
\begin{equation}\label{eq:F_lip}
 \module{F(t,x,p) - F(t',x',p')} \leq L_F \left( (1 + \module{p}) \left(\module{t - t'} + \module{x - x'} \right) + \module{p - p'} \right)
\end{equation}
for all $t,\, t' \in [0,T]$ and $x, \, x', \, p, \, p' \in \R^n$.

\item \label{ACF:convexity} The drift mapping $f$ and the function $\psi$ are such that the following sets are convex:
$$
\left\{ \left( \begin{array}{c}
    f(t,x,u) \\
    \psi(t,u) + \gamma
\end{array} \right) : \ u \in U , \ \gamma \ge 0 \right\} , \quad t \in [0,T] , \quad x \in \R^n .
$$
\end{enumerate}
\end{enumerate}

\begin{rmk}
 Assumptions \ref{h:ACF}-\ref{ACF:best_response} and \ref{h:ACF}-\ref{ACF:convexity} are standard in optimal control and hold under mild conditions. For instance, \ref{h:ACF}-\ref{ACF:best_response} and \ref{h:ACF}-\ref{ACF:convexity} hold true if $U$ is convex, $f$ is control-affine, i.e., $f(t,x,u) = f_0(t,x) + f_1(t,x) u$ with $f_0$, $f_1$ smooth, bounded and with bounded derivatives, and $\psi$ is smooth with $\partial_t \nabla_u \psi$ bounded and such that $\psi(t,\cdot)$ is $\lambda$-strongly convex for some $\lambda > 0$ independent of $t$.
\end{rmk}

The following result states that there exists at least one solution to \eqref{eq:OCP} and that, for every such solution, the corresponding Young measure $\lambda$ is realized by a progressively measurable control.
\begin{prop}\label{prop:sol_OCP}
 Let $\rho \colon L^1(\overline{\Omega}, \overline \Fpazo, \overline \Pp) \to \R$ be a finite law-invariant convex risk measure. Assume that \ref{h:ADD} and \ref{h:ACF} hold and that the function $\chi_R \colon \Ppazo_1(\R) \to \R$ given in \cref{thm:kusuoka} is continuous for the $1$-Wasserstein metric. Then there exists a weak control $\widehat{\mathfrak{u}} = (\widehat \Omega, \widehat \Fpazo, \widehat \F, \widehat \Pp,\widehat x, \widehat \lambda)$ such that
 \[
  \textnormal{val(OCP)} = \rho^{\widehat \Pp} \left ( \varphi(\widehat x(T)) + \int^T_0 L(t, \widehat x(t)) \mathrm{d}t \right ) + \E^{\widehat \Pp} \left [ \int^T_0 \psi(t,u) \mathrm{d} \widehat \lambda(t,u) \right ].
 \]
 Moreover, for every such optimal weak control $\widehat{\mathfrak{u}}$, there exists an $\widehat \F$-progressively measurable process $\widehat u \colon [0,T] \times \widehat \Omega \to U$ and an $n$-dimensional $\widehat \F$-Brownian motion $W$ such that
 \begin{equation}\label{eq:sol_OCP_1}
  \widehat x(t) = x_0 + \int_0^t f(s,\widehat x(s), \widehat u(s)) \mathrm{d}s + \int_0^t \sigma(\widehat x(s)) \mathrm{d}W(s)
 \end{equation}
 and
 \begin{equation}\label{eq:sol_OCP_2}
    \textnormal{val}(\textnormal{OCP}) = \rho^{\widehat \Pp} \left ( \varphi(\widehat x(T)) + \int^T_0 L(t, \widehat x(t)) \mathrm{d}t \right ) + \E^{\widehat \Pp} \left [ \int^T_0 \psi(t,\widehat u(t)) \mathrm{d}t \right ].
 \end{equation}
\end{prop}
\begin{proof}
 The existence of an optimal weak control $\widehat{\mathfrak{u}}$ is proved in \cite[Theorem 3.5]{Iso2023}. We now prove \eqref{eq:sol_OCP_1} and \eqref{eq:sol_OCP_2}. Using the disintegration theorem \cite[Theorem 5.3.1]{AGS2008}, there exists a function $\widehat \mu \colon \Bpazo(U) \times [0,T] \times \widehat \Omega \to \R_+$ such that
 \begin{align*}
  & \Bpazo(U) \ni A \mapsto \widehat \mu(A \vert t,\omega) \in \R_+ \textnormal{ is a probability measure for every $(t,\omega) \in [0,T] \times \widehat \Omega$,} \\
  & [0,T] \times \widehat \Omega \ni (t,\omega) \mapsto \widehat \mu(A \vert t,\omega) \in \R_+ \textnormal{ is an $\widehat \F$-progressively measurable process}
 \end{align*}
 and
 \[
  \int_{[0,T] \times U} h(t,u) \mathrm{d}\widehat \lambda(\omega)(t,u) =  \int_0^T \int_U h(t,u) \mathrm{d} \widehat \mu(u \vert t,\omega) \mathrm{d}t \quad \widehat \Pp \textnormal{-a.s.}
 \]
 for every $h \in C_b([0,T] \times U)$.
 Define the set-valued mapping $\Phi \colon [0,T] \times \widehat \Omega \rightrightarrows U$ by
 \[
  \Phi(t,\omega) \triangleq \left \{ \bar u \in U : \, \begin{array}{c} f(t,\widehat x(t,\omega), \bar u) = \int_{U} f(t,\widehat x(t,\omega), u) \mathrm{d} \widehat \mu(u \vert t,\omega) \\ \psi(t,\bar u) \leq  \int_{U} \psi(t,u) \mathrm{d} \widehat \mu(u \vert t,\omega) \end{array} \right\}.
 \]
 Using \ref{h:ADD} and \ref{h:ACF}, we deduce that $\Phi(t,\omega)$ is non-empty and closed for every $(t,\omega) \in [0,T] \times \widehat \Omega$. Indeed, the point
\[
 \left(\int_U f(t,\widehat x(t,\omega),u) \mathrm{d}\widehat\mu(u \vert t,\omega), \int_U \psi(t,u) \mathrm{d}\widehat\mu(u \vert t,\omega)\right)
\]
belongs to the closed convex hull of $\{(f(t,\widehat x(t,\omega),u), \psi(t,u)) : u \in U\}$, hence to the set in \ref{h:ACF}-\ref{ACF:convexity}, which is convex and closed since $U$ is compact. Moreover, using \cite[Theorem 8.2.9]{AF1990}, we also have that $\Phi$ is an $\widehat \F$-progressively measurable set-valued mapping. It then follows from the Kuratowski and Ryll-Nardzewski measurable selection theorem \cite[Theorem 8.3.1]{AF1990} that there exists an $\widehat \F$-progressively measurable selection $\widehat u \colon [0,T] \times \widehat \Omega \to U$ in $\Phi$. By construction, we obtain that
\begin{equation}\label{eq:sol_OCP_3}
\begin{split}
 & \rho^{\widehat \Pp} \left ( \varphi(\widehat x(T)) + \int^T_0 L(t, \widehat x(t)) \mathrm{d}t \right ) + \E^{\widehat \Pp} \left [ \int^T_0 \psi(t,\widehat u(t)) \mathrm{d}t \right ]\\
 & \leq \rho^{\widehat \Pp} \left ( \varphi(\widehat x(T)) + \int^T_0 L(t, \widehat x(t)) \mathrm{d}t \right ) + \E^{\widehat \Pp} \left [\int_{[0,T] \times U} \psi(t,u) \mathrm{d} \widehat \lambda(t,u) \right ] = \textnormal{val}(\textnormal{OCP})
 \end{split}
\end{equation}
and that the process $M_\phi \colon [0,T] \times \Omega \to \R$ defined by
\begin{align*}
 M_\phi(t) & \triangleq \phi(t,\widehat x(t)) - \phi(0,\widehat x(0)) \\
 & \quad - \int_0^t \left(\partial_t \phi(s, \widehat x(s)) + \frac{1}{2} \tr\left(\sigma(\widehat x(s)) \sigma^\top(\widehat x(s)) D^2 \phi(s,\widehat x(s))\right) \right) \mathrm{d}s \\
 & \quad  - \int_0^t f(s,\widehat x(s), \widehat u(s)) \cdot \nabla \phi(s,\widehat x(s)) \mathrm{d}s
\end{align*}
is a $(\widehat \Omega, \widehat \Fpazo, \widehat \F, \widehat \Pp)$-martingale for every $\phi \in C^{1,2}_b([0,T]\times\R^n,\R)$. In particular, $$\widehat{\mathfrak{u}} \triangleq (\widehat \Omega, \widehat \Fpazo, \widehat \F, \widehat \Pp, \widehat x, \delta_{\widehat u(t)} \mathrm{d}t)$$ is an admissible weak control, so that the reverse inequality in \eqref{eq:sol_OCP_3} also holds, which proves \eqref{eq:sol_OCP_2}. Finally, using \ref{h:ADD}, we conclude from \cite[Theorem 4.5.1]{SV2006} that there exists an $n$-dimensional $\widehat \F$-Brownian motion $W$ such that \eqref{eq:sol_OCP_1} holds.
\end{proof}

Actually, in \cite[Theorem 3.3]{Iso2023}, it was proved that the optimal Young measure $\widehat \lambda$ in \cref{prop:sol_OCP} admits a feedback representation, in the sense that there exists a measure valued mapping $\widehat \mu \colon [0,T] \times \R^n \times \R \to \Ppazo(U)$ such that
\[
 \textnormal{val}(\textnormal{OCP}) = \rho^{\widehat \Pp} \left ( \varphi(\widehat x(T)) + \widehat y(T) \right ) + \E^{\widehat \Pp} \left [ \int^T_0 \int_{U} \psi(t,u) \mathrm{d} \widehat \mu(t,\widehat x(t), \widehat y(t))(u) \mathrm{d}t\right ],
\]
where $\widehat y(t) = \int_0^t L(s,\widehat x(s))\mathrm{d}s$ and
\begin{align*}
 M_\phi(t) & \triangleq \phi(t,\widehat x(t)) - \phi(0,\widehat x(0)) \\
 & \quad - \int_0^t \left(\partial_t \phi(s, \widehat x(s)) + \frac{1}{2} \tr\left(\sigma(\widehat x(s)) \sigma^\top(\widehat x(s)) D^2 \phi(s,\widehat x(s))\right) \right) \mathrm{d}s \\
 & \quad - \int_0^t\int_{U} f(s,\widehat x(s), u) \cdot \nabla \phi(s,\widehat x(s)) \mathrm{d} \widehat \mu(s,\widehat x(s), \widehat y(s))(u) \mathrm{d}s
\end{align*}
is a $(\widehat \Omega, \widehat \Fpazo, \widehat \F, \widehat \Pp)$-martingale for every $\phi \in C^{1,2}_b([0,T]\times\R^n,\R)$.
By a straightforward adaptation of the proof of \cref{prop:sol_OCP}, we can then deduce that the optimal control process $\widehat u$ also admits a feedback representation $\widehat u(t) = \widehat v(t,\widehat x(t), \widehat y(t))$ for some Borelian function $\widehat v \colon [0,T] \times \R^n \times \R \to U$.
Regularity of optimal feedback controls in terms of global Lipschitz continuity with respect to the state variables is an important property in optimal control, in particular for stability and numerical approximations. However, the lack of regularity of general risk measures $\rho$ makes such global regularity estimates on $\widehat v$ unlikely. Instead, for $\epsilon > 0$ and $\rho_\epsilon$ the Moreau envelope of $\rho$ defined in \eqref{def:moreau1}, which is law-invariant by \cref{thm:basic_prop_moreau}, we define its version on an arbitrary probability space $(\Omega,\Fpazo,\Pp)$ by $\rho_\epsilon^\Pp(Z) \triangleq \rho_\epsilon(\overline Z)$, where $\overline Z \in L^1(\overline \Omega, \overline \Fpazo, \overline \Pp)$ is any random variable such that $\overline \Pp_{\overline Z} = \Pp_Z$, which exists since $(\overline \Omega, \overline \Fpazo, \overline \Pp)$ is nonatomic. In particular, if $\rho$ is a licorm, then $\rho_\epsilon^\Pp(Z) = \chi_{R,\epsilon}(\Pp_Z)$. We are going to consider the regularized problem
{\makeatletter\tagsleft@true\makeatother
\begin{gather}\label{OCP_epsilon}\tag{$\textnormal{OCP}_\epsilon$}
\begin{array}{c}
\displaystyle\underset{\mathfrak{u}}{\min} \, \rho_{\epsilon}^{\Pp} \left ( \varphi(x(T)) + \int^T_0 L(t,x(t)) \mathrm{d}t \right ) + \E^{\Pp} \left[ \int_{[0,T] \times U} \psi(t,u) \mathrm{d} \lambda(t,u) \right] , \\
\textnormal{s.t.} \quad \textnormal{$\mathfrak{u} = (\Omega,\Fpazo,\F,\Pp,x,\lambda)$ is a weak control as in Definition \ref{def:weakControl}.}
\end{array}
\end{gather}
}
Our main result below is that solutions to \eqref{OCP_epsilon} are given by Lipschitz continuous feedback controls that are also approximately optimal for \eqref{eq:OCP}. Its proof is postponed to \cref{sec:proofMain}.

\begin{thm}[Main result]\label{thm:main}
 Assume \ref{h:ADD}--\ref{h:ACF} and let $\rho \colon L^1(\overline \Omega, \overline \Fpazo, \overline{\Pp}) \to \R$ be a finite licorm. Then, for every $\epsilon > 0$, there exists a solution $ \mathfrak{u}_\epsilon = (\Omega_\epsilon, \Fpazo_\epsilon, \F_\epsilon,\Pp_\epsilon, x_\epsilon, \lambda_\epsilon)$ to $\eqref{OCP_epsilon}$. Moreover, for every such solution, the following hold:
 \begin{enumerate}[label={\rm(\roman*)}]
  \item\label{item:main_1} there exist a Borelian function $u_\epsilon \colon[0,T] \times \R^n \times \R \to U$ and a $(\Omega_\epsilon, \Fpazo_\epsilon, \F_\epsilon,\Pp_\epsilon)$-Brownian motion $W_\epsilon$ such that
 \begin{equation*}
  \begin{cases}
    \mathrm{d} x_\epsilon(t) = f(t,x_\epsilon(t),u_\epsilon(t,x_\epsilon(t),y_\epsilon(t))) \mathrm{d}t + \sigma(x_\epsilon(t)) \mathrm{d}W_\epsilon(t), \\
    \mathrm{d} y_\epsilon(t) = L(t,x_\epsilon(t)) \mathrm{d}t,\\
    x_\epsilon(0) = x_0, \, y_\epsilon(0) = 0
  \end{cases}
 \end{equation*}
 and
 \begin{gather*}
  \textnormal{val}(\textnormal{OCP}_\epsilon) = \rho_\epsilon^{\Pp_\epsilon} \left( \varphi(x_\epsilon(T)) + y_\epsilon(T) \right) + \E^{\Pp_\epsilon} \left[\int_0^T \psi(t,u_\epsilon(t,x_\epsilon(t),y_\epsilon(t)))\, \mathrm{d}t \right], \\
  \rho^{\Pp_\epsilon} \left(\varphi(x_\epsilon(T)) + y_\epsilon(T) \right) + \E^{\Pp_\epsilon} \left[\int_0^T \psi(t,u_\epsilon(t, x_\epsilon(t), y_\epsilon(t)))\, \mathrm{d}t \right] \leq \textnormal{val}(\textnormal{OCP}) + \frac{\epsilon \Lip(\rho)}{2}.
\end{gather*}
\item\label{item:main_2} there exists a function $\Theta_\epsilon \colon \R \to \R$, depending only on the law of $(x_\epsilon(T),y_\epsilon(T))$, with \linebreak $\Theta_\epsilon(0) = 0$ and which is convex, nondecreasing, $\Lip(\rho)$-Lipschitz and continuously differentiable, with $\epsilon^{-1}$-Lipschitz continuous derivative $\Theta_\epsilon'$, and such that
\[
 u_\epsilon(t,x,y) = F(t,x,\nabla_x V(t,x,y)),
\]
where $V \in C^{1,2,1}((0,T)\times \R^n \times \R) \cap C_b^{0,1,1}([0,T] \times \R^n \times \R)$ satisfies
\[
 \begin{cases}
 \begin{aligned}
\partial_t V(t,x,y) & + \frac{1}{2} \tr\left( \sigma(x) \sigma(x)^\top D^2_x V(t,x,y) \right) \\
& \qquad \qquad  + \Hpazo \left( t , x , \nabla_x V(t,x,y) \right) + L(t,x) \partial_y V(t,x,y)  = 0 ,
\end{aligned}\\
V(T,x,y) = - \Theta_\epsilon(\varphi(x) + y)
\end{cases}
\]
for every $t \in (0,T)$ and $(x,y) \in \R^n \times [-T \norm{L}{\infty}, T \norm{L}{\infty}]$, with
\begin{gather*}
 \Hpazo(t,x,p) \triangleq \sup_{u \in U} \left\{f(t,x,u) \cdot p - \psi(t,u) \right\};
\end{gather*}
\item\label{item:main_3} there exists $C > 0$ such that
 \begin{equation*}
  \module{u_\epsilon(t,x,y) - u_\epsilon(t',x',y')} \leq C\left(1 + \epsilon^{-1}\right) \left(\sqrt{\module{t - t'}} + \module{x - x'} + \module{y - y'} \right)
\end{equation*}
for all $t, \, t' \in [0,T],  x, \, x' \in \R^n$ and  $y, \, y' \in \R$;
\item\label{item:main_4} for every filtered probability space $(\widehat \Omega, \widehat \Fpazo, \widehat \F, \widehat \Pp)$ and every $(\widehat \Omega, \widehat \Fpazo, \widehat \F, \widehat \Pp)$-Brownian motion $  \widehat W$, there exists a unique strong solution to
 \begin{equation}\label{eq:main_SDE}
  \begin{cases}
    \mathrm{d} \widehat x_\epsilon(t) = f(t,\widehat x_\epsilon(t),u_\epsilon(t, \widehat x_\epsilon(t), \widehat y_\epsilon(t))) \mathrm{d}t + \sigma( \widehat x_\epsilon(t)) \mathrm{d}\widehat W(t), \\
    \mathrm{d} \widehat y_\epsilon(t) = L(t, \widehat x_\epsilon(t)) \mathrm{d}t,\\
    \widehat x_\epsilon(0) = x_0, \, \widehat y_\epsilon(0) = 0
   \end{cases}
  \end{equation}
  and we have
  \begin{gather*}
  \textnormal{val}(\textnormal{OCP}_\epsilon) = \rho_\epsilon^{\widehat \Pp} \left( \varphi(\widehat x_\epsilon(T)) + \widehat y_\epsilon(T) \right) + \E^{\widehat \Pp} \left[\int_0^T \psi(t,u_\epsilon(t,\widehat x_\epsilon(t), \widehat y_\epsilon(t)))\, \mathrm{d}t \right], \\
  \rho^{\widehat \Pp} \left(\varphi( \widehat x_\epsilon(T)) + \widehat y_\epsilon(T) \right) + \E^{\widehat \Pp} \left[\int_0^T \psi(t,u_\epsilon(t, \widehat x_\epsilon(t), \widehat y_\epsilon(t)))\, \mathrm{d}t \right] \leq \textnormal{val}(\textnormal{OCP}) + \frac{\epsilon \Lip(\rho)}{2}.
\end{gather*}
 \end{enumerate}
\end{thm}

\section{Risk-averse PMP and HJB equation} \label{sec:probAndPMP}

In this section, we prove necessary optimality conditions in the form of a risk-averse Pontryagin maximum principle and relate the associated adjoint state variable with a degenerate Hamilton--Jacobi--Bellman equation.
For a finite licorm $\rho \colon L^1(\overline \Omega, \overline \Fpazo, \overline{\Pp}) \to \R$, from \cref{thm:basic_prop_moreau}, we know that its Moreau envelope $\rho_\epsilon \colon L^1(\overline \Omega, \overline \Fpazo, \overline{\Pp}) \to \R$, defined in \eqref{def:moreau1}, is a $\Lip(\rho)$-Lipschitz continuous finite convex risk measure. It then follows from \cref{prop:sol_OCP} that \eqref{OCP_epsilon} admits a solution \linebreak $ \mathfrak{u}_\epsilon = (\Omega, \Fpazo, \F,\Pp, x_\epsilon, \lambda_\epsilon)$ and a process $u_\epsilon \in L^2_{\F}([0,T] \times \Omega,U)$ such that we may essentially select $\lambda_{\varepsilon} = \delta_{u_{\varepsilon}(t)} dt$. In summary, any weak solution to \eqref{OCP_epsilon} induces a solution to the following Strong relaxed Optimal Control Problem in the corresponding probability space
{\makeatletter\tagsleft@true\makeatother
\begin{gather}\label{eq:SOCP_epsilon}\tag{$\textnormal{SOCP}_\epsilon$}
\begin{array}{c}
\underset{u \in L^2_{\F}([0,T] \times \Omega,U)}{\min} \ \rho_{\varepsilon}^\Pp \left( \varphi(x(T)) + y(T) \right) + \E^\Pp \left[ \int^T_0 \psi(t,u(t)) \mathrm{d} t \right] , \\
\textnormal{s.t.} \begin{cases}
\mathrm{d} x(t) = f(t,x(t),u(t)) \mathrm{d}t + \sigma(x(t)) \mathrm{d} W_t , \\
\mathrm{d} y(t) = L(t,x(t)) \mathrm{d}t , \\
x(0) = x_0, \, y(0) = 0 .
\end{cases}
\end{array}
\end{gather}
}
where the Brownian motion $W$ also stems from \cref{prop:sol_OCP} (clearly, $(\Omega,\Fpazo,\F,\Pp,W)$ depends on $\varepsilon$, but we dropped the subscript to avoid overly charged notation). Up to replacing $\F$ by its usual augmentation, we may assume that $\F$ satisfies the usual conditions.

\subsection{Risk-averse Pontryagin Maximum Principle}
We are going to prove \cref{thm:main} by building a Lipschitz-continuous feedback solution to \eqref{eq:SOCP_epsilon}.
This construction will leverage the extension of the risk-averse Pontryagin Maximum Principle (PMP) of \cite{Bonalli2023} proved in \cref{section:PMP_gen}.
In order to state the PMP for the regularized problem \eqref{eq:SOCP_epsilon}, we define the Hamiltonian $H \colon [0,T] \times \R^n \times \R \times U \times \R^n \times \R \times \R^{n \times n} \to \R$ by
$$
H(t,x,y,u,p_x,p_y,q_x) \triangleq f(t,x,u) \cdot p_x + L(t,x) p_y + q_x : \sigma(x) - \psi(t,u).
$$

\begin{thm}[Risk-averse PMP for \eqref{eq:SOCP_epsilon}] \label{thm:PMP}
Assume \ref{h:ADD} and \ref{h:ACF} and let $(x,y,u) \in C^2_{\F}([0,T] \times \Omega,\R^{n + 1}) \times L^2_{\F}([0,T] \times \Omega,U)$ denote an optimal trajectory-control tuple for \eqref{eq:SOCP_epsilon}. Then the following properties hold:
\begin{enumerate}[label={\rm(\roman*)}]
\item\label{item:PMP_1} there exists a function $\Theta_\epsilon \colon \R \to \R$ with $\Theta_\epsilon(0) = 0$, that is convex, nondecreasing, $\Lip(\rho)$-Lipschitz and continuously differentiable, with $\epsilon^{-1}$-Lipschitz continuous derivative $\Theta_\epsilon'$, and such that
 \[
  D\rho_\epsilon^\Pp(\varphi(x(T)) + y(T)) = \Theta_\epsilon'(\varphi(x(T)) + y(T)) \quad \textnormal{almost surely;}
 \]
\item\label{item:PMP_2} there exist  a tuple of stochastic processes $$((p_x,p_y),(q_x,q_y)) \in S^2_{\F}([0,T] \times \Omega,\R^{n+1}) \times L^2_{\F}([0,T] \times \Omega,\R^{n \times n} \times \R^n)$$  and  square integrable martingales $N_x, \, N_y$ with $N_x(0) = 0$, $N_y(0) = 0$, which are strongly orthogonal to $W$, solving the adjoint BSDE
\begin{equation} \label{eq:AdjointSDE}
\begin{cases}
\mathrm{d} p_x(t) = -\partial_x H(t,x(t),y(t),u(t),p_x(t),p_y(t),q_x(t)) \mathrm{d}t + q_x(t) \mathrm{d} W_t + \mathrm{d}N_x(t),\\
\mathrm{d} p_y(t) = q_y(t) \mathrm{d} W_t + \mathrm{d}N_y(t), \\
p_x(T) = - \Theta_\epsilon'(\varphi(x(T)) + y(T)) \nabla_x \varphi(x(T)), \\ p_y(T) = - \Theta_\epsilon'(\varphi(x(T)) + y(T));
\end{cases}
\end{equation}
\item\label{item:PMP_3} the optimal control process $u$ satisfies a.e. in $[0,T] \times \Omega$ the maximization condition:
$$
H(t,x(t),y(t),u(t),p_x(t),p_y(t),q_x(t)) = \max_{u \in U} \ H(t,x(t),y(t),u,p_x(t),p_y(t),q_x(t)).
$$
\end{enumerate}
\end{thm}

\begin{proof}
First, using the definition of $\chi_{R,\epsilon}$, it is straightforward to check that $\rho_\epsilon^\Pp$ is a convex risk measure on $L^1(\Omega,\Fpazo,\Pp)$ that is $\Lip(\rho)$-Lipschitz continuous.
Set $Z \triangleq \varphi(x(T)) + y(T)$. Since $(\overline \Omega, \overline \Fpazo, \overline \Pp)$ is nonatomic, there exists $\overline{Z} \in L^1(\overline \Omega, \overline \Fpazo, \overline \Pp)$ such that $\Pp_Z = \overline \Pp_{\overline Z}$ and, by definition, $\rho_\epsilon^\Pp(Z) = \rho_\epsilon(\overline Z)$. From \cref{theo:diff_moreau}, we know that there exists a function $\Theta_\epsilon \colon \R \to \R$ with $\Theta_\epsilon(0) = 0$, that is convex, nondecreasing, $\Lip(\rho)$-Lipschitz and continuously differentiable, with $\epsilon^{-1}$-Lipschitz continuous derivative $\Theta_\epsilon'$, and such that $D\rho_\epsilon(\overline Z) = \Theta_\epsilon'(\overline Z)$. Then, for any $Q \in L^1(\Omega,\Fpazo,\Pp)$, since $(\overline\Omega,\overline\Fpazo,\overline\Pp)$ is nonatomic, there exists $(\overline Z_Q,\overline Q) \in L^1(\overline\Omega,\overline\Fpazo,\overline\Pp;\R^2)$ such that $\overline\Pp_{(\overline Z_Q,\overline Q)} = \Pp_{(Z,Q)}$. Since $\overline Z_Q$ has the same law as $Z$, we have $D\rho_\epsilon(\overline Z_Q) = \Theta_\epsilon'(\overline Z_Q)$. Therefore, for $\tau > 0$, we have
\begin{align*}
 \module{\rho_\epsilon^\Pp(Z + \tau Q) - \rho_\epsilon^\Pp(Z) - \tau \E\left[\Theta_\epsilon'(Z)Q \right]} & = \module{\rho_\epsilon(\overline Z_Q + \tau \overline Q) - \rho_\epsilon(\overline Z_Q) - \tau \E\left[\Theta_\epsilon'(\overline Z_Q) \overline Q \right]} \\
 & = \module{\rho_\epsilon(\overline Z_Q + \tau \overline Q) - \rho_\epsilon(\overline Z_Q) - \tau \E\left[D\rho_\epsilon(\overline Z_Q) \overline Q \right]} \\
 & = o(\tau),
\end{align*}
so that $\rho_\epsilon^\Pp$ is Gâteaux differentiable at $Z$ and $D\rho_\epsilon^{\Pp}(Z) = \Theta_\epsilon'(Z)$. In particular $\partial \rho_\epsilon^{\Pp}(Z) = \left\{ \Theta_\epsilon'(Z) \right\}$ according to \cite[Corollary 2.4.10]{zalinescu2002convex}.
 We may then apply \cref{thm:PMP_gen} to $\rho^\Pp_\epsilon$ to obtain \ref{item:PMP_2} and \ref{item:PMP_3}.
 \end{proof}

\subsection{Connection with Hamilton--Jacobi--Bellman equations}
\label{section:link_hjb}
Fix $\varepsilon > 0$ and let $(x_\epsilon,y_\epsilon,u_\epsilon) \in C^2_{\F}([0,T] \times \Omega,\R^{n + 1}) \times L^2_{\F}([0,T] \times \Omega,U)$ denote an optimal trajectory-control tuple for \eqref{eq:SOCP_epsilon}. Thanks to Theorem \ref{thm:PMP}, we know there exist pairs of stochastic processes $(p_x,p_y) \in S^2_{\F}([0,T] \times \Omega,\R^{n+1})$ and $(q_x,q_y) \in L^2_{\F}([0,T] \times \Omega,\R^{n \times n} \times \R^n)$ and square integrable martingales $N_x$, $N_y$ strongly orthogonal to $W$ satisfying the adjoint backward SDEs \eqref{eq:AdjointSDE}. Moreover, thanks to \ref{h:ACF}, the maximization condition of Theorem \ref{thm:PMP} yields that
\begin{equation}\label{eq:representation}
u_\epsilon(t) = F(t,x_\epsilon(t),p_x(t)) , \quad \textnormal{a.e. in} \ \ [0,T] ,
\end{equation}
with $F : [0,T] \times \R^{n} \times \R^n \to U$ locally Lipschitz continuous according to \eqref{eq:F_lip}.
The main idea now consists in leveraging Feynman--Kac-type formulas to show that the multiplier $p_x(t)$ stemming from the risk-averse PMP may be expressed as a deterministic function of $x_\epsilon(t)$ and $y_\epsilon(t)$, which allows us to conclude. For this, we introduce the following degenerate Hamilton--Jacobi--Bellman (HJB) equation:
\begin{equation}\label{eq:risk_averse_hjb}
\begin{cases}
\begin{aligned}
\partial_t V(t,x,y) & + \frac{1}{2} \tr\left( \sigma(x) \sigma(x)^\top D^2_x V(t,x,y) \right) \\
& \qquad \qquad + \Hpazo\left( t , x , \nabla_x V(t,x,y) \right) + L(t,x) \partial_y V (t,x,y) = 0 ,
\end{aligned}\\
V(T,x,y) = - \Theta_\epsilon(\varphi(x) + y),
\end{cases}
\end{equation}
where
$$
\Hpazo(t,x,p) \triangleq \underset{u \in U}{\max} \ \left\{f(t,x,u) \cdot p - \psi(t,u) \right\} , \quad t \in [0,T] , \quad x, \, p \in \R^n.
$$
From \ref{h:ADD} and \ref{h:ACF}, we have the following properties.
\begin{lem}\label{prop:hamiltonian}
 Assume that \ref{h:ADD} and \ref{h:ACF} hold. Then the following properties hold:
 \begin{enumerate}[label={\rm(\roman*)}]
 \item \label{item:prop_hamiltonian_1} we have $\Hpazo \in C^1([0,T] \times \R^n \times \R^n)$ with
  \begin{gather*}
   \Hpazo_t(t,x,p) \triangleq \partial_t \Hpazo(t,x,p) = \partial_t f(t,x,F(t,x,p)) \cdot p - \partial_t \psi(t,F(t,x,p)), \\
   \Hpazo_x(t,x,p) \triangleq \nabla_x \Hpazo(t,x,p) = \left( D_x f(t,x,F(t,x,p)) \right)^{\top} p, \\
   \Hpazo_{p}(t,x,p) \triangleq \nabla_p \Hpazo(t,x,p) = f(t,x,F(t,x,p));
  \end{gather*}
  \item \label{item:prop_hamiltonian_2} there exists $C_{\Hpazo} > 0$ such that
  \begin{align*}
   \module{\Hpazo_p(t,x,p)} & \leq C_\Hpazo, \\
   \module{\Hpazo_t(t,x,p)} + \module{\Hpazo_x(t,x,p)} & \leq C_\Hpazo(1 + \module{p}),\\
   \module{\Hpazo_x(t,x,p) - \Hpazo_x(t,x',p)} & \leq C_\Hpazo (1 + \module{p})^2 \module{x - x'}, \\
   \module{\Hpazo_x(t,x,p) - \Hpazo_x(t,x,p')} & \leq C_\Hpazo (1 + \module{p}) \module{p - p'},\\
   \module{\Hpazo_x(s,x,p) - \Hpazo_x(t,x,p)} & \leq C_\Hpazo (1 + \module{p})^2 \module{s - t}, \\
   \module{\Hpazo_p(t,x,p) - \Hpazo_p(t,x,p')} & \leq C_\Hpazo \module{p - p'}, \\
   \module{\Hpazo_p(s,x,p) - \Hpazo_p(t,x',p)} & \leq C_\Hpazo (1 + \module{p}) \left( \module{s - t} + \module{x - x'} \right)
  \end{align*}
 \end{enumerate}
 for all $s,\, t \in [0,T]$, and $x, \, x', \, p, \, p' \in \R^n$.
\end{lem}
\begin{proof}
  The properties in \ref{item:prop_hamiltonian_1} are direct consequences of Danskin's theorem. The estimates in \ref{item:prop_hamiltonian_2} then follow from \ref{item:prop_hamiltonian_1} along with the regularity properties of $f$ and $F$ given in \ref{h:ADD} and \ref{h:ACF}.
\end{proof}

If \eqref{eq:risk_averse_hjb} had a sufficiently smooth solution $V$, then one would readily see, through direct differentiations, that the mappings $G_x \triangleq \nabla_x V$ and $G_y \triangleq \partial_y V$ satisfy
$$
\begin{cases}
\partial_t G_x + \frac{1}{2} \sigma(x) \sigma(x)^\top : D_x^2 G_x + D_x G_x \sigma(x) :  D \sigma(x) \\
\hspace{15ex}+ D_x G_x  \Hpazo_p(t,x,G_x) +  L(t,x) D_y G_x  = - \Hpazo_x(t,x,G_x) - G_y \partial_x L(t,x), \\
 G_x(T,x,y) = -\Theta_\epsilon'(\varphi(x) + y) \nabla \varphi(x) ,
\end{cases}
$$
and
$$
\begin{cases}
\partial_t G_y + \frac{1}{2} \tr \left( \sigma(x) \sigma(x)^\top D^2_x G_y \right) + \Hpazo_p(t,x,G_x) \cdot \nabla_x G_y  +  L(t,x) \partial_y G_y = 0 , \\
G_y(T,x,y) = -\Theta_\epsilon'(\varphi(x) + y),
\end{cases}
$$
respectively, where
\[
\Hpazo_{x}(t,x,p) \triangleq \nabla_x \Hpazo(t,x,p) \quad \textnormal{and} \quad \Hpazo_{p}(t,x,p) \triangleq \nabla_p \Hpazo(t,x,p).
\]
In this case, one may use It\^o's formula along with standard uniqueness results for backward stochastic differential equations to conclude that $G_x(t,x(t),y(t)) = p_x(t)$.

However, solutions to \eqref{eq:risk_averse_hjb} are in general not sufficiently regular to follow the argument described above. In order to circumvent this issue, we are going to regularize the risk-averse HJB equations and proceed by approximation. More precisely, given standard mollifiers $(\rho^d_{\delta})_{\delta \in (0,+\infty)} \subset C^{\infty}_c(\R^d)$ in $\R^d$, for $d \geq 1$ (see, e.g., \cite[Section 4.4]{Brezis}), up to continuously extending $f$ and $\psi$ outside $[0,T]$ straightforwardly, we define
$$
\Hpazo^{\delta}(t,x,p) \triangleq \int_{\R \times \R^{2 n}} \rho^1_{\delta}(t-s) \rho^n_{\delta}(x-z) \rho^n_{\delta}(p-q) \Hpazo(s,z,q) \mathrm{d}s \mathrm{d}z \mathrm{d}q
$$
for all $(t,x,p) \in [0,T] \times \R^{2 n}$ and $\delta > 0$.
Similarly, we also define
\[
 \Theta_\epsilon^\delta(z) \triangleq \int_{\R} \rho^1_\delta(z - z') \Theta_\epsilon(z') \mathrm{d}z'
\]
for all $z \in \R$ and $ \epsilon, \, \delta > 0$. Then for fixed $\epsilon > 0$, we are going to approximate solutions to \eqref{eq:risk_averse_hjb} by solutions to
\begin{equation}\label{eq:risk_averse_hjb_reg}
\begin{cases}
\partial_t V + \frac{1}{2} \tr\left( \sigma(x) \sigma(x)^\top D^2_x V \right) + \nu \partial_y^2 V + \Hpazo^\delta \left( t , x , \nabla_x V \right) + L(t,x) \partial_y V  = 0 , \\
V(T,x,y) = - \Theta_\epsilon^\delta(\varphi(x) + \varsigma(y)),
\end{cases}
\end{equation}
for $\nu, \, \delta > 0$, where $\varsigma \in C^\infty_b(\R)$ is such that
\[
  \varsigma(y) = y \quad \textnormal{for all } \module{y} \leq T \norm{L}{\infty}.
\]

For what follows, it will be convenient to introduce the following notations.

\begin{lem} \label{lem:fundamentalIdentities}
Under assumption \ref{h:ADD} and \ref{h:ACF}, we have $\Hpazo^\delta \in C^{\infty}([0,T] \times \R^n \times \R^n)$ and $\Theta_\epsilon^\delta \in C^\infty(\R)$ for all $\epsilon, \, \delta > 0$.
Moreover, setting
\begin{align*}
 &\Hpazo_x^{\delta}(t,x,p) \triangleq \nabla_x \Hpazo^\delta(t,x,p), \quad \Hpazo_p^{\delta}(t,x,p) \triangleq \nabla_p \Hpazo^\delta(t,x,p),\\
 &\Hpazo_{t}^\delta(t,x,p) \triangleq \partial_t \Hpazo^\delta(t,x,p), \quad \Hpazo_{xx}^\delta(t,x,p) \triangleq \partial^2_{x} \Hpazo^\delta(t,x,p),\\
 &\Hpazo_{xp}^\delta(t,x,p) \triangleq \partial_{xp}^2 \Hpazo^\delta(t,x,p),  \quad \Hpazo_{pp}^\delta \triangleq \partial_{p}^2 \Hpazo^\delta(t,x,p),
\end{align*}
there exists a universal constant $\kappa > 0$ such that
\begin{align*}
 \module{\Hpazo_p^\delta(t,x,p)} + \module{\Hpazo_{pp}^\delta(t,x,p)} & \leq C_\Hpazo, \\
 \module{\Hpazo_t^\delta(t,x,p)} + \module{\Hpazo_x^\delta(t,x,p)} + \module{\Hpazo_{xp}^\delta(t,x,p)} & \leq C_\Hpazo(1 + \module{p} + \kappa \delta), \\
 \module{\Hpazo_{xx}^\delta(t,x,p)} & \leq C_\Hpazo(1 + \module{p} + \kappa \delta)^2, \\
  \module{\Hpazo^\delta_x(t,x,p) - \Hpazo_x(t,x,p')} & \leq C_\Hpazo (1 + \module{p} + \kappa \delta)^2\left( \module{p - p'} + \kappa \delta\right) ,\\
 \module{\Hpazo_p^{\delta}(t,x,p) - \Hpazo_p(t,x,p')} & \leq C_\Hpazo(1 + \module{p} + \kappa \delta) (\module{p - p'} + \kappa \delta) ,\\
 \module{\frac{\mathrm{d}}{\mathrm{d}z} \Theta_\epsilon^\delta(z)} & \leq \Lip(\rho), \\
 \module{\frac{\mathrm{d}^2}{\mathrm{d}z^2} \Theta_\epsilon^\delta(z)} & \leq \frac{1}{\epsilon},
\end{align*}
and
\[
 \module{\frac{\mathrm{d}}{\mathrm{d}z} \Theta_\epsilon^\delta(z) - \Theta'_\epsilon(z')} \leq \frac{1}{\epsilon}\left(\module{z - z'} + \kappa \delta \right)
\]
for every $t \in [0,T]$, $z, \,z' \in \R$ and $x, \, p, \, p' \in \R^n$.
\end{lem}

\begin{proof}
The result directly follows from \cref{prop:hamiltonian} and \cref{theo:diff_moreau} along with standard properties of mollifiers.
\end{proof}

Let $(x,y,u) \in C^2_{\F}([0,T] \times \Omega,\R^{n + 1}) \times L^2_{\F}([0,T] \times \Omega,U)$ be an optimal trajectory-control tuple for \eqref{eq:SOCP_epsilon}. Then, up to an extension of the probability space, we can consider the modified process $(x(t), y_\nu(t))$ defined by
 \begin{equation}\label{eq:modified_dynamics}
  \begin{cases}
    \mathrm{d} x(t) = f(t,x(t),u(t)) \mathrm{d}t + \sigma(x(t)) \mathrm{d} W_t ,\\
     \mathrm{d} y_\nu(t) = L(t,x(t)) \mathrm{d}t + \sqrt{2 \nu} \mathrm{d} B_t , \\
     x(0) = x_0, \, y_\nu(0) = 0,
  \end{cases}
 \end{equation}
 where $B$ is a standard one-dimensional Brownian motion independent of $W$. More precisely, we consider the product of $(\Omega,\Fpazo,\F,\Pp)$ with a filtered probability space carrying $B$, endowed with the product filtration. On this extension, $W$ remains a Brownian motion, $B$ is independent of $\Fpazo_T$, and the martingales $N_x$, $N_y$ of \cref{thm:PMP} remain square integrable martingales which are strongly orthogonal to both $W$ and $B$, so that \eqref{eq:AdjointSDE} still holds. We now prove that $ \nabla_x V^{\delta,\nu}(t,x(t),y_\nu(t))$ and $\partial_y V^{\delta,\nu}(t,x(t),y_\nu(t))$ satisfy appropriate SDEs, that are later leveraged to show convergence of $\nabla_x V^{\delta,\nu}(t,x(t),y_\nu(t))$ and $\partial_y V^{\delta,\nu}(t,x(t),y_\nu(t))$ respectively to the adjoint processes $p_x(t)$ and $p_y(t)$ given in \cref{thm:PMP} for $(\delta, \nu) \to 0$.

\begin{prop}\label{prop:risk_averse_hjb_bsde}
Assume that \ref{h:ADD}--\ref{h:ACF} hold and let $V^{\delta,\nu} \in C^{1,2,2}((0,T) \times \R^{n} \times \R) \cap C_b([0,T] \times \R^{n} \times \R)$ be a solution to \eqref{eq:risk_averse_hjb_reg} for $\epsilon, \, \delta,\, \nu > 0$ such that
\[
  \nabla V^{\delta,\nu} \in C_b([0,T] \times \R^{n} \times \R; \R^{n+1}) \quad \textnormal{and} \quad D^2 V^{\delta,\nu} \in C_b([0,T] \times \R^{n} \times \R; \Spazo(n+1)).
\]
Let also $(x,y_\nu,u) \in C^2_{\F}([0,T] \times \Omega,\R^{n + 1}) \times L^2_{\F}([0,T] \times \Omega,U)$ be as in \eqref{eq:modified_dynamics} and define $$G^{\delta,\nu}_x \colon [0,T] \times \R^{n+1} \to \R^n \quad \textnormal{and}\quad G^{\delta, \nu}_y \colon [0,T] \times \R^{n+1} \to \R$$ by
\[
 G^{\delta,\nu}_x(t,x,y) \triangleq \nabla_x V^{\delta,\nu}(t,x,y), \quad G^{\delta,\nu}_y(t,x,y) \triangleq \partial_y V^{\delta,\nu}(t,x,y)
\]
and
\[
 p_x^{\delta,\nu}(t) \triangleq  G^{\delta,\nu}_x(t,x(t),y_\nu(t)), \quad p_y^{\delta,\nu}(t) \triangleq  G^{\delta,\nu}_y(t,x(t),y_\nu(t)).
\]
Then, for any $t \in [0,T]$, we have
\begin{equation}\label{eqSDEGx}
 \begin{split}
  & p_x^{\delta,\nu}(t)  =  - \frac{\mathrm{d}}{\mathrm{d}z} \Theta_{\epsilon}^\delta(\varphi(x(T)) + \varsigma(y_\nu(T))) \nabla \varphi(x(T)) \\
  & \quad + \int_t^T D_x G^{\delta,\nu}_x(s,x(s),y_\nu(s)) \sigma(x(s)) : D_x \sigma(x(s)) \mathrm{d}s \\
   & \quad - \int_t^T D_x G^{\delta, \nu}_x (s,x(s),y_\nu(s)) \left(\Hpazo_p(s,x(s),p_x(s)) - \Hpazo_p^{\delta}(s,x(s),p_x^{\delta,\nu}(s)) \right) \mathrm{d}s \\
   & \quad + \int_t^T \Hpazo^{\delta}_x(s,x(s),p_x^{\delta,\nu}(s)) + p_y^{\delta,\nu}(s) \nabla L(s,x(s)) \mathrm{d}s \\
   & \quad - \int_t^T D_x G^{\delta,\nu}_x(s,x(s),y_\nu(s)) \sigma(x(s)) \mathrm{d}W(s) \\
   & \quad - \sqrt{2\nu} \int_t^T D_y G^{\delta,\nu}_x(s,x(s), y_\nu(s)) \, \mathrm{d}B(s).
 \end{split}
\end{equation}
and
\begin{equation} \label{eqSDEGy}
\begin{split}
&  p_y^{\delta,\nu}(t) =- \frac{\mathrm{d}}{\mathrm{d}z} \Theta_{\epsilon}^\delta(\varphi(x(T)) + \varsigma(y_\nu(T)))\varsigma'(y_\nu(T)) \\
& \quad - \int^T_t  \left ( \Hpazo_p(s,x(s),p_x(s)) - \Hpazo_p^\delta(s,x(s), p_x^{\delta,\nu}(s)) \right ) \cdot \nabla_x G^{\delta,\nu}_y(s,x(s),y_\nu(s)) \mathrm{d}s \\
& \quad - \int^T_t \nabla_x G^{\delta,\nu}_y(s,x(s),y_\nu(s))^\top \sigma(x(s))  \mathrm{d}W(s) \\
& \quad - \sqrt{2\nu} \int_t^T \partial_y G^{\delta,\nu}_y(s,x(s),y_\nu(s))\, \mathrm{d}B(s).
\end{split}
\end{equation}
\end{prop}

\begin{proof}
  We only derive the SDE for $G^{\delta,\nu}_x$, the case of $G^{\delta,\nu}_y$ being similar. Using \cref{lem:bootstrap}, we know that $G^{\delta,\nu}_x \in C^{1,2}((0,T) \times \R^{n+1}; \R^{n}) \cap C_b([0,T] \times \R^{n+1}; \R^n)$ and solves the vectorial PDE
  \begin{equation}\label{eq:SDE_1}
  \begin{cases}
  \begin{aligned}
   \partial_t G^{\delta,\nu}_x & + \frac{1}{2} \sigma(x) \sigma(x)^\top : D_x^2 G^{\delta,\nu}_x  \\
   & \quad + D_x G^{\delta,\nu}_x \sigma(x) : D_x \sigma(x) + \nu D_y^2 G^{\delta, \nu}_x + D_x G^{\delta,\nu}_x  \Hpazo_p^{\delta}(t,x,G^{\delta,\nu}_x)\\
   & \qquad \qquad  +  L(t,x) D_y G^{\delta,\nu}_x  = - \Hpazo^{\delta}_x(t,x,G^{\delta,\nu}_x(t,x,y)) - G^{\delta,\nu}_y(t,x,y)  \nabla L(t,x),
   \end{aligned}\\
   G^{\delta,\nu}_x(T,x,y) = - \frac{\mathrm{d}}{\mathrm{d}z} \Theta_{\epsilon}^\delta(\varphi(x) + \varsigma(y)) \nabla\varphi(x).
  \end{cases}
  \end{equation}
  Therefore, applying It\^o's formula to each component of $G^{\delta,\nu}_x$, we have
  \begin{align*}
   &  - \frac{\mathrm{d}}{\mathrm{d}z} \Theta_{\epsilon}^\delta(\varphi(x(T)) + \varsigma(y_\nu(T))) \nabla \varphi(x(T)) \\
   & \quad = G^{\delta,\nu}_x(t,x(t), y_\nu(t)) + \int_t^T \partial_t G^{\delta,\nu}_x(s,x(s),y_\nu(s)) \, \mathrm{d}s \\
   & \qquad + \int_t^T D_x G^{\delta, \nu}_x(s,x(s), y_\nu(s)) f(s,x(s),u(s)) \, \mathrm{d}s \\
   & \qquad + \frac{1}{2} \int_t^T \sigma(x(s)) \sigma(x(s))^\top : D^2_x G^{\delta,\nu}_x(s,x(s), y_\nu(s)) \, \mathrm{d}s \\
   & \qquad + \int_t^T L(s,x(s)) D_y G^{\delta,\nu}_x(s, x(s), y_\nu(s)) + \nu D^2_y G^{\delta,\nu}_x(s,x(s),y_\nu(s))\, \mathrm{d}s \\
   & \qquad + \int_t^T D_x G^{\delta,\nu}_x(s,x(s),y_\nu(s)) \sigma(x(s)) \mathrm{d}W(s) \\
   & \qquad + \sqrt{2\nu} \int_t^T D_y G^{\delta,\nu}_x(s,x(s), y_\nu(s)) \, \mathrm{d}B(s).
  \end{align*}
  Since $f(t,x(t),u(t)) = \Hpazo_p(t,x(t),p_x(t))$ by the maximization condition in \cref{thm:PMP}, we deduce from \eqref{eq:SDE_1} that
 \begin{align*}
   &  -\frac{\mathrm{d}}{\mathrm{d}z} \Theta_{\epsilon}^\delta(\varphi(x(T)) + \varsigma(y_\nu(T))) \nabla \varphi(x(T)) = p_x^{\delta,\nu}(t)\\
   & \qquad - \int_t^T D_x G^{\delta,\nu}_x(s,x(s),y_\nu(s)) \sigma(x(s)) : D_x \sigma(x(s)) \, \mathrm{d}s \\
   & \qquad + \int_t^T D_x G^{\delta, \nu}_x (s,x(s),y_\nu(s)) \left(\Hpazo_p(s,x(s),p_x(s)) - \Hpazo_p^{\delta}(s,x(s),p_x^{\delta,\nu}(s)) \right)  \, \mathrm{d}s \\
   & \qquad - \int_t^T \Hpazo^{\delta}_x(s,x(s),p_x^{\delta,\nu}(s)) + p_y^{\delta,\nu}(s) \nabla L(s,x(s))\, \mathrm{d}s \\
   & \qquad + \int_t^T D_x G^{\delta,\nu}_x(s,x(s),y_\nu(s)) \sigma(x(s)) \mathrm{d}W(s) \\
   & \qquad + \sqrt{2\nu} \int_t^T D_y G^{\delta,\nu}_x(s,x(s), y_\nu(s)) \, \mathrm{d}B(s).
  \end{align*}
  Rearranging terms, we have obtained \eqref{eqSDEGx}.
\end{proof}

In order to prove the convergence of $G^{\delta,\nu}_x$ and $G^{\delta,\nu}_y$ to $p_x$ and $p_y$, respectively, we rely on the following stability lemma.
\begin{lem}[An a priori stability estimate for a special class of BSDEs] \label{lem:uniq}
Assume that \ref{h:ADD} and \ref{h:ACF} hold. Let $(\Omega, \Fpazo, \F, \Pp)$ be a filtered probability space satisfying the usual conditions and let $\widehat W = (W,B)$ be an $(n+1)$-dimensional $\F$-Brownian motion, where $W$  is an $n$-dimensional $\F$-Brownian motion and $B$ a one-dimensional $\F$-Brownian motion independent of $W$ and let $\delta \in (0,1]$.
Consider
\begin{enumerate}[label={\rm(\alph*)}]
 \item terminal conditions $\zeta_x ,\, \zeta^{\delta}_x \in L^{\infty}_{\Fpazo_T}(\Omega,\R^n)$ and $\zeta_y, \, \zeta^{\delta}_y \in L^{\infty}_{\Fpazo_T}(\Omega,\R)$;
 \item progressively measurable processes $x \in L^2_\F([0,T] \times \Omega;\R^{n})$, $r_x \in L^2_\F([0,T] \times \Omega; \R^n)$, \linebreak $r_y \in L^2_\F([0,T] \times \Omega;\R)$  and $Z_1 ,\, Z_2 \in L^\infty_\F([0,T] \times \Omega;\R^{n \times n})$.
\end{enumerate}
If there exist
\begin{gather*}
\begin{array}{lcl}
 p_x \in S^2_{\F}([0,T]\times\Omega,\R^n) &\quad & p^{\delta}_x \in C^2_{\F}([0,T]\times\Omega,\R^n) \\
 p_y \in S^2_{\F}([0,T]\times\Omega,\R) &\quad & p^{\delta}_y \in C^2_{\F}([0,T]\times\Omega,\R) \\
 q_x,\, q^{\delta}_x \in L^2_{\F}([0,T]\times\Omega,\R^{n \times n}) &\quad & q_y,\, q^{\delta}_y \in L^2_{\F}([0,T]\times\Omega,\R^n)
 \end{array}
\end{gather*}
and square integrable martingales $N_x$, $N_y$ with $N_x(0) = 0$, $N_y(0) = 0$, which are strongly orthogonal to $W$ and $B$, satisfying
\begin{align*}
p_x(t) &= \zeta_x -\int^T_t q_x(s) \mathrm{d}W(s) - \int_t^T \mathrm{d}N_x(s) \\
& \qquad  +  \int^T_t \left( \Hpazo_x(s,x(s),p_x(s)) + q_x(s) : D \sigma(x(s)) + p_y(s) \nabla L(s,x(s)) \right) \mathrm{d}s, \\
p_y(t) &= \zeta_y - \int^T_t q_y(s) \mathrm{d}W(s) - \int_t^T \mathrm{d}N_y(s),
\end{align*}
and
\begin{align*}
p^{\delta}_x(t) &= \zeta^{\delta}_x - \int^T_t q^{\delta}_x(s) \mathrm{d}W(s) + \int_t^T r_x(s) \mathrm{d}B(s) \\
& \qquad - \int^T_t Z_1(s) \left( \Hpazo_p(s,x(s),p_x(s)) -\Hpazo_p^{\delta}(s,x(s),p^{\delta}_x(s)) \right) \mathrm{d}s  \\
& \qquad + \int^T_t \left( \Hpazo_x^{\delta}(s,x(s),p^{\delta}_x(s)) + q^{\delta}_x(s) : D \sigma(x(s)) + p^{\delta}_y(s) \nabla L(s,x(s)) \right) \mathrm{d}s  , \\
p^{\delta}_y(t) &= \zeta^{\delta}_y - \int^T_t q^{\delta}_y(s) \mathrm{d}W(s)  + \int_{t}^T r_y(s) \mathrm{d}B(s)  \\
& \qquad - \int^T_t Z_2(s) \left( \Hpazo_p(s,x(s),p_x(s)) - \Hpazo_p^{\delta}(s,x(s),p^{\delta}_x(s)) \right) \mathrm{d}s,
\end{align*}
for all $t \in [0,T]$, then, under the additional assumption that
\[
 \norm{p^{\delta}_x}{L^{\infty}_{\F}} + \norm{Z_1}{L^{\infty}_{\F}} + \norm{Z_2}{L^{\infty}_{\F}} \leq K,
\]
there holds that
\begin{multline*}
\E\left [ \sup_{t \in [0,T]} \left\{ \module{p_x(t) - p^{\delta}_x(t) }^2 + \module{p_y(t) - p_{y}^\delta(t)}^2 \right\} \right ] \le C \left ( \norm{ \zeta_x - \zeta^{\delta}_x}{L^2_{\Fpazo_T}}^2  + \norm{ \zeta_y - \zeta^{\delta}_y }{L^2_{\Fpazo_T}}^2 + \delta^2 \right ) ,
\end{multline*}
for some $C > 0$ depending on $K$.
\end{lem}
\begin{proof}
 Set
 \begin{gather*}
  \Delta p_x(t) \triangleq p_x(t) - p_x^\delta(t) , \quad \Delta p_y(t) \triangleq p_y(t) - p_y^\delta(t), \\ \Delta q_x (t) \triangleq q_x(t) - q_x^\delta(t), \quad \Delta q_y(t) \triangleq q_y(t) - q_y^\delta(t).
 \end{gather*}
 Using It\^o's formula \cite[Theorem 33 p.81]{P2004}, the strong orthogonality of $N_x$ to $W$ and $B$, and denoting by $[N_x]$ the quadratic variation of $N_x$, we have
 \begin{equation}\label{eq:BSDE_4}
 \begin{split}
  \module{\Delta p_x(t)}^2 & = \module{\Delta p_x(T)}^2 - 2 \int_t^T \Delta p_x^{-}(s) \mathrm{d}\Delta p_x(s) - \int_t^T \module{\Delta q_x(s)}^2 \mathrm{d}s \\ & \qquad - \int_t^T \module{r_x(s)}^2 \mathrm{d}s - \left([N_x]_T - [N_x]_t\right),
 \end{split}
 \end{equation}
 where $\Delta p_x^{-}$ is the left limit process $\Delta p_x^{-}(t) \triangleq \lim_{s \nearrow t} \Delta p_x(s)$. Since $\Delta p_x^{-}(s) = \Delta p_x(s)$ for all but countably many $s \in [0,T]$, we may replace $\Delta p_x^{-}$ by $\Delta p_x$ in the integrals with respect to $\mathrm{d}s$, $\mathrm{d}W$ and $\mathrm{d}B$ below.
 We decompose
 \begin{equation}\label{eq:BSDE_5}
 \begin{split}
   \int_t^T & \Delta p_x^{-}(s) \mathrm{d}\Delta p_x(s) = - \int_t^T \Delta p_x(s) \cdot \left(\Hpazo_x(s,x(s),p_x(s)) - \Hpazo_x^\delta(s,x(s),p_x^\delta(s)) \right) \mathrm{d}s \\
   & \quad - \int_t^T \Delta p_x(s) \cdot \left( Z_1(s) \left(\Hpazo_p(s,x(s),p_x(s)) - \Hpazo_p^\delta(s,x(s),p_x^\delta(s)) \right) \right) \mathrm{d}s \\
   & \quad - \int_t^T \Delta p_x(s) \cdot \left(\Delta q_x(s) : D \sigma(x(s)) + \Delta p_y(s) \nabla L(s,x(s)) \right) \mathrm{d}s \\
   & \quad + \int_t^T \Delta q_x^\top(s) \Delta p_x(s)\mathrm{d}W(s) + \int_t^T \Delta p_x(s) \cdot r_x(s) \mathrm{d}B(s) + \int_t^T \Delta p_x^{-}(s) \mathrm{d}N_x(s) \\
   & \triangleq I_1 + I_2 + I_3 + I_4 + I_5 + I_6.
 \end{split}
 \end{equation}
 Using \cref{lem:fundamentalIdentities}, and the fact that $p_x^\delta \in L^\infty_{\F}([0,T] \times \Omega; \R^n)$, we have
 \begin{equation}\label{eq:BSDE_13}
  \begin{split}
    \module{\E[I_1]}& \leq \E \left[\int_t^T \module{\Delta p_x(s)} \module{\Hpazo_x(s,x(s),p_x(s)) - \Hpazo_x^\delta(s,x(s),p_x^\delta(s))} \, \mathrm{d}s \right] \\
    & \leq C_\Hpazo \E \left[\int_t^T \module{\Delta p_x(s)} \left(1 + \module{p_x^\delta(s)} + \kappa \delta \right)^2 \left(\module{\Delta p_x(s)} + \kappa \delta \right) \, \mathrm{d}s \right] \\
    & \leq C \left( \delta^2 + \E \left[ \int_t^T \module{\Delta p_x(s)}^2 \mathrm{d}s \right] \right)
  \end{split}
 \end{equation}
 and, similarly,
 \begin{equation}\label{eq:BSDE_14}
  \module{\E[I_2]} \leq C \left(\delta^2 + \E \left[\int_{t}^T \module{\Delta p_x(s)}^2 \mathrm{d}s \right] \right).
 \end{equation}
 Moreover,
 \begin{equation}\label{eq:BSDE_15}
  \begin{split}
    \module{\E[I_3]} & \leq \frac{1}{4} \E \left[\int_t^T \module{\Delta q_x(s)}^2 \mathrm{d}s \right] + C \E \left[\int_t^T \module{\Delta p_x(s)}^2 + \module{\Delta p_y(s)}^2 \mathrm{d}s \right].
  \end{split}
 \end{equation}
 We then claim that $\E[I_4] = \E[I_5] = \E[I_6] = 0$.
 Indeed, the process
 \begin{equation}\label{eq:BSDE_martingale}
    (t, + \infty) \ni \tau \mapsto \int_t^{\tau \wedge T} \Delta q_x^\top(s) \Delta p_x(s) \mathrm{d}W(s)
 \end{equation}
 is a local martingale and we have
 \[
  \module{\int_t^{\tau \wedge T} \Delta q_x^\top(s) \Delta p_x(s) \mathrm{d}W(s)} \leq \sup_{t \leq \tau \leq T} \module{\int_t^\tau \Delta q_x^\top(s) \Delta p_x(s) \mathrm{d}W(s)}
 \]
 for all $\tau \geq t$. From the Burkholder--Davis--Gundy inequality \cite[Theorem 48 p.195]{P2004}, we have
 \begin{equation}\label{eq:BSDE_6}
 \begin{split}
  & \E \left[\sup_{t \leq \tau \leq T} \module{\int_t^\tau \Delta q_x^\top(s) \Delta p_x(s) \mathrm{d}W(s)} \right ] \leq C \E \left[\left(\int_t^T \module{\Delta q_x^\top(s) \Delta p_x(s)}^2 \mathrm{d}s \right)^{1/2} \right] \\
  & \qquad \leq C \E \left[\sup_{t \leq \tau \leq T} \module{\Delta p_x(\tau)} \left(\int_t^T \module{ \Delta q_x(s)}^2 \mathrm{d}s \right)^{1/2} \right] \\
  & \qquad \leq C \left(\E\left[\sup_{t \leq \tau \leq T} \module{\Delta p_x(\tau)}^2 \right] \right)^{1/2} \left(\E \left[\int_t^T \module{\Delta q_x(s)}^2 \mathrm{d}s \right] \right)^{1/2} < +\infty,
 \end{split}
 \end{equation}
 so that \eqref{eq:BSDE_martingale} is actually a true martingale by \cite[Theorem 51 p.38]{P2004}. This proves the claim for $I_4$ and one may argue similarly for $I_5$. For $I_6$, the BDG inequality yields
 \begin{align*}
  \E \left[\sup_{t \leq \tau \leq T} \module{\int_t^{\tau} \Delta p_x^{-}(s) \mathrm{d} N_x(s)} \right] & \leq C \E\left[\left(\int_t^T \module{\Delta p_x^{-}(s)}^2 \mathrm{d}[N_x]_s \right)^{1/2}\right] \\
  & \leq C \left(\E\left[\sup_{t \leq \tau \leq T} \module{\Delta p_x(\tau)}^2\right]\right)^{1/2} \left(\E\left[[N_x]_T\right]\right)^{1/2} < +\infty
 \end{align*}
  and we also conclude that $\E[I_6] = 0$ by \cite[Theorem 51 p.38]{P2004}.
 It then follows from \eqref{eq:BSDE_13}, \eqref{eq:BSDE_14} and \eqref{eq:BSDE_15} that
 \begin{align*}
  \module{\E\left[\int_t^T \Delta p_x^{-}(s) \cdot \mathrm{d}\Delta p_x(s) \right]} & \leq \frac{1}{4} \E \left[\int_t^T \module{\Delta q_x(s)}^2 \mathrm{d}s \right] \\
  & \quad + C \left(\delta^2 + \E \left[\int_t^T \module{\Delta p_x(s)}^2 + \module{\Delta p_y(s)}^2 \mathrm{d}s \right] \right).
 \end{align*}
 Hence, taking expectations in \eqref{eq:BSDE_4} and using that $\E\left[[N_x]_T - [N_x]_t\right] \geq 0$,
 \begin{equation}\label{eq:BSDE_1}
 \begin{split}
  \E \left[\module{\Delta p_x(t)}^2 + \frac{1}{2} \int_t^T \module{\Delta q_x(s)}^2 \mathrm{d}s \right] & \leq \E \left[ \module{\Delta p_x(T)}^2 \right]  \\ & \quad + C \left(\delta^2 + \E \left[\int_t^T \module{\Delta p_x(s)}^2 + \module{\Delta p_y(s)}^2  \mathrm{d}s \right] \right).
 \end{split}
 \end{equation}
 One may prove similarly that
 \begin{multline}\label{eq:BSDE_2}
  \E \left[\module{\Delta p_y(t)}^2 + \frac{1}{2} \int_t^T \module{\Delta q_y(s)}^2 \mathrm{d}s \right]  \\ \leq \E \left[ \module{\Delta p_y(T)}^2 \right] + C \left(\delta^2 + \E \left[\int_t^T \module{\Delta p_x(s)}^2 + \module{\Delta p_y(s)}^2 \mathrm{d}s \right] \right),
 \end{multline}
so that
\begin{align*}
  \E \left[\module{\Delta p_x(t)}^2 + \module{\Delta p_y(t)}^2 \right] & \leq \E \left[ \module{\Delta p_x(T)}^2 + \module{\Delta p_y(T)}^2 \right]  \\ & \quad + C \left(\delta^2 + \E \left[\int_t^T \module{\Delta p_x(s)}^2 + \module{\Delta p_y(s)}^2 \mathrm{d}s \right] \right).
 \end{align*}
We conclude using Gronwall's lemma that
\begin{equation}\label{eq:BSDE_7}
  \E \left[\module{\Delta p_x(t)}^2 + \module{\Delta p_y(t)}^2 \right] \leq C \left(\E \left[\module{\Delta p_x(T)}^2 + \module{\Delta p_y(T)}^2 \right] + \delta^2 \right)
\end{equation}
for all $t \in [0,T]$. Coming back to \eqref{eq:BSDE_1}-\eqref{eq:BSDE_2}, we also obtain
\begin{equation}\label{eq:BSDE_3}
 \E \left[\int_0^T \module{\Delta q_x(s)}^2 + \module{\Delta q_y(s)}^2 \mathrm{d}s \right] \leq  C \left(\E \left[\module{\Delta p_x(T)}^2 + \module{\Delta p_y(T)}^2 \right] + \delta^2 \right).
\end{equation}
Furthermore, using \eqref{eq:BSDE_7} and \eqref{eq:BSDE_3} in addition to \eqref{eq:BSDE_13}, \eqref{eq:BSDE_14} and \eqref{eq:BSDE_15} in \eqref{eq:BSDE_4}, with $t = 0$, we deduce that
\begin{equation}\label{eq:BSDE_11}
 \E\left[[N_x]_T + \int_0^T \module{r_x(s)}^2 \mathrm{d}s\right] \leq C \left(\E \left[\module{\Delta p_x(T)}^2 + \module{\Delta p_y(T)}^2 \right] + \delta^2 \right).
\end{equation}
Using again \eqref{eq:BSDE_4}-\eqref{eq:BSDE_5}, we have
\begin{equation}\label{eq:BSDE_10}
\begin{split}
&  \E \left[\sup_{0 \leq t \leq T} \module{\Delta p_x(t)}^2 \right] \\
& \quad \leq C \left(\delta^2 +  \E \left[\module{\Delta p_x(T)}^2  + \int_0^T \module{\Delta p_x(s)}^2 + \module{\Delta p_y(s)}^2 + \module{\Delta q_x(s)}^2 \mathrm{d}s \right] \right) \\
& \qquad + 2 \E \left[ \sup_{0 \leq t \leq T} \module{\int_t^T \Delta q_x^\top(s) \Delta p_x(s) \mathrm{d}W(s)} + \sup_{0 \leq t \leq T} \module{\int_t^T r_x(s) \cdot \Delta p_x(s) \mathrm{d} B(s)} \right] \\
& \qquad + 2 \E \left[ \sup_{0 \leq t \leq T} \module{\int_t^T \Delta p_x^{-}(s) \cdot \mathrm{d} N_x(s)} \right].
\end{split}
\end{equation}
From the BDG and Young inequalities, together with \eqref{eq:BSDE_7} and \eqref{eq:BSDE_3}, we have
\begin{equation}\label{eq:BSDE_8}
\begin{split}
 \E \left[ \sup_{0 \leq t \leq T} \module{\int_{t}^T \Delta q_x^\top(s) \Delta p_x(s) \mathrm{d}W(s)} \right] & \leq \frac{1}{8} \E\left[\sup_{0 \leq t \leq T} \module{\Delta p_x(t)}^2 \right]\\
 & \quad + C \left(\E \left[\module{\Delta p_x(T)}^2 + \module{\Delta p_y(T)}^2 \right] + \delta^2 \right).
 \end{split}
\end{equation}
Similarly, using also \eqref{eq:BSDE_11}, we obtain
\begin{equation}\label{eq:BSDE_9}
\begin{split}
 \E \left[\sup_{0 \leq t \leq T} \module{\int_{t}^T r_x(s) \cdot \Delta p_x(s) \mathrm{d} B(s)} \right] & \leq \frac{1}{8} \E\left[\sup_{0 \leq t \leq T} \module{\Delta p_x(t)}^2 \right]\\
 & \quad + C\left(\E \left[\module{\Delta p_x(T)}^2 + \module{\Delta p_y(T)}^2 \right] + \delta^2 \right)
 \end{split}
\end{equation}
and
\begin{equation}\label{eq:BSDE_12}
\begin{split}
 \E & \left[\sup_{0 \leq t \leq T} \module{\int_t^T \Delta p_x^{-}(s) \cdot \mathrm{d} N_x(s)} \right] \leq C \E \left[\sup_{0 \leq t \leq T} \module{\Delta p_x(t)} [N_x]_T^{1/2} \right] \\
 &  \qquad  \leq \frac{1}{8} \E\left[\sup_{0 \leq t \leq T} \module{\Delta p_x(t)}^2 \right] + C \left(\E \left[\module{\Delta p_x(T)}^2 + \module{\Delta p_y(T)}^2 \right] + \delta^2 \right).
\end{split}
\end{equation}
By combining \eqref{eq:BSDE_7}, \eqref{eq:BSDE_3}, \eqref{eq:BSDE_10}, \eqref{eq:BSDE_8}, \eqref{eq:BSDE_9} and \eqref{eq:BSDE_12}, we conclude that
\[
 \E \left[\sup_{0 \leq t \leq T} \module{\Delta p_x(t)}^2 \right] \leq C \left(\E \left[\module{\Delta p_x(T)}^2 + \module{\Delta p_y(T)}^2 \right] + \delta^2 \right).
\]
A similar argument proves that
\[
 \E \left[\sup_{0 \leq t \leq T} \module{\Delta p_y(t)}^2 \right] \leq C \left(\E \left[\module{\Delta p_x(T)}^2 + \module{\Delta p_y(T)}^2 \right] + \delta^2 \right). \qedhere
\]
\end{proof}

\section{Estimates for the risk-averse Hamilton--Jacobi--Bellman equation}
\label{section:hjb}
In this section we derive some estimates for a class of Hamilton--Jacobi--Bellman equations that will be used in \cref{sec:proofMain} to prove the solvability of \eqref{eq:risk_averse_hjb_reg}.
More precisely, we consider the equation
\begin{equation}\label{eq:HJ}
 \begin{cases}
   \partial_t u - \tr \left(A(x) D^2_x u \right) - \nu \partial_y^2 u + \bF(t,x,\nabla_x u) + c(t,x) \partial_y u = 0 \quad \textnormal{in } Q_T, \\
   u(0,x,y) = u_0(x,y) \quad \textnormal{for all } (x,y) \in \R^d \times \R,
 \end{cases}
\end{equation}
where $Q_T = (0,T) \times \R^d \times \R$.
Our goal is to obtain estimates on its solution that are independent of $\nu > 0$. This will allow us in \cref{section:vanishing_viscosity} to consider the vanishing viscosity limit $\nu \to 0$.
We make the following assumptions.
\begin{enumerate}[label={\rm\textbf{(HJ\arabic*)}},leftmargin=*]
 \item \label{h:diffusion} We assume that $A \in C^3_b(\R^d; \Spazo(d))$ and that there exists $\sigma_0 > 0$ such that
 \[
    \langle A(x) \xi, \xi \rangle \geq \sigma_0^2 \module{\xi}^2  \quad \textnormal{for all $x \in \R^d$ and  } \xi \in \R^d.
 \]

 \item \label{h:hamiltonian} We assume that $\bF \in C^3([0,T] \times \R^d \times \R^d)$ and there exists $C_{\bF}> 0$ such that
  \begin{align*}
    \module{\bF(t,x,p)} + \module{\bF_t(t,x,p)} + \module{\bF_x(t,x,p)} & \leq C_{\bF}\left( 1 + \module{p}^2 \right), \\
    \module{\bF_p(t,x,p)} + \module{\bF_{xp}(t,x,p)} & \leq C_{\bF}\left(1 + \module{p}\right), \\
     \bF_{xx}(t,x,p) & \geq - C_{\bF} \left(1 + \module{p}^2 \right) I_d
  \end{align*}
  and
  \[
   0 \leq \bF_{pp}(t,x,p) \leq C_\bF I_d
  \]
  for every $(t,x,p) \in [0,T] \times \R^d \times \R^d$.

 \item \label{h:data} We assume that $u_0 \in C^3_b(\R^{d} \times \R)$ and $c \in C^3_b([0,T] \times \R^d)$.
 \setcounter{assumptions}{\value{enumi}}
\end{enumerate}

\begin{rmk}
 Under assumption \ref{h:diffusion}, there exists $\sigma \in C^3_b(\R^d;\Spazo(d))$ such that \linebreak $A(x) = \sigma(x) \sigma(x)^\top$, see \cite[Chapter 5]{SV2006}.
\end{rmk}

The main result of this section is the following. Its proof is detailed in \cref{section:unif_estimates} and the overall proof strategy is presented in \cref{fig:estimates_HJ}.
\begin{thm}\label{thm:HJB_estimate}
 Assume \ref{h:diffusion}, \ref{h:hamiltonian} and \ref{h:data}, let $\bar \nu > 0$ be such that $0 < \nu \leq \bar \nu$ and let $\alpha \in (0,1)$. Then there exists a unique solution $u \in C_{\loc}^{1+\alpha/2,2+\alpha,2+\alpha}((0,T] \times \R^{d} \times \R) \cap C_b([0,T] \times \R^{d} \times \R)$ to \eqref{eq:HJ} with
 \[
  \nabla u \in C_b \left([0,T] \times \R^{d} \times \R; \R^{d+1} \right) \quad \textnormal{and} \quad D^2 u \in C_b \left([0,T] \times \R^{d} \times \R; \Spazo(d+1) \right).
 \]
 Moreover, there exists $C >0$, depending only on $C_{\bF}$, $\sigma_0$, $\norm{A}{W^{2,\infty}}$, $\norm{c}{L^\infty(W^{2,\infty})}$, $\norm{\partial_t c}{\infty}$, $\norm{u_0}{\infty}$, $\norm{\nabla u_0}{\infty}$, $\bar \nu$, $d$ and $T$, such that
 \begin{equation}\label{eq:HJB_estimate_1}
 \begin{split}
  \norm{u}{\infty} + \norm{\nabla u}{\infty} & \leq C, \\
  \norm{\partial_t u}{\infty} + \norm{D^2_x u}{\infty} + \norm{\nabla_x \partial_y u}{\infty} & \leq C \left(1 + \norm{D^2 u_0}{\infty}\right), \\
  \norm{\partial_y^2 u}{\infty} & \leq C \left(1 + \norm{D^2u_0}{\infty}^2 \right),
 \end{split}
 \end{equation}
 and
 \begin{equation}\label{eq:HJB_estimate_2}
  \begin{split}
    \module{\nabla_x u(t,x,y) - \nabla_x u(s,x,y)} & \leq C \left(1 + \norm{D^2 u_0}{\infty}\right) \sqrt{\module{t-s}}, \\
    \module{\partial_y u(t,x,y) - \partial_y u(s,x,y)} & \leq C \left(1 + \norm{D^2 u_0}{\infty}^2 \right) \sqrt{\module{t-s}}
   \end{split}
 \end{equation}
 for all $(x,y) \in \R^d \times \R$ and $t, \, s \in [0,T]$.
\end{thm}
\begin{proof}
 Since $\nu > 0$, the existence directly follows from \cite[Theorem V.8.1]{Ladyzhenskaia1968}. Moreover, the uniqueness is a consequence of the comparison principle \cref{thm:comparison}. Finally, the estimate \eqref{eq:HJB_estimate_1} follows from Propositions \ref{prop:bound_gradient}, \ref{prop:bound_ut}, \ref{prop:bound_uxx} and \ref{prop:bound_uxy} and Lemmata \ref{lem:bound_u} and \ref{lem:bound_uyy} below, while \eqref{eq:HJB_estimate_2} is deduced from \cref{prop:holder_gradient} below.
\end{proof}

\begin{figure}
 \resizebox{\linewidth}{!}{\begin{tikzpicture}[
  font=\footnotesize,
  execute at begin node={\hyphenpenalty=10000\exhyphenpenalty=10000},
  >={Stealth[length=1.5mm,width=1.2mm]},
  est/.style={fill=white, line width=0.6pt, rounded corners=2pt, align=flush center,
              inner xsep=8pt, inner ysep=4pt, minimum height=0.95cm},
  bU/.style={est, draw=black, text width=42.5pt},
  bG/.style={est, draw=black, text width=82.5pt},
  bT/.style={est, draw=black, text width=82.5pt},
  bS/.style={est, draw=black, text width=120.5pt},
  bF/.style={est, draw=black, line width=0.9pt, inner xsep=3pt},
  dep/.style={->, line width=0.6pt, draw=black},
  tab/.style={draw=black, line width=1pt, fill=white, rounded corners=3pt,
              inner xsep=4pt, inner ysep=2pt, font=\footnotesize},
  grp/.style={rounded corners=4pt, inner xsep=7pt, inner ysep=6pt, line width=1pt, draw=black, fill=white},
]
\def\rowgap{2.0cm}

\node[bU] (Bu) at (0,0) {$\|u\|_\infty\le C$\\ {comparison}};

\node[bG, anchor=west] (Bx) at ($(Bu.east)+(15pt,0)$)
  {$\|\nabla_x u\|_\infty\le C$\\ {Bernstein's method using ellipticity}};
\node[bG] (By) at ($(Bx)+(0,-\rowgap)$)
  {$\|\partial_y u\|_\infty\le C$\\ {comparison on $\partial_y u$}};
\node[bT] (Bt) at ($(Bx)+(0,\rowgap)$)
  {$\|\partial_t u\|_\infty\le C$\\ {time-shift} \\ $+$ \\ {comparison}};
\coordinate (gpad) at ($(By.south)+(0,-3pt)$);
\begin{scope}[on background layer]\node[grp, fit=(Bx)(By)(gpad)] (grad) {};\end{scope}
\node[tab] (gradlbl)
  at (grad.south) {$\|\nabla u\|_\infty\le C$};

\coordinate (f2) at ($(grad.east)+(7pt,0)$);
\node[bS, anchor=west] (Bxy) at ($(f2|-Bx)+(12pt,0)$)
  {$\|\nabla_x\partial_y u\|_\infty\le C$\\ {Bernstein on $\partial_y u$ using ellipticity}};
\node[bS] (Bxx) at ($(Bxy)+(0,\rowgap)$)
  {$\|D_x^2u\|_\infty\le C$\\ {semiconcavity $+$ ellipticity}};
\node[bS] (Byy) at ($(Bxy)+(0,-\rowgap)$)
  {$\|\partial_y^2u\|_\infty\le C\bigl(1+\|\nabla_x\partial_y u\|_\infty^2\bigr)$\\
   {comparison on $\partial_y^2 u$}};
\coordinate (spad) at ($(Byy.south)+(0,-3pt)$);
\coordinate (stop) at ($(Bxx.north)+(0,4pt)$);
\begin{scope}[on background layer]\node[grp, fit=(Bxx)(Bxy)(Byy)(spad)(stop)] (second) {};\end{scope}

\node[tab] (secondlbl)
  at (second.south) {$\|D^2u\|_\infty\le C$};
\node[bF, anchor=west] (E3) at ($(second.east|-Bxy)+(12pt,0)$)
  {$\|\nabla u(t)-\nabla u(s)\|_\infty \le C\,|t-s|^{1/2}$\\
   {comparison with barriers on $\nabla u$}};

\coordinate (f1) at ($(Bu.east)+(4.5pt,0)$);
\draw[dep] (Bu.east) -- (Bx.west);
\draw[dep] (f1) -- (f1|-Bt) -- (Bt.west);
\draw[dep] (By.north) -- (Bx.south);
\draw[dep] ([xshift=-6mm]grad.north) -- ([xshift=-6mm]Bt.south);
\draw[dep] (grad.east|-Bxy) -- (Bxy.west);
\draw[dep] (f2|-Bxy) -- (f2|-Bxx) -- (Bxx.west);
\coordinate (l1) at ($(Bt.north)+(0,0.5)$);
\draw[dep] ([xshift=9mm]Bt.north) |- ([xshift=4mm]Bxx.north west|-l1) -- ([xshift=4mm]Bxx.north west);

\draw[dep] (Bxx.south) -- (Bxy.north);
\draw[dep] (Byy.north) -- (Bxy.south);

\draw[dep] (second.east|-E3) -- (E3.west);
\coordinate (l3) at ($(gradlbl.south)+(0,-10pt)$);
\draw[dep] ($(grad.south east)+(-6pt,0)$) |- ($(E3.south|-l3)$) -- (E3.south);

\end{tikzpicture}}
 \caption{Proof strategy for \cref{thm:HJB_estimate}.}
 \label{fig:estimates_HJ}
\end{figure}

\subsection{Estimates uniform in $\nu$}
\label{section:unif_estimates}

We start with the following easy consequence of the comparison principle.
\begin{lem}[Estimate on $u$]\label{lem:bound_u}
 Assume \ref{h:diffusion}, \ref{h:hamiltonian} and \ref{h:data} and let $$u \in C^{1,2,2}((0,T) \times \R^{d} \times \R) \cap C_b([0,T] \times \R^{d} \times \R)$$ be a solution to \eqref{eq:HJ} with $\nabla u \in C_b([0,T] \times \R^d \times \R; \R^{d+1})$. Then
 \[
    \norm{u}{\infty} \leq \norm{u_0}{\infty} + C_\bF T.
 \]
\end{lem}
\begin{proof}
 The result directly follows from the comparison principle \cref{thm:comparison} with
 \begin{equation*}
    \bH(t,(x,y),(p_x,p_y)) = \bF(t,x,p_x) + c(t,x) p_y,
   \end{equation*}
   noticing that the functions
   \[
    [0,T] \times \R^d \times \R \ni (t,x,y) \mapsto \pm \norm{u_0}{\infty} \pm C_\bF t \in \R
   \]
  are super- and sub-solutions to \eqref{eq:HJ}, respectively.
\end{proof}

Our next step is to prove a gradient estimate for solutions to \eqref{eq:HJ}. For uniformly parabolic equations, such estimates are standard under the assumption \ref{h:hamiltonian} (see \cite{L1996} for instance), but the resulting bound would depend on $\nu$ and prevent us from passing to the limit $\nu \to 0$. On the other hand, Lipschitz estimates for viscosity solutions to second-order Hamilton--Jacobi equations with degenerate diffusion typically require some form of coercivity of the Hamiltonian \cite{B1991,AT2015,LN2016}, which cannot be assumed in our case because of the linear transport term in $\partial_y u$. We are therefore going to proceed by splitting the $x$ and $y$ parts of the gradient estimate. Using the linearity of the equation with respect to $\partial_y u$, we are going to propagate the regularity of the initial condition. Then, since the equation is uniformly parabolic with respect to $x$ and the nonlinearity only affects $\nabla_x u$, we are going to complete the gradient estimate by leveraging Bernstein's method.
\begin{prop}[Estimate on $\nabla u$]\label{prop:bound_gradient}
 Assume \ref{h:diffusion}, \ref{h:hamiltonian} and \ref{h:data} and let $\bar \nu > 0$ be such that $0 < \nu \leq \bar \nu$. Let also $\alpha \in (0,1)$ and $u \in C_{\loc}^{1+\alpha/2,2+\alpha,2+\alpha}((0,T] \times \R^{d} \times \R) \cap C_b([0,T] \times \R^{d} \times \R)$ be a solution to \eqref{eq:HJ} such that $\nabla u \in C_b([0,T] \times \R^{d} \times \R; \R^{d+1})$ and $D^2 u \in C_b([0,T] \times \R^{d} \times \R; \Spazo(d+1))$. Assume that
 \[
  \norm{u}{\infty} \leq M
 \]
 for some $M > 0$. Then there exists $L > 0$, depending only on $M$, $\norm{\nabla u_0}{\infty}$, $\norm{\nabla c}{\infty}$, $C_{\bF}$, $\sigma_0$, $\norm{DA}{\infty}$, $T$ and $d$, such that
 \[
   \norm{\nabla u}{\infty} \leq L.
 \]
\end{prop}
\begin{proof}
   Notice that from \ref{h:diffusion}, \ref{h:hamiltonian} and \ref{h:data}, we may apply \cref{lem:bootstrap} with
   \begin{equation*}
    \bH(t,(x,y),(p_x,p_y)) = \bF(t,x,p_x) + c(t,x) p_y
   \end{equation*}
   to deduce that
   \begin{equation}\label{eq:uy}
    \begin{cases}
      \partial_t u_y - \tr\left(A(x) D_x^2 u_y \right) - \nu \partial_y^2 u_y + \bF_p(t,x,\nabla_x u)\cdot \nabla_x u_y + c(t,x) \partial_y u_y = 0 \quad  \textnormal{in $Q_T$}, \\
      u_y(0,\cdot,\cdot) = \partial_y u_0 \quad \textnormal{in $\R^d \times \R$}
    \end{cases}
   \end{equation}
   and
   \begin{equation}\label{eq:ui}
    \begin{cases}
     \begin{split}
      \partial_t u_i - \tr \left(A(x) D_x^2u_i \right) - & \nu \partial_y^2 u_i + \bF_p(t,x,\nabla_x u) \cdot \nabla_x u_i + c(t,x) \partial_y u_i \\ & \quad = \tr\left(A_i(x) D_x^2 u \right) - \bF_{x_i}(t,x,\nabla_x u) - \partial_{x_i} c(t,x) u_y
      \end{split}\quad \textnormal{in } Q_T,\\
      u_i(0,\cdot,\cdot) = \partial_{x_i} u_0 \quad \textnormal{in $\R^d \times \R$}
    \end{cases}
   \end{equation}
  where $u_y = \partial_y u$ and $u_i = \partial_{x_i} u$ belong to $C^{1,2}((0,T] \times \R^d \times \R) \cap C_b([0,T] \times \R^d \times \R)$ and $A_i = \partial_{x_i} A$.

  Notice that $[0,T] \times \R^d \times \R \ni(t,x,y) \mapsto \pm \norm{\partial_y u_0}{\infty} \in \R$ are super- and sub-solutions to \eqref{eq:uy}, respectively, and we deduce from the comparison principle \cref{thm:comparison}-\ref{item:comparison_2} with $\bH(t,(x,y),(p_x,p_y)) = \bF_p(t,x,\nabla_x u(t,x,y))\cdot p_x + c(t,x) p_y$ that
  \begin{equation}\label{eq:bound_gradient_9}
   \norm{\partial_y u}{\infty} \leq \norm{\partial_y u_0}{\infty}.
  \end{equation}
   In order to estimate $\nabla_x u$, we set
   \begin{align*}
    R_0(t,x,y) & \triangleq \bF_p(t,x,\nabla_x u(t,x,y)) \cdot \nabla_x u (t,x,y) - \bF(t,x,\nabla_x u(t,x,y)) \\
    R_i(t,x,y) & \triangleq - \bF_{x_i}(t,x,\nabla_x u(t,x,y)) - \partial_{x_i} c(t,x) u_y(t,x,y)
   \end{align*}
   for $1 \leq i \leq d$. Observe, using \ref{h:hamiltonian} and \eqref{eq:bound_gradient_9}, that
   \[
    \norm{R_i}{\infty} \leq C \left (1 + \norm{\nabla_x u}{\infty}^2 \right) \quad \textnormal{for every $0 \leq i \leq d$.}
   \]
   The bound on $\nabla_x u$ then follows from an application of \cref{lem:bernstein} with $b = (\bF_p(\cdot, \cdot, \nabla_x u),c)$, $v = u$, $v_i = u_i$, $v_0 = u_0$, $v_0^i = \partial_{x_i} u_0$, $K_0 = M$ and $K_1 = K_2 = dC$.
\end{proof}

The previous gradient estimate allows us to deduce a time derivative estimate.
\begin{prop}[Estimate on $\partial_t u$]\label{prop:bound_ut}
  Assume \ref{h:diffusion}, \ref{h:hamiltonian} and \ref{h:data}. Let $\bar \nu > 0$ be such that $0 < \nu \leq \bar \nu$ and let $u \in C^{1,2,2}((0,T] \times \R^{d} \times \R) \cap C_b([0,T] \times \R^{d} \times \R)$ be a solution to \eqref{eq:HJ} such that $\nabla u \in C_b([0,T] \times \R^{d} \times \R; \R^{d+1})$ and $D^2 u \in C_b([0,T] \times \R^{d} \times \R; \Spazo(d+1))$. Assume that
  \[
    \norm{u}{\infty} \leq M \quad \textnormal{and}\quad \norm{\nabla u}{\infty} \leq L,
  \]
  for some $M, \, L > 0$. Then there exists $L' > 0$, depending only on $M$, $L$, $\bar \nu$, $\norm{u_0}{\infty}$, $\norm{\nabla u_0}{\infty}$, $\norm{c}{\infty}$, $\norm{\partial_t c}{\infty}$, $\norm{A}{\infty}$, $T$ and $C_{\bF}$ such that
 \[
   \norm{\partial_t u}{\infty} \leq L'\left(1 + \norm{D^2 u_0}{\infty} \right).
 \]
\end{prop}
\begin{proof}
 The result directly follows from \cref{prop:estimate_vt} with
 \[
   \bH(t,(x,y),(p_x,p_y)) = \bF(t,x,p_x) + c(t,x) p_y. \qedhere
 \]
\end{proof}

Our goal is now to prove the second-order estimate in \eqref{eq:HJB_estimate_1}. Such estimates exist for nondegenerate equations (see \cite{L1996}) but the resulting constant would depend on $\nu$. In order to obtain estimates that are uniform in $\nu$, we are going to proceed in three steps, distinguishing the cases of the partial Hessian $D_x^2 u$, the second derivative $\partial_y^2 u$ and the mixed derivatives $\nabla_x \partial_{y} u$. We start with the estimate on $D_x^2 u$ that combines the semiconcavity estimate in \cref{thm:semiconcavity} with an argument that allows us to recover a two-sided estimate by using the nondegeneracy of the diffusion with respect to the partial Hessian. This is essentially an adaptation of an argument used in \cite{EF1979,E1982} (see also \cite[Proposition 9.3]{CC1995}).
\begin{prop}[Estimate on $D^2_x u$]\label{prop:bound_uxx}
  Assume \ref{h:diffusion}, \ref{h:hamiltonian} and \ref{h:data} and let $$u \in C^{1,2,2}((0,T] \times \R^{d} \times \R) \cap C_b([0,T] \times \R^{d} \times \R)$$ be a solution to \eqref{eq:HJ} such that $$\nabla u \in C_b([0,T] \times \R^{d} \times \R; \R^{d+1}) \quad \textnormal{and} \quad D^2 u \in C_b([0,T] \times \R^{d} \times \R; \Spazo(d+1)).$$ Let $L, \bar \nu > 0$ be such that $0 < \nu \leq \bar \nu$ and
  \[
   \norm{\nabla u}{\infty} \leq L.
  \]
  Then there exists $K > 0$, depending only on $C_{\bF}$, $\sigma_0$, $\norm{A}{W^{2,\infty}}$, $\norm{c}{W^{2,\infty}}$, $\norm{\partial_t c}{\infty}$, $L$, $\norm{u_0}{W^{1,\infty}}$, $\bar \nu$ and $T$, such that
 \[
   \norm{D^2_x u}{\infty} \leq K\left(1 + \norm{D^2 u_0}{\infty} \right).
 \]
\end{prop}

\begin{proof}
 Using \ref{h:hamiltonian} and \cref{rem:semiconcavity}, we may apply \cref{thm:semiconcavity} with
 \[
   \bH(t,(x,y),(p_x,p_y)) = \bF(t,x,p_x) + c(t,x) p_y
 \]
 to deduce that there exists $C > 0$, depending only on $C_\bF$, $\norm{A}{W^{2,\infty}}$, $\norm{u_0}{W^{1,\infty}}$, $L$ and $T$, such that
 \begin{equation}
  u(t,x+h_1,y+h_2) + u(t,x-h_1, y-h_2) - 2u(t,x,y) \leq C\left(1 + \norm{D^2 u_0}{\infty} \right) \module{(h_1,h_2)}^2
 \end{equation}
 for all $(t,x,y) \in Q_T$ and $(h_1,h_2) \in \R^{d} \times \R$. In particular
 \[
  D_x^2 u \leq C \left(1 + \norm{D^2 u_0}{\infty} \right) I_{d} \quad \textnormal{and} \quad \partial_y^2 u \leq C \left(1 + \norm{D^2 u_0}{\infty} \right).
 \]
 Since
 \[
    \tr\left(A(x) D^2_x u \right) \leq \norm{A}{\infty} \sum_{\mu \in \mathrm{sp}(D_x^2 u) \cap \R_+} \mu + \sigma_0^2 \sum_{\mu \in \mathrm{sp}(D_x^2 u) \cap \R_-} \mu,
 \]
 we observe that \eqref{eq:HJ} and the bound $\norm{\partial_t u}{\infty} \leq L'(1 + \norm{D^2 u_0}{\infty})$ given by \cref{lem:bound_u} and \cref{prop:bound_ut} yield
 \begin{align*}
    \sigma_0^2 \bar \mu & \geq \partial_t u - \norm{A}{\infty} \left[\sum_{\mu \in \mathrm{sp}(D^2_x u(t,x,y))\cap \R_+} \mu  \right]\\
    & \quad - \nu \partial_y^2 u(t,x,y) + \bF(t,x,\nabla_x u(t,x,y)) + c(t,x) \partial_y u(t,x,y) \\
    & \geq - \left( C((d-1) \norm{A}{\infty} + \bar \nu) + L' \right)\left(1 + \norm{D^2 u_0}{\infty} \right) - C_{\bF}(1 + L^2) - \norm{c}{\infty} L \\
    & \geq -C'\left(1 + \norm{D^2 u_0}{\infty} \right)
 \end{align*}
 for all $\bar \mu \in \mathrm{sp}(D^2_x u(t,x,y)) \cap \R_-$ and $(t,x,y) \in Q_T$, where
 \[
  C' \triangleq C((d-1) \norm{A}{\infty} + \bar \nu) + L' + C_{\bF}(1 + L^2) + \norm{c}{\infty} L.
 \]
 We conclude that
 \[
  \norm{D^2_x u}{\infty} \leq \max\{C,C'/\sigma_0^2\}\left(1 + \norm{D^2 u_0}{\infty} \right). \qedhere
 \]
\end{proof}

In the next simple step, we prove that the second derivative $\partial_y^2 u$ can be estimated in terms of the mixed derivatives in $\nabla_x \partial_y u$.
\begin{lem}[Estimate on $\partial_y^2 u$]\label{lem:bound_uyy}
 Assume \ref{h:diffusion}, \ref{h:hamiltonian} and \ref{h:data}, let $\bar \nu > 0$ be such that $0 < \nu \leq \bar \nu$ and let $\alpha \in (0,1)$. Let $u \in C_{\loc}^{1+\alpha/2,2+\alpha,2+\alpha}((0,T] \times \R^{d} \times \R) \cap C_b([0,T] \times \R^{d} \times \R)$ be a solution to \eqref{eq:HJ} such that $\nabla u \in C_b([0,T] \times \R^{d} \times \R ; \R^{d+1})$ and $D^2 u \in C_b([0,T] \times \R^{d} \times \R; \Spazo(d+1))$. Then we have
 \[
   \norm{\partial_y^2 u}{\infty} \leq \norm{\partial_y^2 u_0}{\infty} + C_{\bF}T \norm{\nabla_x \partial_y u}{\infty}^2.
 \]
\end{lem}
\begin{proof}
  Using \ref{h:diffusion}, \ref{h:hamiltonian} and \ref{h:data}, we deduce from \cref{lem:bootstrap} with
   \begin{equation*}
    \bH(t,(x,y),(p_x,p_y)) = \bF(t,x,p_x) + c(t,x) p_y
   \end{equation*}
   that $w \triangleq \partial_y^2 u \in C^{1,2,2}((0,T] \times \R^{d} \times \R)$ and we have
   \begin{multline}\label{eq:uyy}
      \partial_t w - \tr\left(A(x) D^2_x w\right) - \nu \partial_y^2 w + \bF_p(t,x,\nabla_x u)\cdot \nabla_x w + c(t,x) \partial_y w \\ = - \left \langle \bF_{pp}(t,x,\nabla_x u) \nabla_x u_y, \nabla_x u_y \right \rangle \quad \textnormal{in } Q_T,
   \end{multline}
   where $u_y = \partial_y u$. The conclusion then follows from \ref{h:hamiltonian} and the comparison principle \cref{thm:comparison}-\ref{item:comparison_2} with
   \[
    \bH(t,(x,y),(p_x,p_y)) = \bF_p(t,x,\nabla_x u(t,x,y)) \cdot p_x + c(t,x) p_y + \left \langle \bF_{pp}(t,x,\nabla_x u) \nabla_x u_y, \nabla_x u_y \right \rangle,
   \]
   since the functions
   \[
    [0,T] \times \R^d \times \R \ni (t,x,y) \mapsto \pm \norm{\partial_y^2 u_0}{\infty} \pm C_\bF \norm{\nabla_x \partial_y u}{\infty}^2 t \in \R
   \]
   are super- and sub-solutions to \eqref{eq:uyy}, respectively.
\end{proof}

We now conclude the second-order estimate by proving that the mixed derivatives in $\nabla_x \partial_y u$ are bounded by estimates on $\norm{D_x^2 u}{\infty}$. Since we proved that the latter was bounded in \cref{prop:bound_uxx}, this yields the full second-order estimate in \eqref{eq:HJB_estimate_1}. The proof relies on Bernstein's method applied to the equation satisfied by $\partial_y u$.
\begin{prop}[Estimate on $\nabla_x \partial_y u$]\label{prop:bound_uxy}
  Assume \ref{h:diffusion}, \ref{h:hamiltonian} and \ref{h:data}, let $\bar \nu > 0$ be such that $0 < \nu \leq \bar \nu$ and let $\alpha \in (0,1)$. If $u \in C_{\loc}^{1+\alpha/2,2+\alpha,2+\alpha}((0,T] \times \R^{d} \times \R) \cap C_b([0,T] \times \R^{d} \times \R)$ is a solution to \eqref{eq:HJ} such that $\nabla u \in C_b([0,T] \times \R^{d} \times \R; \R^{d+1})$ and $D^2 u \in C_b([0,T] \times \R^{d} \times \R; \Spazo(d+1))$ and if $K,\, L > 0$ are such that
  \[
    \norm{\nabla u}{\infty} \leq L \quad \textnormal{and} \quad \norm{D_x^2 u}{\infty} \leq K,
  \]
  then there exists $K' > 0$, depending only on $C_{\bF}$, $\norm{\nabla c}{\infty}$, $\sigma_0$, $\norm{DA}{\infty}$, $K$, $L$, $\norm{u_0}{W^{1,\infty}}$, $\bar \nu$ and $T$, such that
 \[
   \norm{\nabla_x \partial_y u}{\infty} \leq K' \left (1 + K + \norm{D^2 u_0}{\infty} \right ).
 \]
\end{prop}

\begin{proof}
 Using \ref{h:diffusion}, \ref{h:hamiltonian} and \ref{h:data}, we deduce from \cref{lem:bootstrap} with
   \begin{equation*}
    \bH(t,(x,y),(p_x,p_y)) = \bF(t,x,p_x) + c(t,x) p_y
   \end{equation*}
   that $u_y \triangleq \partial_y u$ and $w_i \triangleq \partial^2_{x_iy} u$ belong to $C^{1,2,2}((0,T] \times \R^{d} \times \R)$, that $u_y$ satisfies \eqref{eq:uy} and that
   \begin{multline}\label{eq:uxy}
      \partial_t w_i - \tr\left(A(x) D_x^2 w_i \right) - \nu \partial_y^2 w_i + \bF_p(t,x,\nabla_x u)\cdot \nabla_x w_i + c(t,x) \partial_y w_i  \\
       = \tr\left(A_i(x) D_x^2 u_y \right) + R_i(t,x,y)
   \end{multline}
   in $Q_T$, where $u_i = \partial_{x_i} u$, $u_{yy} = \partial_y^2 u$, $A_i = \partial_{x_i} A$ and
   \[
    R_i(t,x,y) \triangleq  - \left \langle \bF_{pp}(t,x,\nabla_x u) \nabla_x u_y, \nabla_x u_i \right \rangle - \bF_{x_ip}(t,x,\nabla_x u) \cdot \nabla_x u_y - \partial_{x_i} c(t,x) u_{yy}
   \]
   for $1 \leq i \leq d$. Using \ref{h:hamiltonian}, \cref{lem:bound_uyy} and the bounds on $\nabla_x u$ and $D_x^2 u$, we deduce that
   \begin{align*}
    \norm{R_i}{\infty} & \leq \left( C_{\bF}(1 + L + K) + \norm{\nabla c}{\infty} \norm{\partial_y^2 u_0}{\infty} \right) \left(1 + \norm{\nabla_x u_y}{\infty}\right) \\
    & \quad + C_{\bF} T \norm{\nabla c}{\infty} \norm{\nabla_x u_y}{\infty}^2.
   \end{align*}
  The conclusion then follows from an application of \cref{lem:bernstein} with $v = u_y$, $v_i = w_i$, $R_0 = 0$, $b = (\bF_p(\cdot, \cdot, \nabla_x u), c)$, $v_0 = \partial_y u_0$, $v_0^i = \partial_{x_i} \partial_y u_0$, $K_0 = L$, $K_1 = d \, C_{\bF} T \norm{\nabla c}{\infty}$ and
  \[
   K_2 = d( C_{\bF}(1 + L + K) + \norm{\nabla c}{\infty} \norm{\partial_y^2 u_0}{\infty}). \qedhere
  \]
 \end{proof}

 Finally we conclude with the proof of \eqref{eq:HJB_estimate_2}.
 \begin{prop}[Hölder in time continuity of the gradient]\label{prop:holder_gradient}
  Assume \ref{h:diffusion}, \ref{h:hamiltonian} and \ref{h:data}, let $\bar \nu > 0$ be such that $0 < \nu \leq \bar \nu$ and let $\alpha \in (0,1)$. If $$u \in C_{\loc}^{1+\alpha/2,2+\alpha,2+\alpha}((0,T] \times \R^{d} \times \R) \cap C_b([0,T] \times \R^{d} \times \R)$$ is a solution to \eqref{eq:HJ} such that $$\nabla u \in C_b([0,T] \times \R^{d} \times \R; \R^{d+1}) \quad \textnormal{and} \quad D^2 u \in C_b([0,T] \times \R^{d} \times \R; \Spazo(d+1))$$ and if $L > 0$ is such that
  \[
    \norm{\nabla u}{\infty} \leq L,
  \]
  then there exists $C > 0$, depending only on $C_{\bF}$, $L$, $\norm{A}{W^{1,\infty}}$, $\norm{c}{W^{1,\infty}}$, $\bar \nu$ and $d$, such that
 \begin{align*}
   \module{\nabla_x u(t,x,y) - \nabla_x u(s,x,y)} & \leq C\left(1 + \norm{D^2_x u}{\infty} + \norm{\nabla_x \partial_y u}{\infty} \right) \sqrt{\module{t-s}}, \\
   \module{\partial_y u(t,x,y) - \partial_y u(s,x,y)} & \leq C\left(1 + \norm{\partial^2_y u}{\infty} + \norm{\nabla_x \partial_y u}{\infty} \right) \sqrt{\module{t-s}}
 \end{align*}
 for every $(x,y) \in \R^d \times \R$ and $t, \, s \in [0,T]$.
\end{prop}

\begin{proof}
 Using \ref{h:diffusion}, \ref{h:hamiltonian}, \ref{h:data} and $\nu > 0$, we may apply \cref{lem:bootstrap} with
 \[
    \bH(t,(x,y),(p_x,p_y)) = \bF(t,x,p_x) + c(t,x) p_y
 \]
 to deduce that $u_y \triangleq \partial_y u$ and $u_i \triangleq \partial_{x_i} u$, $1 \leq i \leq d$, belong to $C^{1,2,2}((0,T] \times \R^{d}\times \R)$ and satisfy
 \begin{equation}\label{eq:holder_gradient_uy}
    \partial_t u_y - \tr\left(A(x) D_x^2 u_y \right) - \nu \partial_y^2 u_y + \bF_p(t,x,\nabla_x u)\cdot \nabla_x u_y + c(t,x) \partial_y u_y = 0
 \end{equation}
 and
 \begin{multline}\label{eq:holder_gradient_ui}
    \partial_t u_i - \tr \left(A(x) D_x^2 u_i \right) - \nu \partial_y^2 u_i + \bF_p(t,x,\nabla_x u) \cdot \nabla_x u_i + c(t,x) \partial_y u_i \\ = \tr\left(A_i(x) D_x^2 u \right) - \bF_{x_i}(t,x,\nabla_x u) - \partial_{x_i} c(t,x) u_y
 \end{multline}
 in $Q_T$, where $A_i = \partial_{x_i} A$.
 Using \cref{prop:estimate_holder}, with
 \begin{multline*}
   \bH(t,(x,y),(p_x,p_y)) \triangleq \bF_p(t,x, \nabla_x u(t,x,y)) \cdot p_x + c(t,x) p_y - \tr\left(A_i(x) D_x^2 u(t,x,y) \right) \\ + \bF_{x_i}(t,x,\nabla_x u(t,x,y)) + \partial_{x_i} c(t,x) u_y(t,x,y)
 \end{multline*}
 we obtain a constant $C_0 > 0$ such that
 \[
    \module{u_i(t,x,y) - u_i(s,x,y)} \leq C_0\left(1 + \norm{D^2_x u}{\infty} + \norm{\nabla_x \partial_y u}{\infty} \right) \sqrt{\module{t-s}}
 \]
 for every $(x,y) \in \R^{d+1}$ and $t, \, s \in [0,T].$
 Similarly, we also obtain
 \[
    \module{u_y(t,x,y) - u_y(s,x,y)} \leq C_0\left(1 + \norm{\partial^2_y u}{\infty} + \norm{\nabla_x \partial_y u}{\infty} \right) \sqrt{\module{t-s}}
 \]
  for every $(x,y) \in \R^{d+1}$ and $t, \, s \in [0,T].$
\end{proof}

\subsection{Vanishing viscosity limit}
\label{section:vanishing_viscosity}
In this section we consider sequences $(\nu^k)_{k \in \N} \subset (0,+\infty)$, $(\bF^k)_{k \in \N} \subset C([0,T] \times \R^d \times \R^d)$ and $(u_0^k)_{k \in \N} \subset C_b(\R^d \times \R)$ such that $\nu^k \xrightarrow{k \to \infty} 0$ and
\[
 \bF^k \xrightarrow{k \to \infty} \bF \quad \textnormal{and} \quad u_0^k \xrightarrow{k \to \infty} u_0
\]
locally uniformly. For each $k \in \N$, we consider $u^k$ the unique classical solution to
\begin{equation}\label{eq:HJB_k}
 \begin{cases}
  \partial_t u^k - \tr\left(A(x) D^2_x u^k \right) - \nu^k \partial_y^2 u^k + \bF^k(t,x,\nabla_x u^k) + c(t,x) \partial_y u^k = 0, \\
  u^k(0,x,y) = u_0^k(x,y).
 \end{cases}
\end{equation}
Using \cref{thm:HJB_estimate}, it is straightforward to prove that $u^k$ converges to a viscosity solution $u$ to the degenerate HJB equation
\begin{equation}\label{eq:HJB_degenerate}
 \begin{cases}
  \partial_t u - \tr\left(A(x) D^2_x u \right) + \bF(t,x,\nabla_x u) + c(t,x) \partial_y u = 0, \\
  u(0,x,y) = u_0(x,y).
 \end{cases}
\end{equation}
We refer to \cite[Section 6]{CIL1992} for more details. In the following result we prove that $u$ is actually a classical solution to \eqref{eq:HJB_degenerate}. Let us briefly explain the underlying idea. The key observation is that the degeneracy in \eqref{eq:HJB_degenerate} only affects the variable $y$, which appears only through the linear transport term $c(t,x)\partial_y u$, while the equation is uniformly parabolic with respect to $x$. For a fixed $y \in \R$, the function $v_y \triangleq u(\cdot,\cdot,y)$ therefore solves a uniformly parabolic equation in $(t,x)$ whose right-hand side is Hölder continuous thanks to the uniform bounds in \cref{thm:HJB_estimate}, which allow for standard Schauder estimates in $(t,x)$. Moreover, this right-hand side depends on $y$ only through $\nabla u$, which is Lipschitz continuous in $y$ uniformly in $(t,x)$. We can therefore transfer this regularity with respect to the parameter $y$ to $\partial_t v_y$ and $D^2_x v_y$ by applying the Schauder estimates to the difference $v_{y_1} - v_{y_2}$. The only difficulty when passing to the limit is the term $\nu^k \partial_y^2 u^k$, whose regularity is not controlled uniformly in $k$. We deal with this issue by averaging in $y$, using Steklov averages of $u^k$ in $y$. Note that the result relies on the smoothness of the initial condition, which is key to obtaining the second-order estimates with respect to $y$ in \cref{thm:HJB_estimate}. If the initial condition is merely Lipschitz continuous with respect to $y$, there may exist viscosity solutions to \eqref{eq:HJB_degenerate} that are not classical solutions. For instance, if $d = 1$, $A = 1$, $\bF = 0$, $c = 1$ and $u_0(x,y) = \module{y}$, the function $u(t,x,y) = \module{y - t}$ is the unique viscosity solution to \eqref{eq:HJB_degenerate}, but it is not differentiable on $\{y = t\}$.

\begin{thm}\label{thm:vanishing_viscosity}
 Consider sequences
 \[
  (\nu^k)_{k \in \N} \subset (0,+\infty), \quad (\bF^k)_{k \in \N} \subset C([0,T] \times \R^d \times \R^d) \quad \textnormal{and} \quad (u_0^k)_{k \in \N} \subset C_b(\R^d \times \R).
 \]
 Let $u^k \in C^{1,2,2}((0,T) \times \R^d \times \R) \cap C_b([0,T] \times \R^d \times \R)$ be a classical solution to \eqref{eq:HJB_k} for each $k \in \N$. Assume that
 \begin{enumerate}[label={\rm(\roman*)}]
  \item \ref{h:diffusion} holds and $\nu^k \xrightarrow{k \to \infty} 0$;
  \item each $\bF^k$ satisfies \ref{h:hamiltonian}, uniformly with respect to $k \in \N$, and $\bF^k \xrightarrow{k \to \infty} \bF$ locally uniformly;
  \item we have $u_0^k \in C^3_b(\R^d \times \R)$ and
  \[
    \norm{u_0^k}{\infty} + \norm{\nabla u_0^k}{\infty} + \norm{D^2 u_0^k}{\infty} \leq C_0
  \]
  for some $C_0 > 0$ independent of $k \in \N$ and $u_0^k \xrightarrow{k \to \infty} u_0$ locally uniformly;
  \item we have $c \in C^{3}_b([0,T] \times \R^d)$.
 \end{enumerate}
 Then there exists $u \in C^{1,2,1}((0,T) \times \R^d \times \R) \cap C_b([0,T] \times \R^d \times \R)$ such that
 \[
    \lim_{k \to \infty} \sup_{\substack{ t \in [0,T] \\ (x,y) \in \bar B_{\R^d \times \R}(0,R)}} \module{u(t,x,y) - u^k(t,x,y)} + \module{\nabla u(t,x,y) - \nabla u^k(t,x,y)} = 0
 \]
 for every $R > 0$ and $u$ is the unique classical solution to \eqref{eq:HJB_degenerate}.
\end{thm}

\begin{proof}
 Observe first that since $\nu^k \xrightarrow{k \to \infty} 0$, there exists $\bar \nu > 0$ such that $\nu^k \leq \bar \nu$ for all $k \in \N$. We may therefore apply \cref{thm:HJB_estimate} to deduce that there exists $K > 0$, independent of $k \in \N$, such that
 \begin{equation}\label{eq:vv_2}
  \begin{split}
   \norm{u^k}{\infty} + \norm{\partial_t u^k}{\infty} + \norm{\nabla u^k}{\infty} + \norm{D^2 u^k}{\infty} & \leq K, \\
   \sup_{\substack{(t,x,y), (t',x',y') \in [0,T] \times \R^d \times \R \\ (t,x,y) \neq (t',x',y')}} \frac{\module{\nabla u^k(t,x,y) - \nabla u^k(t',x',y')}}{\sqrt{\module{t - t'}} + \module{x - x'} + \module{y - y'}} & \leq K
  \end{split}
 \end{equation}
 for all $k \in \N$. Therefore, using the Arzelà--Ascoli theorem, up to extraction of a subsequence, there exists $u \in C^{0,1,1}([0,T] \times \R^d \times \R)$ such that
 \begin{equation}\label{eq:vv_1}
 \lim_{k \to \infty} \sup_{\substack{ t \in [0,T] \\ (x,y) \in \bar B_{\R^d \times \R}(0,R)}} \module{u(t,x,y) - u^k(t,x,y)} + \module{\nabla u(t,x,y) - \nabla u^k(t,x,y)} = 0
 \end{equation}
 for every $R > 0$.
 We now prove that $u$ is a classical solution to \eqref{eq:HJB_degenerate}.
 For each $h > 0$, consider the Steklov average
 \[
    u_h^k(t,x,y) \triangleq \frac{1}{2h} \int_{-h}^h u^k(t,x,y+\tau) \mathrm{d}\tau.
 \]
 Fix $y_0 \in \R$ and notice that the function $v_h^k \colon [0,T] \times \R^d \to \R$ defined by $v_h^k(t,x) \triangleq u_h^k(t,x,y_0)$ is a classical solution to
 \begin{equation}
  \begin{cases}
  \begin{split}
   \partial_t v_h^k - \tr\left(A(x) D_x^2 v_h^k \right) & = g_h^k(t,x) + \nu^k \partial_y^2 u_h^k(t,x,y_0) - c(t,x) \partial_y u_h^k(t,x,y_0),
   \end{split}\\
   v_h^k(0,x) = (2h)^{-1}\int_{-h}^h u_0^k(x,y_0 + \tau) \mathrm{d}\tau,
  \end{cases}
 \end{equation}
 where
 \[
    g_h^k(t,x) \triangleq - \frac{1}{2h} \int_{-h}^h \bF^k(t,x, \nabla_x u^k(t,x,y_0 + \tau)) \mathrm{d}\tau.
 \]
 Using \eqref{eq:vv_2} and \ref{h:hamiltonian}, we have
 \begin{align*}
    \module{g_h^k(t,x) - g_h^k(t',x')} & \leq C_K \module{t - t'} + C_{\bF} \left(1 + K^2 \right) \module{x - x'} \\
    & \qquad + \frac{C_{\bF}}{2h} \left(1 + K \right) \int_{-h}^h \module{\nabla_x u^k(t,x,y_0 + \tau) - \nabla_x u^k(t',x', y_0 + \tau)} \mathrm{d} \tau \\
    & \leq C_{\bF}K(1+K) \left( \sqrt{\module{t - t'}} + \module{x - x'} \right).
 \end{align*}
 Moreover, we also have
 \begin{align*}
    & \module{\partial_y^2 u_h^k(t,x,y_0) - \partial_y^2 u_h^k(t',x',y_0)} \\
    & \qquad = \frac{1}{2h} \module{\int_{-h}^h \partial_y \left[\partial_y u^k(t,x,y_0 + \tau) - \partial_y u^k(t',x',y_0 + \tau) \right] \mathrm{d} \tau} \\
    & \qquad   \leq \frac{1}{2h} \module{\partial_y u^k(t,x,y_0+h) - \partial_y u^k(t',x',y_0+h)} \\
    & \qquad\quad + \frac{1}{2h} \module{\partial_y u^k(t,x,y_0-h) - \partial_y u^k(t',x',y_0-h)} \\
    & \qquad \leq \frac{2K}{h} \left(\sqrt{\module{t - t'}} + \module{x - x'} \right),
 \end{align*}
 and
 \begin{align*}
  \module{\partial_y u_h^k(t,x,y_0) - \partial_y u_h^k(t',x',y_0)}& \leq \frac{1}{2h} \int_{-h}^h \module{\partial_y u^k(t,x,y_0+\tau) - \partial_y u^k(t',x',y_0+\tau)} \mathrm{d} \tau \\
  & \leq K \left( \sqrt{\module{t-t'}} + \module{x-x'} \right).
 \end{align*}
 It then follows from interior Schauder estimates \cite[Theorem 8.11.1]{K1996} that for any $\alpha \in (0,1)$, $R > 0$ and $\tau > 0$ there exists $C_{R,\tau} > 0$, independent of $h$, $k$ and $y_0$, such that
 \begin{equation}\label{eq:vv_3}
 \begin{gathered}
  \sup_{\substack{(t,x), (t',x') \in [\tau, T) \times B(0,R) \\ (t,x) \neq (t',x')}} \frac{\module{\partial_t u_h^k(t,x,y_0) - \partial_t u_h^k(t',x',y_0)}}{\module{t - t'}^{\alpha/2} + \module{x - x'}^\alpha} \leq C_{R,\tau}\left(1 + \frac{\nu^k}{h} \right), \\
  \sup_{\substack{(t,x), (t',x') \in [\tau, T) \times B(0,R) \\ (t,x) \neq (t',x')}} \frac{\module{D^2_x u_h^k(t,x,y_0) - D^2_x u_h^k(t',x',y_0)}}{\module{t - t'}^{\alpha/2} + \module{x - x'}^\alpha} \leq C_{R,\tau}\left(1 + \frac{\nu^k}{h} \right).
 \end{gathered}
 \end{equation}
 Let now $y_1, \, y_2 \in \R$ and set $\widehat v_h^k(t,x) \triangleq u_h^k(t,x,y_1) - u_h^k(t,x,y_2)$. Then, $\widehat v_h^k$ is a classical solution to
 \begin{equation}\label{eq:vv_4}
  \begin{cases}
  \begin{split}
   \partial_t \widehat v_h^k - \tr\left(A(x) D_x^2 \widehat v_h^k \right) & = \widehat g_h^k(t,x) + w_h^k(t,x),
   \end{split}\\
   \widehat v_h^k(0,x) = \widehat v_{0,h}^k(x),
  \end{cases}
 \end{equation}
 where
 \begin{gather*}
  \widehat g_h^k(t,x) \triangleq \frac{1}{2h} \int_{-h}^h \left(\bF^k(t,x,\nabla_x u^k(t,x,y_1 + \tau)) - \bF^k(t,x,\nabla_x u^k(t,x,y_2 + \tau)) \right) \mathrm{d} \tau, \\
  w_h^k(t,x) \triangleq \nu^k \left(\partial_y^2 u_h^k(t,x,y_1) - \partial_y^2 u_h^k(t,x,y_2) \right) - c(t,x) \left(\partial_y u_h^k(t,x,y_1) - \partial_y u_h^k(t,x,y_2) \right), \\
  \widehat v_{0,h}^k(x) \triangleq \frac{1}{2h} \int_{-h}^h \left(u_0^k(x,y_1+\tau) - u_0^k(x,y_2 + \tau) \right) \mathrm{d} \tau.
 \end{gather*}
 Arguing as above, we have
 \begin{align*}
  \module{\widehat g_h^k(t,x) - \widehat g_h^k(t',x')} & \leq C \left(\sqrt{\module{t - t'}} + \module{x - x'} \right), \\
  \module{w_h^k(t,x) - w_h^k(t',x')} & \leq C\left(1 + \frac{\nu^k}{h} \right) \left(\sqrt{\module{t - t'}} + \module{x - x'} \right)
 \end{align*}
 for some $C > 0$ independent of $h$, $k$, $y_1$ and $y_2$.
 On the other hand, we have
 \begin{gather*}
  \begin{aligned}
  \module{\widehat g_h^k(t,x)} & \leq \frac{C_{\bF}}{2h}\left(1 + K\right) \int_{-h}^h \module{\nabla_x u^k(t,x,y_1 + \tau) - \nabla_x u^k(t,x,y_2 + \tau)} \mathrm{d} \tau \\
  & \leq C_{\bF} K(1+K) \module{y_1 - y_2},
   \end{aligned}
 \end{gather*}
 and
 \[
    \module{w_h^k(t,x)} \leq K\left(\frac{\nu^k}{h} + \norm{c}{\infty} \right) \module{y_1 - y_2},
 \]
 so that
 \[
    \norm{\widehat g_h^k}{\infty} \leq C \module{y_1 - y_2} \quad \textnormal{and} \quad  \norm{w_h^k}{\infty} \leq C\left(1 + \frac{\nu^k}{h}\right) \module{y_1 - y_2}
 \]
 for some $C > 0$ independent of $h$, $k$, $y_1$ and $y_2$. Moreover, since $\norm{\partial_y u_h^k}{\infty} \leq K$, we also have
 \begin{equation}\label{eq:vv_5}
  \norm{\widehat v_h^k}{\infty} \leq K \module{y_1 - y_2}.
 \end{equation}
 Moreover, by interpolation, we deduce that for every $\alpha \in (0,1)$, we have
 \begin{gather}
  \sup_{\substack{(t,x), (t',x') \in [0,T] \times \R^d \\ (t,x) \neq (t',x')}} \frac{\module{\widehat g_h^k(t,x) - \widehat g_h^k(t',x')}}{\module{t - t'}^{\alpha/2} + \module{x - x'}^\alpha} \leq C \module{y_1 - y_2}^{1 - \alpha}, \label{eq:vv_6} \\
  \sup_{\substack{(t,x), (t',x') \in [0,T] \times \R^d \\ (t,x) \neq (t',x')}} \frac{\module{w_h^k(t,x) - w_h^k(t',x')}}{\module{t - t'}^{\alpha/2} + \module{x - x'}^\alpha} \leq C \left(1 + \frac{\nu^k}{h} \right) \module{y_1 - y_2}^{1 - \alpha} \label{eq:vv_7}
 \end{gather}
 for some $C > 0$ independent of $h$, $k$, $y_1$ and $y_2$.
 Combining \eqref{eq:vv_5}, \eqref{eq:vv_6}, \eqref{eq:vv_7} and the interior Schauder estimates \cite[Theorem 8.11.1]{K1996}, we obtain
 \begin{gather*}
  \sup_{(t,x) \in [\tau, T) \times B(0,R)} \left\{\module{\partial_t \widehat v_h^k(t,x)} + \module{D^2_x \widehat v_h^k(t,x)} \right \} \leq C_{R,\tau} \left(1 + \frac{\nu^k}{h} \right) \module{y_1 - y_2}^{1 - \alpha}.
 \end{gather*}
It follows that
\begin{align*}
 &\module{\partial_t u_h^{k}(t,x,y_1) - \partial_t u_h^k(t',x',y_2)} \leq \module{\partial_t u_h^k(t,x,y_1) - \partial_t u_h^k(t',x',y_1)} + \module{\partial_t \widehat v_h^k(t',x')} \\
 & \qquad  \leq C_{R,\tau} \left(1 + \frac{\nu^k}{h} \right) \left( \module{t-t'}^{\alpha/2} + \module{x - x'}^\alpha + \module{y_1 - y_2}^{1 - \alpha} \right)
\end{align*}
for every $(t,x), \, (t',x') \in [\tau,T) \times B(0,R)$. Similarly,
\begin{multline*}
 \module{D^2_x u_h^{k}(t,x,y_1) - D^2_x u_h^k(t',x',y_2)}  \leq C_{R,\tau} \left(1 + \frac{\nu^k}{h} \right) \left( \module{t-t'}^{\alpha/2} + \module{x - x'}^\alpha + \module{y_1 - y_2}^{1 - \alpha} \right)
\end{multline*}
for every $(t,x), \, (t',x') \in [\tau,T) \times B(0,R)$. Since $y_1$ and $y_2$ are arbitrary, we conclude that
\begin{gather*}
 \sup_{\substack{(t,x,y), (t',x',y') \in [\tau, T) \times B(0,R) \times \R \\ (t,x,y) \neq (t',x',y')}} \frac{\module{\partial_t u_h^k(t,x,y) - \partial_t u_h^k(t',x',y')}}{\module{t - t'}^{\alpha/2} + \module{x - x'}^\alpha + \module{y - y'}^{1 - \alpha}} \leq C_{R,\tau} \left(1 + \frac{\nu^k}{h} \right), \\
 \sup_{\substack{(t,x,y), (t',x',y') \in [\tau, T) \times B(0,R) \times \R \\ (t,x,y) \neq (t',x',y')}} \frac{\module{D^2_x u_h^k(t,x,y) - D^2_x u_h^k(t',x',y')}}{\module{t - t'}^{\alpha/2} + \module{x - x'}^\alpha + \module{y - y'}^{1 - \alpha}} \leq C_{R,\tau} \left(1 + \frac{\nu^k}{h} \right).
\end{gather*}
We may then use the Arzelà--Ascoli theorem to pass to the limit $k \to \infty$, up to extraction of a further subsequence, and deduce that, for each $h> 0$, we have $$u_h \in C^{1,2,1}((0,T) \times \R^d \times \R) \cap C_b([0,T] \times \R^d \times \R),$$ where
\[
  u_h(t,x,y) \triangleq \frac{1}{2h} \int_{-h}^h u(t,x,y+\tau) \mathrm{d}\tau,
\]
and
\begin{gather*}
 u_h^k \xrightarrow{k \to \infty} u_h, \quad \nabla u_h^k \xrightarrow{k \to \infty} \nabla u_h \quad \textnormal{and}  \quad D_x^2 u_h^k \xrightarrow{k \to \infty} D_x^2 u_h
\end{gather*}
locally uniformly with
\begin{gather*}
  \norm{u_h}{\infty} + \norm{\nabla u_h}{\infty} + \norm{\partial_t u_h}{\infty} + \norm{D^2_x u_h}{\infty} \leq K,\\
  \sup_{\substack{(t,x,y), (t',x',y') \in [0,T] \times \R^d \times \R \\ (t,x,y) \neq (t',x',y')}} \frac{\module{\nabla u_h(t,x,y) - \nabla u_h(t',x',y')}}{\sqrt{\module{t - t'}} + \module{x - x'} + \module{y - y'}} \leq K, \\
  \sup_{\substack{(t,x,y), (t',x',y') \in [\tau, T) \times B(0,R) \times \R \\ (t,x,y) \neq (t',x',y')}} \frac{\module{\partial_t u_h(t,x,y) - \partial_t u_h(t',x',y')}}{\module{t - t'}^{\alpha/2} + \module{x - x'}^\alpha + \module{y - y'}^{1 - \alpha}} \leq C_{R,\tau}, \\
 \sup_{\substack{(t,x,y), (t',x',y') \in [\tau, T) \times B(0,R) \times \R \\ (t,x,y) \neq (t',x',y')}} \frac{\module{D^2_x u_h(t,x,y) - D^2_x u_h(t',x',y')}}{\module{t - t'}^{\alpha/2} + \module{x - x'}^\alpha + \module{y - y'}^{1 - \alpha}} \leq C_{R,\tau}.
 \end{gather*}
Moreover, we have
\begin{align*}
 \nabla_x u_h(t,x,y) &= \frac{1}{2h} \int_{-h}^h \nabla_x u(t,x,y+\tau) \mathrm{d}\tau,\\
  \partial_y u_h(t,x,y) &= \frac{1}{2h} \int_{-h}^h \partial_y u(t,x,y+\tau) \mathrm{d}\tau,
\end{align*}
and $u_h$ is the unique classical solution to
 \begin{equation}
  \begin{cases}
  \begin{split}
   \partial_t u_h - \tr\left(A(x) D_x^2 u_h \right) + c(t,x) \partial_y u_h & = g_h(t,x,y),
   \end{split}\\
   u_h(0,x,y) = (2h)^{-1}\int_{-h}^h u_0(x,y + \tau) \mathrm{d}\tau,
  \end{cases}
 \end{equation}
 where
\[
    g_h(t,x,y) \triangleq - \frac{1}{2h} \int_{-h}^h \bF(t,x, \nabla_x u(t,x,y + \tau)) \mathrm{d}\tau.
 \]

 Another application of the Arzelà--Ascoli theorem allows us to pass to the limit $h \to 0$ and we conclude that $u \in C^{1,2,1}((0,T) \times \R^d \times \R)$ and that
 \[
  \partial_t u - \tr \left(A(x) D^2_x u \right) + \bF(t,x,\nabla_x u) + c(t,x) \partial_y u = 0 \quad \textnormal{in } (0,T) \times \R^d\times \R.
 \]
 From the comparison principle \cite[Proposition 1.4]{D2019}, we know that \eqref{eq:HJB_degenerate} admits a unique classical solution and we conclude that the limits hold along the whole sequence.
\end{proof}

\section{Proof of the main result} \label{sec:proofMain}

Using the results from \cref{section:hjb}, we obtain the following results.
\begin{prop}\label{prop:sol_risk_avverse_hjb_reg}
  Under the assumptions \ref{h:ADD}--\ref{h:ACF}, for every $\epsilon, \, \nu, \, \delta > 0$, there exists a unique solution $V^{\delta,\nu} \in C^{1,2}((0,T) \times \R^{n} \times \R) \cap C_b([0,T] \times \R^{n} \times \R)$ to \eqref{eq:risk_averse_hjb_reg} with
  \[
   \nabla V^{\delta,\nu} \in C_b \left([0,T] \times \R^{n} \times \R; \R^{n+1} \right) \quad \textnormal{and} \quad D^2 V^{\delta,\nu} \in C_b \left([0,T] \times \R^{n} \times \R; \Spazo(n+1) \right).
  \]
  Moreover, there exists $K >0$, depending on $C_{\Hpazo}$, $\sigma_\textrm{min}$, $\norm{\sigma}{W^{2,\infty}}$, $\norm{L}{L^\infty(W^{2,\infty})}$, $\norm{\partial_t L}{\infty}$, $\Lip(\rho)$, $\norm{\varphi}{W^{2,\infty}}$, $\norm{\varsigma}{W^{2,\infty}}$, $n$, and $T$, such that for every $\delta,\, \nu \in (0,1)$, we have
 \begin{equation*}
 \begin{split}
  \norm{V^{\delta,\nu}}{\infty} + \norm{\nabla V^{\delta,\nu}}{\infty} & \leq K, \\
  \norm{\partial_t V^{\delta,\nu}}{\infty} + \norm{D^2_x V^{\delta,\nu}}{\infty} + \norm{\nabla_x \partial_y V^{\delta,\nu}}{\infty} & \leq K \left(1 + \epsilon^{-1} \right), \\
  \norm{\partial_y^2 V^{\delta,\nu}}{\infty} & \leq K \left(1 + \epsilon^{-2} \right),
 \end{split}
 \end{equation*}
 and
 \begin{equation*}
  \begin{split}
    \module{\nabla_x V^{\delta,\nu}(t,x,y) - \nabla_x V^{\delta,\nu}(s,x,y)} & \leq K \left(1 + \epsilon^{-1} \right) \sqrt{\module{t-s}}\\
    \module{\partial_y V^{\delta,\nu}(t,x,y) - \partial_y V^{\delta,\nu}(s,x,y)} & \leq K \left(1 + \epsilon^{-2} \right) \sqrt{\module{t-s}}\\
   \end{split}
 \end{equation*}
 for all $(x,y) \in \R^n \times \R$ and $t, \, s \in [0,T]$.
\end{prop}
\begin{proof}
 From \ref{h:ADD}, we have that \ref{h:diffusion} holds with $A(x) = \frac{1}{2} \sigma(x) \sigma^\top(x)$. Moreover, we deduce from \cref{lem:fundamentalIdentities} that \ref{h:hamiltonian} and \ref{h:data} hold with $\bF(t,x,p) = \Hpazo^\delta(T-t,x,-p)$, \linebreak $u_0(x,y) = \Theta_\epsilon^\delta(\varphi(x) + \varsigma(y))$ and $c(t,x) = - L(T-t,x)$. The result then follows from a direct application of \cref{thm:HJB_estimate}, with $u(t,x,y) = -V^{\delta,\nu}(T-t,x,y)$, and  \cref{lem:fundamentalIdentities}.
\end{proof}

We are now able to prove the main result of this paper.
\begin{proof}[Proof of \cref{thm:main}]
 Let $\epsilon > 0$. By \cref{thm:basic_prop_moreau}, $\rho_\epsilon$ is a finite law-invariant convex risk measure and $\chi_{R,\epsilon}$ is continuous for the $1$-Wasserstein metric. Applying \cref{prop:sol_OCP} to $\rho_\epsilon$, there exists a solution $\mathfrak{u}_\epsilon = (\Omega,\Fpazo,\F,\Pp,x,\lambda)$ to \eqref{OCP_epsilon}. Set $y(t) \triangleq \int_0^t L(s,x(s)) \mathrm{d}s$. From \cref{prop:sol_OCP}, there exist an $\F$-Brownian motion $W$ and a $\F$-progressively measurable process $u \colon [0,T] \times \Omega \to U$ such that
 \[
    \textnormal{val}(\textnormal{OCP}_\epsilon) = \rho_\epsilon^\Pp \left(\varphi(x(T)) + y(T) \right) + \E^{\Pp} \left[\int_0^T \psi(t,u(t)) \mathrm{d}t \right],
 \]
 where
\begin{equation}
  \begin{cases}
    \mathrm{d} x(t) = f(t,x(t),u(t)) \mathrm{d}t + \sigma(x(t)) \mathrm{d}W(t), \\
    \mathrm{d} y(t) = L(t,x(t)) \mathrm{d}t, \\
    x(0) = x_0, \, y(0) = 0.
  \end{cases}
 \end{equation}
 Note that, up to an extension of the probability space as in \cref{section:link_hjb}, we may assume that there exists a standard $\F$-Brownian motion $B$ that is independent of $W$.
 Moreover, using property \ref{item:moreau_estimate} in \cref{thm:basic_prop_moreau}, we have
 \begin{align*}
  & \rho^\Pp \left( \varphi(x(T)) + y(T) \right) + \E^\Pp \left[ \int^T_0 \psi(t,u(t)) \mathrm{d} t \right] \\
  & \qquad \leq \rho_\epsilon^\Pp \left( \varphi(x(T)) + y(T) \right) + \E^\Pp \left[ \int^T_0 \psi(t,u(t)) \mathrm{d} t \right] + \frac{\epsilon \Lip(\rho)}{2} \\
  &\qquad = \underset{\mathfrak{u}}{\min} \left\{ \rho_{\varepsilon}^{\Pp} \left( \varphi(x(T)) + \int^T_0 L(t,x(t)) \mathrm{d}t \right) + \E^{\Pp} \left[ \int_{[0,T] \times U} \psi(t,u) \mathrm{d} \lambda(t,u) \right] \right\} + \frac{\epsilon \Lip(\rho)}{2} \\
  &\qquad \leq \underset{\mathfrak{u}}{\min} \left\{ \rho^{\Pp} \left( \varphi(x(T)) + \int^T_0 L(t,x(t)) \mathrm{d}t \right) + \E^{\Pp} \left[ \int_{[0,T] \times U} \psi(t,u) \mathrm{d} \lambda(t,u) \right] \right\} + \frac{\epsilon \Lip(\rho)}{2} ,
\end{align*}
so that
\[
  \rho^\Pp \left( \varphi(x(T)) + y(T) \right) + \E^\Pp \left[ \int^T_0 \psi(t,u(t))\mathrm{d} t \right] \leq \textnormal{val}(\textnormal{OCP}) + \frac{\epsilon \Lip(\rho)}{2}.
\]
 Since $(x,y,u)$ is a solution to the strong formulation \eqref{eq:SOCP_epsilon} in the probability space $(\Omega,\Fpazo,\F,\Pp)$, it follows from \cref{thm:PMP} and \cref{theo:diff_moreau} that there exist a function $\Theta_\epsilon \colon \R \to \R$, which is convex, nondecreasing, $\Lip(\rho)$-Lipschitz and continuously differentiable, with $\epsilon^{-1}$-Lipschitz continuous derivative, and which we may assume to satisfy $\Theta_\epsilon(0) = 0$, processes $p_x \in S^2_\F([0,T] \times \Omega; \R^n)$, $p_y \in S^2_\F([0,T] \times \Omega)$, $q_x \in L^2_\F([0,T] \times \Omega; \R^{n \times n})$, $q_y \in L^2_\F([0,T] \times \Omega;\R^n)$ and square integrable martingales $N_x$, $N_y$ with $N_x(0) = 0$, $N_y(0) = 0$, which are strongly orthogonal to $W$ and $B$, such that
 \begin{align*}
    & p_x(t) = - \Theta^\prime_\epsilon(\varphi(x(T)) + y(T)) \nabla \varphi(x(T)) - \int^T_t q_x(s) \mathrm{d}W(s) - \int_t^T \mathrm{d}N_x(s) \\
    & \qquad +  \int^T_t \left( \Hpazo_x(s,x(s),p_x(s)) + q_x(s) : D \sigma(x(s)) + p_y(s) \nabla L(s,x(s)) \right) \mathrm{d}s , \\
    & p_y(t) = - \Theta^\prime_\epsilon(\varphi(x(T)) + y(T)) - \int^T_t q_y(s) \mathrm{d}W(s) - \int_t^T \mathrm{d}N_y(s),
\end{align*}
and
\begin{equation}\label{eq:proof_main_4}
 u(t) = F(t,x(t), p_x(t)) \quad \textnormal{a.e. in } [0,T] \times \Omega.
\end{equation}

 For $\nu, \, \delta \in (0,1)$, let $V^{\delta,\nu} \in C^{1,2}((0,T)\times \R^{n+1}) \cap C_b([0,T] \times \R^{n+1})$ be the unique solution to \eqref{eq:risk_averse_hjb_reg} given in \cref{prop:sol_risk_avverse_hjb_reg} and set
 \[
  G^{\delta,\nu}_x(t,x,y) \triangleq \nabla_x V^{\delta,\nu}(t,x,y) \quad \textnormal{and} \quad G^{\delta ,\nu}_y(t,x,y) \triangleq \partial_y V^{\delta,\nu}(t,x,y).
 \]
 In particular, by the estimates in \cref{prop:sol_risk_avverse_hjb_reg}, we have
 \[
    G_x^{\delta,\nu} \in C_b([0,T] \times \R^{n+1}; \R^n) \quad \textnormal{and} \quad G_y^{\delta,\nu} \in C_b([0,T] \times \R^{n+1}; \R)
 \]
 and there exists $K > 0$, independent of $\delta$ and $\nu$, such that
 \begin{equation}\label{eq:proof_main_1}
 \begin{split}
  \norm{G_x^{\delta,\nu}}{\infty} & \leq K\left(1 + \epsilon^{-1} \right) \\
  \norm{G_y^{\delta,\nu}}{\infty} & \leq K \left(1 + \epsilon^{-2} \right), \\
  \module{G_x^{\delta,\nu}(t,x,y) - G_x^{\delta,\nu}(t',x',y')} & \leq K\left(1 + \epsilon^{-1} \right) \left( \sqrt{\module{t - t'}} + \module{x - x'} + \module{y - y'} \right),\\
  \module{G_y^{\delta,\nu}(t,x,y) - G_y^{\delta,\nu}(t',x',y')} & \leq K\left(1 + \epsilon^{-2} \right) \left( \sqrt{\module{t - t'}} + \module{x - x'} + \module{y - y'} \right)
 \end{split}
 \end{equation}
 for all $t, \, t' \in [0,T]$, $x, \, x' \in \R^n$, and $y, \, y' \in \R$. Define the perturbed running cost
 \[
    y_\nu(t) \triangleq \int_0^t L(s,x(s)) \mathrm{d}s + \sqrt{2 \nu} B(t)
 \]
 and consider the notations
 \begin{gather*}
    p_x^{\delta,\nu}(t) \triangleq G_x^{\delta,\nu}(t,x(t),y_\nu(t)), \quad p_y^{\delta,\nu}(t) \triangleq G_y^{\delta,\nu}(t,x(t),y_\nu(t)), \\
    q_x^{\delta,\nu}(t) \triangleq D_x G_x^{\delta,\nu}(t,x(t),y_\nu(t)) \sigma(x(t)), \quad q_y^{\delta,\nu}(t) \triangleq \nabla_x G^{\delta,\nu}_y(t,x(t),y_\nu(t))^\top \sigma(x(t)), \\
    Z_1(t) \triangleq D_x G_x^{\delta,\nu}(t,x(t),y_\nu(t)), \quad  Z_2(t) \triangleq \nabla_x G_y^{\delta,\nu}(t,x(t),y_\nu(t)) \\
    r_x(t) \triangleq \sqrt{2\nu} D_y G^{\delta,\nu}_x(t,x(t), y_\nu(t)), \quad r_y(t) \triangleq \sqrt{2\nu} \partial_y G^{\delta,\nu}_y(t,x(t),y_\nu(t)).
 \end{gather*}
 It follows from \cref{prop:risk_averse_hjb_bsde} that
\begin{align*}
  p^{\delta,\nu}_x(t) &= - \frac{\mathrm{d}}{\mathrm{d}z} \Theta_{\epsilon}^\delta(\varphi(x(T)) + \varsigma(y_\nu(T))) \nabla \varphi(x(T)) - \int^T_t q^{\delta,\nu}_x(s) \mathrm{d}W(s) \\
  & \quad- \int^T_t Z_1(s) \left( \Hpazo_p(s,x(s),p_x(s)) -\Hpazo_p^{\delta}(s,x(s),p^{\delta,\nu}_x(s)) \right) \mathrm{d}s  \\
  & \quad + \int^T_t \left( \Hpazo_x^{\delta}(s,x(s),p^{\delta,\nu}_x(s)) + q^{\delta,\nu}_x(s) : D \sigma(x(s)) + p^{\delta,\nu}_y(s) \nabla L(s,x(s)) \right) \mathrm{d}s \\
  & \quad+ \int_t^T r_x(s) \mathrm{d}B(s) , \\
  p^{\delta,\nu}_y(t) &=- \frac{\mathrm{d}}{\mathrm{d}z} \Theta_{\epsilon}^\delta(\varphi(x(T)) + \varsigma(y_\nu(T)))\varsigma'(y_\nu(T)) - \int^T_t q^{\delta,\nu}_y(s) \mathrm{d}W(s) \\
  & \quad - \int^T_t Z_2(s) \left( \Hpazo_p(s,x(s),p_x(s)) - \Hpazo_p^{\delta}(s,x(s),p^{\delta,\nu}_x(s)) \right) \mathrm{d}s + \int_{t}^T r_y(s) \mathrm{d}B(s).
\end{align*}
Observe that \eqref{eq:proof_main_1} implies that
\[
  \norm{p_x^{\delta,\nu}}{L^\infty_{\F}} + \norm{Z_1}{L^\infty_{\F}} + \norm{Z_2}{L^\infty_{\F}} \leq C_\epsilon
\]
for some $C_\epsilon > 0$ independent of $\delta$ and $\nu$.
It then follows from \cref{lem:uniq} that
\begin{equation} \label{eq:finalBound}
\begin{split}
\mathbb{E} & \left[ \sup_{t \in [0,T]} \module{p_x(t) - p_x^{\delta,\nu}(t) }^2 \right] \le C  \E \left[ \module{\frac{\mathrm{d}}{\mathrm{d}z} \Theta_{\epsilon}^\delta(\varphi(x(T)) + \varsigma(y_\nu(T))) - \Theta_{\epsilon}^\prime (\varphi(x(T)) + y(T))}^2 \right] \\
& \qquad + C \E \left[ \module{\frac{\mathrm{d}}{\mathrm{d}z} \Theta_{\epsilon}^\delta(\varphi(x(T)) + \varsigma(y_\nu(T))) \varsigma'(y_\nu(T)) - \Theta_{\epsilon}^\prime(\varphi(x(T)) + y(T))}^2 \right] \\
& \qquad + C \delta^2
\end{split}
\end{equation}
for some $C > 0$ independent of $\delta$ and $\nu$. Using \cref{lem:fundamentalIdentities} and the fact that $\varsigma(z) = z$ for all $z \in [-T \norm{L}{\infty}, T \norm{L}{\infty}]$, so that $\varsigma'(y(T)) = 1$ and $\module{\varsigma'(y_\nu(T)) - 1} \leq \norm{\varsigma''}{\infty} \module{y_\nu(T) - y(T)}$, we have
\begin{multline*}
  \E \left[ \module{\frac{\mathrm{d}}{\mathrm{d}z} \Theta_{\epsilon}^\delta(\varphi(x(T)) + \varsigma(y_\nu(T))) - \Theta_{\epsilon}^\prime(\varphi(x(T)) + y(T))}^2 \right] \\ \leq \frac{2}{\epsilon^2}\left(\kappa^2 \delta^2 + \norm{\varsigma'}{\infty}^2 \E \left[\module{y_\nu(T) - y(T)}^2 \right] \right),
\end{multline*}
and
\begin{multline*}
 \E \left[ \module{\frac{\mathrm{d}}{\mathrm{d}z} \Theta_{\epsilon}^\delta(\varphi(x(T)) + \varsigma(y_\nu(T))) \varsigma'(y_\nu(T)) - \Theta_{\epsilon}^\prime(\varphi(x(T)) + y(T))}^2 \right] \\ \leq \frac{4\norm{\varsigma'}{\infty}^2 }{\epsilon^2}\left(\kappa^2 \delta^2 + \norm{\varsigma'}{\infty}^2 \E \left[\module{y_\nu(T) - y(T)}^2 \right] \right) + 2 \Lip(\rho)^2 \norm{\varsigma''}{\infty}^2 \E \left[\module{y_\nu(T) - y(T)}^2 \right].
\end{multline*}
Since
\begin{equation}\label{eq:proof_main_2}
 \E \left[\module{y_\nu(t) - y(t)}^2 \right] = 2 \nu \E \left[\module{B(t)}^2 \right] = 2 \nu t,
\end{equation}
for all $t \in [0,T]$, we deduce that
\begin{equation}\label{eq:proof_main_3}
 \mathbb{E}\left[ \sup_{t \in [0,T]} \module{p_x(t) - p_x^{\delta,\nu}(t) }^2 \right] \leq C \left(\nu + \delta^2 \right)
\end{equation}
for some $C > 0$ independent of $\delta$ and $\nu$.

On the other hand, for a sequence $(\delta_k, \nu_k) \xrightarrow{k \to \infty} 0$, using \cref{thm:vanishing_viscosity}, there exists a classical solution $V \in C^{1,2,1}((0,T) \times \R^{n} \times \R) \cap C_b([0,T] \times \R^n \times \R)$ to
\begin{equation*}
\begin{cases}
\begin{aligned}
\partial_t V(t,x,y) & + \frac{1}{2} \tr\left( \sigma(x) \sigma(x)^\top D^2_x V(t,x,y) \right)  \\ & \qquad + \Hpazo\left( t , x , \nabla_x V(t,x,y) \right) + L(t,x) \partial_y V (t,x,y) = 0 ,
\end{aligned}\\
V(T,x,y) = - \Theta_\epsilon(\varphi(x) + \varsigma(y)),
\end{cases}
\end{equation*}
such that
\begin{align*}
  \lim_{k \to \infty} \sup_{\substack{t \in [0,T] \\ (x,y) \in \bar B_{\R^n}(0,R) \times \bar B_\R(0,R)}} &  \module{V(t,x,y) - V^{\delta_k, \nu_k}(t,x,y)} = 0, \\
  \lim_{k \to \infty} \sup_{\substack{t \in [0,T] \\ (x,y) \in \bar B_{\R^n}(0,R) \times \bar B_\R(0,R)}}&  \module{\nabla V(t,x,y) - \nabla V^{\delta_k,\nu_k}(t,x,y)} = 0
\end{align*}
for every $R > 0$.
In particular $G_x^{\delta_k,\nu_k}$ converges locally uniformly to $G_x \triangleq \nabla_x V$ and we have
\begin{equation}\label{eq:proof_main_5}
 \begin{split}
 \norm{G_x}{\infty} & \leq K \left(1 + \epsilon^{-1} \right), \\
 \module{G_x(t,x,y) - G_x(t',x',y')} & \leq K(1 + \epsilon^{-1})\left(\sqrt{\module{t - t'}} + \module{x-x'} + \module{y - y'} \right).
 \end{split}
\end{equation}
Using \eqref{eq:proof_main_1} again, we estimate
\begin{align*}
 & \E \left[\int_0^T \module{G_x^{\delta_k,\nu_k}(s,x(s),y_{\nu_k}(s)) - G_x(s,x(s),y(s))}^2 \mathrm{d}s \right] \\
 & \qquad \leq 2 \E \left[\int_0^T \module{G_x^{\delta_k,\nu_k}(s,x(s),y_{\nu_k}(s)) - G^{\delta_k,\nu_k}_x(s,x(s),y(s))}^2 \mathrm{d}s \right] \\
 & \qquad \qquad +  2 \E \left[\int_0^T \module{G_x^{\delta_k,\nu_k}(s,x(s),y(s)) - G_x(s,x(s),y(s))}^2 \mathrm{d}s \right] \\
 & \qquad \leq 2K^2 (1 + \epsilon^{-1})^2 \E \left[ \int_0^T\module{y_{\nu_k}(s) - y(s)}^2 \mathrm{d}s \right] \\
 & \qquad \qquad + 2 \E \left[\int_0^T \module{G_x^{\delta_k,\nu_k}(s,x(s),y(s)) - G_x(s,x(s),y(s))}^2 \mathrm{d}s \right].
\end{align*}
Using \eqref{eq:proof_main_2} and the dominated convergence theorem, we deduce that
\begin{multline*}
  \lim_{k \to \infty} \E \left[\int_0^T \module{p_x^{\delta_k,\nu_k}(s) - G_x(s,x(s),y(s))}^2 \mathrm{d}s \right] \\ =  \lim_{k \to \infty} \E \left[\int_0^T \module{G_x^{\delta_k,\nu_k}(s,x(s),y_{\nu_k}(s)) - G_x(s,x(s),y(s))}^2 \mathrm{d}s \right] = 0.
\end{multline*}
We then conclude from \eqref{eq:proof_main_3} that $p_x(t) = G_x(t,x(t),y(t))$ for a.e. $(t,\omega) \in [0,T] \times \Omega$,  and hence
\[
  u(t) = F\left(t, x(t), G_x(t,x(t),y(t)) \right) \quad \textnormal{a.e. in } [0,T] \times \Omega.
\]
Observe that, using \ref{h:ACF} and \eqref{eq:proof_main_5}, we have
\begin{multline*}
 \module{ F(t, x, G_x(t,x,y)) -  F(t', x', G_x(t',x',y'))} \\ \leq L_F(1 + \sqrt{T})(1 + 2K)\left(1 + \epsilon^{-1} \right) \left(\sqrt{\module{t - t'}} + \module{x - x'} + \module{y - y'} \right).
\end{multline*}
This proves properties \ref{item:main_1}, \ref{item:main_2} and \ref{item:main_3} in \cref{thm:main} with $u_\epsilon(t,x,y) = F(t,x,\nabla_x V(t,x,y))$.
Finally, using \ref{h:ADD} and the fact that $u_\epsilon$ is Lipschitz continuous with respect to $(x,y)$ uniformly in $t$, the drift and diffusion coefficients in \eqref{eq:main_SDE} are Lipschitz continuous with respect to $(x,y)$, uniformly in $t$, so that this system admits a unique strong solution on any filtered probability space carrying a Brownian motion (see, e.g., \cite[Theorem 8.3]{L2016}). By the Yamada--Watanabe weak uniqueness theorem \cite[Theorem 8.5]{L2016}, uniqueness in law also holds, so that $(\widehat x_\epsilon,\widehat y_\epsilon)$ has the same law as $(x,y)$, and the last identities in \cref{thm:main}-\ref{item:main_4} follow from the law invariance of $\rho^{\Pp}$ and $\rho^\Pp_\epsilon$.
\end{proof}

\appendix
\begin{appendices}
\section{Risk-averse Pontryagin maximum principle for convex risk measures}
\label{section:PMP_gen}

We consider the following problem on some complete filtered probability space $(\Omega, \Fpazo, \F, \Pp)$ satisfying the usual conditions and carrying an $n$-dimensional $\F$-Brownian motion $W$:
{\makeatletter\tagsleft@true\makeatother
\begin{gather}\label{eq:SOCP}\tag{$\textnormal{SOCP}$}
\begin{array}{c}
\displaystyle \underset{u \in L^2_{\F}([0,T] \times \Omega,U)}{\min} \ \rho \left( \varphi(x(T)) + y(T) \right) + \E \left [ \int^T_0 \psi(t,u(t)) \mathrm{d} t \right ] , \\
\displaystyle \textnormal{s.t.} \begin{cases}
\mathrm{d} x(t) = f(t,x(t),u(t)) \mathrm{d}t + \sigma(x(t)) \mathrm{d} W_t, \\
\mathrm{d} y(t) = L(t,x(t)) \mathrm{d}t , \\
x(0) = x_0 , \, y(0) = 0 .
\end{cases}
\end{array}
\end{gather}
}
We emphasize that we do not assume that the filtration $\F$ is induced by $W$. Since the cost in \eqref{eq:SOCP} only involves $\Fpazo_T$-measurable random variables, without loss of generality, we may assume that $\Fpazo = \Fpazo_T$. Indeed, otherwise, it is enough to replace $\rho$ by its restriction to $L^1(\Omega,\Fpazo_T,\Pp)$, which remains a continuous convex risk measure. We recall that the Hamiltonian is given by
\[
 H(t,x,y,u,p_x,p_y,q_x) \triangleq f(t,x,u) \cdot p_x + L(t,x) p_y + q_x : \sigma(x) - \psi(t,u).
\]
We have the following Pontryagin maximum principle, which is a generalization of \cite{Bonalli2023}.
\begin{thm}[Risk-averse PMP] \label{thm:PMP_gen}
Assume \ref{h:ADD} and \ref{h:ACF}. Let $\rho \colon L^1(\Omega, \Fpazo,\Pp) \to \R$ be a continuous convex risk measure and let $(x,y,u) \in C^2_{\F}([0,T] \times \Omega,\R^{n + 1}) \times L^2_{\F}([0,T] \times \Omega,U)$ denote an optimal trajectory-control tuple for \eqref{eq:SOCP}. There exist
\begin{enumerate}[label={\rm(\alph*)}]
 \item a risk parameter $\xi \in \partial \rho(\varphi(x(T)) + y(T))$;
 \item square integrable martingales $N_x, \, N_y$ with $N_x(0) = 0$, $N_y(0) = 0$, which are strongly orthogonal\footnote{In the sense of \cite[Definition 4.1]{JS2003}.} to $W$;
 \item and a tuple of stochastic processes
 \[
  ((p_x,p_y),(q_x,q_y)) \in S^2_\F([0,T] \times \Omega,\R^{n+1}) \times L^2_{\F}([0,T] \times \Omega,\R^{n \times n} \times \R^n)
 \]
\end{enumerate}
such that:
\begin{enumerate}[label={\rm(\roman*)}]
\item the tuple $(p_x,p_y,q_x,q_y)$ solves the adjoint BSDE
\begin{equation} \label{eq:AdjointSDE_gen}
\begin{cases}
\mathrm{d} p_x(t) = -\partial_x H(t,x(t),y(t),u(t),p_x(t),p_y(t),q_x(t)) \mathrm{d}t + q_x(t) \mathrm{d} W_t + \mathrm{d}N_x(t),\\
\mathrm{d} p_y(t) = q_y(t) \mathrm{d} W_t + \mathrm{d}N_y(t), \\
p_x(T) = - \xi \nabla_x \varphi(x(T)), \\ p_y(T) = - \xi;
\end{cases}
\end{equation}
\item the optimal control process $u$ satisfies a.e. in $[0,T] \times \Omega$ the maximization condition:
\begin{equation}\label{eq:maximization_gen}
H(t,x(t),y(t),u(t),p_x(t),p_y(t),q_x(t)) = \max_{u \in U} \ H(t,x(t),y(t),u,p_x(t),p_y(t),q_x(t)).
\end{equation}
\end{enumerate}
\end{thm}

\begin{rmk}
 If $\F$ is the augmented filtration generated by $W$, the martingale representation theorem yields $N_x = 0$ and $N_y = 0$, so that $(p_x,p_y) \in C^2_\F([0,T]\times\Omega;\R^{n+1})$ and we recover the adjoint equations of \cite{Bonalli2023}.
\end{rmk}

Before proceeding with the proof of \cref{thm:PMP_gen}, we state the following lemma which is a consequence of \ref{h:ADD} and \ref{h:ACF}.
\begin{lem}\label{lem:PMP_gen}
 Assume \ref{h:ADD} and \ref{h:ACF} and let $\Phi \colon [0,T] \times \R^{n+2} \rightrightarrows \R^{n+2}$ be the set-valued mapping defined by
\begin{equation}\label{eq:PMP_lem_1}
 \Phi(t,\bx) \triangleq \left \{ \left(f(t,x,u), L(t,x), \psi(t,u) + \gamma \right) \textnormal{ s.t.  $u \in U$ and } 0 \leq \gamma \leq c_\psi - \psi(t,u) \right \}
\end{equation}
for every $(t,\bx) = (t,x,y,z) \in [0,T] \times \R^{n+2}$, where $c_\psi \triangleq 1 + \max_{(t,u) \in [0,T] \times U} \psi(t,u)$.
Then $\Phi$ satisfies the following properties:
\begin{enumerate}[label={\rm(\roman*)}]
 \item for every $(t,\bx)$, the set $\Phi(t,\bx)$ is nonempty, compact, convex and uniformly bounded;
 \item it is Lipschitz continuous with respect to $\bx$ in the Hausdorff distance, i.e.,
 \[
  d_{\mathcal{H}}\left(\Phi(t,\bx), \Phi(t,\bx')\right) \leq L_\Phi \module{\bx - \bx'}
 \]
 for every $t \in [0,T]$ and $\bx, \, \bx' \in \R^{n+2}$.
\end{enumerate}
\end{lem}

We now prove the risk-averse Pontryagin maximum principle.
\begin{proof}[Proof of \cref{thm:PMP_gen}]
 We follow the lines of the proof of \cite{Bonalli2023}\footnote{Although the filtration is assumed to be generated by $W$ in \cite{Bonalli2023}, the results therein used in Steps 1 and 2 below, namely \cite[Lemma 2.4, Theorems 2.6, 2.9, 2.12, 2.13, Lemma 3.5 and Theorem 3.6]{Bonalli2023}, are proved by means of It\^o calculus, the Burkholder--Davis--Gundy and Gronwall inequalities and measurable selection arguments only, and thus remain valid in our setting. The Brownian structure of the filtration is only used in \cite{Bonalli2023} through the martingale representation theorem in order to construct the adjoint processes, which we replace in Step 3 by suitable results from \cite{PPS2018}.}. We start by reformulating \eqref{eq:SOCP} in Mayer form:
 {\makeatletter\tagsleft@true\makeatother
\begin{gather}\label{eq:SOCP_mayer}\tag{$\textnormal{SOCP'}$}
\begin{array}{c}
\displaystyle \underset{u \in L^2_{\F}([0,T] \times \Omega,U)}{\min} \ \rho \left( \varphi(x(T)) + y(T) \right) + \E \left[ z(T) \right] , \\[1.2em]
\displaystyle \textnormal{s.t.} \begin{cases}
\mathrm{d} x(t) = f(t,x(t),u(t)) \mathrm{d}t + \sigma(x(t)) \mathrm{d} W_t , \\
\mathrm{d} y(t) = L(t,x(t)) \mathrm{d}t , \\
\mathrm{d} z(t) = \psi(t,u(t))\mathrm{d}t,\\
x(0) = x_0,\, y(0) = 0 ,\, z(0) = 0.
\end{cases}
\end{array}
\end{gather}
}
Of course, $(x,y,u)$ is a solution to \eqref{eq:SOCP} if and only if $(x,y,z,u)$ is a solution to \eqref{eq:SOCP_mayer}. We introduce the following notations which will be used throughout the rest of the proof.
\begin{gather*}
 \bx(\cdot) \triangleq \left(x(\cdot), y(\cdot), z(\cdot) \right) \in C^2_\F([0,T] \times \Omega; \R^{n+2}), \\
 \bff(t,(x,y,z),u) \triangleq \begin{pmatrix} f(t,x,u) \\ L(t,x) \\ \psi(t,u) \end{pmatrix} \quad \textnormal{and} \quad \bsigma((x,y,z)) \triangleq \begin{pmatrix} \sigma(x) \\ 0 \\ 0 \end{pmatrix},
\end{gather*}
so that
\[
 \begin{cases}
  \mathrm{d}\bx(t) = \bff(t,\bx(t),u(t)) \mathrm{d}t + \bsigma(\bx(t)) \mathrm{d}W(t), \\
  \bx(0) = (x_0,0,0).
 \end{cases}
\]
We also define $\Phi$ and $c_\psi$ as in \cref{lem:PMP_gen}.
\medskip

 \noindent\underline{\emph{Step 1: Linearization along the optimal tuple.}} For a convex set $K \subset \R^m$, we recall that the tangent cone to $K$ at $x \in K$ is defined by
 \[
  T_K(x) \triangleq \overline{\bigcup_{\lambda > 0} \lambda(K - x)}.
 \]
 By \cite[Theorem 2.9]{Bonalli2023} and \cref{lem:PMP_gen}, the set-valued mapping
 \[
  [0,T] \times \Omega \ni (t,\omega) \mapsto T_{\Phi(t,\bx(t,\omega))}\left(\bff (t,\bx(t,\omega), u(t,\omega))\right) \subset \R^{n+2},
 \]
is progressively measurable and admits progressively measurable selections in $L^2_\F([0,T] \times \Omega; \R^{n+2})$.
 We denote by $\mathfrak{G}$ the set of such progressively measurable selections, endowed with the strong topology of $L^2_\F([0,T] \times \Omega; \R^{n+2})$. Since the tangent cones are convex, $\mathfrak{G}$ is a convex cone.
 For every $\bg \in \mathfrak{G}$, we denote by $\by(\cdot;\bg) = (\by_x,\by_y,\by_z)(\cdot;\bg) \in C^2_\F([0,T] \times \Omega; \R^{n+2})$ the unique solution to the linear SDE
 \begin{equation}\label{eq:proof_PMP_4}
  \begin{cases}
   \mathrm{d}\by(t) = \left( \mathbf{A}(t) \by(t) + \bg(t) \right) \mathrm{d}t + \sum_{i=1}^n \mathbf{D}_i(t) \by(t) \, \mathrm{d}W_i(t),\\
   \by(0) = 0,
  \end{cases}
 \end{equation}
 where
 \[
  \mathbf{A}(t) \triangleq \begin{pmatrix}
                            D_x f(t,x(t),u(t)) & 0 & 0 \\
                            \nabla_x L(t,x(t))^\top & 0 & 0 \\
                            0 & 0 & 0
                          \end{pmatrix}
\quad \textnormal{and} \quad
\mathbf{D}_i(t) \triangleq \begin{pmatrix}
                            D_x \sigma_i(x(t)) & 0 & 0 \\
                            0 & 0 & 0 \\
                            0 & 0 & 0
                           \end{pmatrix},
 \]
where $\sigma_i \colon \R^n \to \R^n$ denotes the $i$-th column of $\sigma$. Note that, since the last rows of $\mathbf{A}(t)$ and $\mathbf{D}_i(t)$ vanish, we have
\begin{equation}\label{eq:proof_PMP_yz}
 \by_z(T;\bg) = \int_0^T g_z(t) \mathrm{d}t,
\end{equation}
where $g_z$ denotes the last component of $\bg$. Then, from \cite[Theorem 3.6]{Bonalli2023}, for every $\bg \in \mathfrak{G}$ there exists a family $(\bx^\epsilon)_{\epsilon > 0} \subset C^2_\F([0,T] \times \Omega; \R^{n+2})$ such that
 \begin{equation}\label{eq:proof_PMP_2}
  \begin{cases}
   \mathrm{d} \bx^\epsilon(t) \in \Phi\left(t,\bx^\epsilon(t)\right) \mathrm{d}t + \bsigma(\bx^\epsilon(t)) \mathrm{d} W(t), \\
   \bx^\epsilon(0) = (x_0,0,0),
  \end{cases}
 \end{equation}
for every $\epsilon > 0$, and
\begin{equation}\label{eq:proof_PMP_1}
 \begin{gathered}
 \E \left[\sup_{t \in [0,T]} \module{\bx^{\epsilon}(t) - \bx(t)}^2 \right] = O(\epsilon^2), \\
 \lim_{\epsilon \searrow 0} \frac{1}{\epsilon} \E \left[\sup_{t \in [0,T]} \module{\bx^{\epsilon}(t) - \bx(t) - \epsilon \by(t;\bg)} \right] = 0.
 \end{gathered}
\end{equation}
\medskip

\noindent\underline{\emph{Step 2: First-order expansion of the cost.}} Fix $\bg \in \mathfrak{G}$ and $\epsilon > 0$. By \eqref{eq:proof_PMP_2}, there exists a progressively measurable selection $t \mapsto \mathbf{h}(t)$ such that $\mathbf{h}(t) \in \Phi(t,\bx^\epsilon(t))$ and
\[
 \begin{cases}
  \mathrm{d}\bx^\epsilon(t) = \mathbf{h}(t) \mathrm{d}t + \bsigma(\bx^\epsilon(t)) \mathrm{d}W(t), \\
  \bx^\epsilon(0) = (x_0,0,0).
 \end{cases}
\]
From \cite[Theorems 8.1.3 and 8.2.10]{AF1990}, there exist $u^\epsilon \in L^2_\F([0,T] \times \Omega; U)$ and a progressively measurable process $\gamma^\epsilon$ such that
\begin{gather*}
0 \leq \gamma^\epsilon(t) \leq c_\psi - \psi(t,u^\epsilon(t)), \\
 \mathbf{h}(t) = \left(f(t,x^\epsilon(t),u^\epsilon(t)), L(t,x^\epsilon(t)), \psi(t,u^\epsilon(t)) + \gamma^\epsilon(t)\right)
\end{gather*}
for a.e. $t \in [0,T]$.
Writing $\bx^\epsilon = (x^\epsilon, y^\epsilon, z^\epsilon)$ and setting
\[
 \bar z^\epsilon(t) \triangleq \int_0^t \psi(s,u^\epsilon(s)) \mathrm{d}s \leq z^\epsilon(t),
\]
the tuple $(x^\epsilon,y^\epsilon,\bar z^\epsilon,u^\epsilon)$ is admissible for \eqref{eq:SOCP_mayer}, and its cost satisfies
\begin{equation}\label{eq:proof_PMP_cost}
 \rho\left(\bphi(\bx^\epsilon(T))\right) + \E[\bar z^\epsilon(T)] \leq \rho\left(\bphi(\bx^\epsilon(T))\right) + \E[z^\epsilon(T)],
\end{equation}
where we used that $\bphi(\bx^\epsilon(T)) = \varphi(x^\epsilon(T)) + y^\epsilon(T)$ does not depend on $z^\epsilon$.
Setting $$r_\epsilon \triangleq \bphi(\bx^\epsilon(T)) - \bphi(\bx(T)) - \epsilon \nabla \bphi(\bx(T)) \cdot \by(T; \bg),$$ since $\nabla \bphi$ is bounded and $D^2 \bphi$ is bounded by \ref{h:ACF} and using \eqref{eq:proof_PMP_1}, we have
\begin{align*}
\E\left[\module{r_\epsilon}\right] & \leq \frac{1}{2} \norm{D^2\varphi}{\infty} \E\left[\module{\bx^\epsilon(T) - \bx(T)}^2\right] + \left(1 + \norm{\nabla \varphi}{\infty}\right) \E\left[\module{\bx^\epsilon(T) - \bx(T) - \epsilon \by(T;\bg)}\right] \\
& = o(\epsilon).
\end{align*}
 Since $\rho$ is convex and continuous, it is locally Lipschitz continuous (see, e.g., \cite[Corollary 2.2.13]{zalinescu2002convex}) and, for every $X, \, h \in L^1(\Omega,\Fpazo,\Pp)$, $\rho$ has a finite directional derivative $D\rho(X;h)$ at $X$ in the direction $h$ and $h \mapsto D\rho(X;h)$ is sublinear (see \cite[Theorem 2.1.13]{zalinescu2002convex}). Hence, using the optimality of $(\bx,u)$ for \eqref{eq:SOCP_mayer}, \eqref{eq:proof_PMP_cost}, \eqref{eq:proof_PMP_1} and the Lipschitz continuity of $\rho$, we compute
\begin{align*}
 & \rho(\bphi(\bx(T))) + \E[z(T)]  \leq \rho\left(\bphi(\bx^\epsilon(T))\right) + \E[\bar z^\epsilon(T)] \leq \rho\left(\bphi(\bx^\epsilon(T))\right) + \E[z^{\epsilon}(T)]\\
 & \qquad = \rho \left(\bphi(\bx(T)) + \epsilon \nabla \bphi(\bx(T)) \cdot \by(T; \bg) + r_\epsilon \right) + \E[z(T) + \epsilon \by_z(T; \bg)] + o(\epsilon) \\
 & \qquad \leq \rho \left(\bphi(\bx(T)) + \epsilon \nabla \bphi(\bx(T)) \cdot \by(T; \bg) \right) + \E[z(T) + \epsilon \by_z(T; \bg)] + C \norm{r_\epsilon}{L^1} + o(\epsilon).
\end{align*}
Using \eqref{eq:proof_PMP_1} and the directional differentiability of $\rho$, we deduce that
\begin{align*}
 & \rho(\bphi(\bx(T))) + \E[z(T)] \\
 & \qquad \leq \rho(\bphi(\bx(T))) + \E[z(T)] + \epsilon D\rho(\bphi(\bx(T)); \nabla \bphi(\bx(T)) \cdot \by(T; \bg)) \\
 & \qquad \quad + \epsilon \E[\by_z(T; \bg)] + o(\epsilon).
\end{align*}
Rearranging terms, dividing by $\epsilon$ and passing to the limit $\epsilon \searrow 0$, we deduce that
\begin{equation}\label{eq:proof_PMP_3}
 D\rho(\bphi(\bx(T)); \nabla \bphi(\bx(T)) \cdot \by(T; \bg) ) + \E[\by_z(T; \bg)] \geq 0 \quad \textnormal{for every } \bg \in \mathfrak{G}.
\end{equation}
Setting $\Xi \triangleq \partial \rho(\bphi(\bx(T)))$ endowed with the topology induced by the weak-$\star$ topology of \linebreak $L^\infty(\Omega,\Fpazo,\Pp)$, we define $\Psi \colon \Xi \times \mathfrak{G} \to \R$ by
\[
  \Psi(\xi,\bg) \triangleq \E \left [ \xi \nabla \bphi(\bx(T)) \cdot \by(T; \bg) + \by_z(T; \bg) \right].
\]
From \cite[Theorem 2.4.9]{zalinescu2002convex}, we know that $\Xi$ is nonempty, convex and compact and that
\[
 D\rho(\bphi(\bx(T)); \nabla \bphi(\bx(T)) \cdot \by(T; \bg) ) = \max_{\xi \in \Xi} \E \left[ \xi\nabla \bphi(\bx(T)) \cdot \by(T; \bg) \right].
\]
It then follows from \eqref{eq:proof_PMP_3} that
\[
 \inf_{\bg \in \mathfrak{G}} \max_{\xi \in \Xi} \Psi(\xi,\bg) \geq 0.
\]
The mapping $\Psi$ is linear in each variable. Moreover, since
\[
 \mathfrak{G} \ni \bg \mapsto \by(\cdot;\bg) \in C^2_\F([0,T]\times\Omega;\R^{n+2})
\]
is continuous by \cite[Lemma 3.5]{Bonalli2023}, we deduce that $\Psi$ is continuous on $\Xi \times \mathfrak{G}$. Using Sion's minimax theorem \cite[Theorem 2.12]{Bonalli2023}, we obtain
\begin{equation}\label{eq:proof_PMP_5}
 \max_{\xi \in \Xi} \inf_{\bg \in \mathfrak{G}} \Psi(\xi,\bg) \geq 0.
\end{equation}
In particular, there exists $\xi \in \partial \rho(\bphi(\bx(T)))$ such that
\begin{equation}\label{eq:proof_PMP_6}
 \Psi(\xi,\bg) = \E \left [ \xi \nabla \bphi(\bx(T)) \cdot \by(T; \bg) + \by_z(T; \bg) \right] \geq 0 \quad \textnormal{for every $\bg \in \mathfrak{G}$.}
\end{equation}

\noindent\underline{\emph{Step 3: Adjoint dynamics and maximization condition.}}
We consider the linear BSDE
\begin{equation}\label{eq:proof_PMP_BSDE}
 \begin{cases}
  \mathrm{d}\bp(t) = - \left(\mathbf{A}^\top(t) \bp(t) + \sum_{i=1}^{n} \mathbf{D}_i^\top(t) \bq_i(t) \right) \mathrm{d}t + \bq(t) \mathrm{d}W(t) + \mathrm{d}\mathbf{N}(t), \\
  \bp(T) = -\xi \nabla \bphi(\bx(T)),
 \end{cases}
\end{equation}
where $\bq_i$ denotes the $i$-th column of $\bq$. Using \cite[Corollary 3.6]{PPS2018} we deduce that \eqref{eq:proof_PMP_BSDE} admits a unique solution
\[
 (\bp,\bq,\mathbf{N}) \in S^2_\F([0,T] \times \Omega;\R^{n+2}) \times L^2_\F([0,T] \times \Omega;\R^{(n+2)\times n}) \times \mathcal{H}^{2,\perp},
\]
where $\mathcal{H}^{2,\perp}$ denotes the space of $\R^{n+2}$-valued square integrable martingales starting from $0$ and strongly orthogonal to $W$.
Write $\bp = (p_x,p_y,p_z)$, $\bq = (q_x,q_y,q_z)$ and $\mathbf{N} = (N_x,N_y,N_z)$. Since the last two columns of $\mathbf{A}(t)$ and $\mathbf{D}_i(t)$ vanish and $\nabla \bphi(\bx(T)) = (\nabla\varphi(x(T)),1,0)$, the last two components of \eqref{eq:proof_PMP_BSDE} read
\[
 \begin{cases}
  \mathrm{d} p_y(t) = q_y(t) \mathrm{d}W(t) + \mathrm{d}N_y(t), \\
  \mathrm{d} p_z(t) = q_z(t) \mathrm{d}W(t) + \mathrm{d}N_z(t), \\
   p_y(T) = -\xi, \, p_z(T) = 0,
 \end{cases}
\]
so that $(p_z,q_z,N_z) = (0,0,0)$ by uniqueness. Moreover, since
\begin{multline*}
 \partial_x H(t,x(t),y(t),u(t),p_x(t),p_y(t),q_x(t)) \\ = D_x f(t,x(t),u(t))^\top p_x(t) + p_y(t) \nabla_x L(t,x(t)) + \sum_{i=1}^n D_x \sigma_i(x(t))^\top q_{x,i}(t),
\end{multline*}
where $q_{x,i}$ denotes the $i$-th column of $q_x$, we conclude that $(p_x,p_y,q_x,q_y,N_x,N_y)$ satisfies \eqref{eq:AdjointSDE_gen}.

Then for any $\bg \in \mathfrak{G}$ and $\by(\cdot;\bg) \in C^2_\F([0,T] \times \Omega; \R^{n+2})$ solving \eqref{eq:proof_PMP_4} we have, applying It\^o's formula to $(\bp,\by) \mapsto \bp \cdot \by$
\begin{align*}
 - \E \left[\xi \nabla \bphi(\bx(T)) \cdot \by(T;\bg) \right] & = \E \left [\int_0^T \bp(t) \cdot \bg(t) \, \mathrm{d}t \right] \\
 &= \E \left [\int_0^T \left( p_x(t) \cdot g_x(t) + p_y(t) g_y(t) \right) \mathrm{d}t \right],
\end{align*}
where $\bg = (g_x, g_y, g_z)$. Combining the latter with \eqref{eq:proof_PMP_yz} and \eqref{eq:proof_PMP_6}, we deduce that
\begin{equation}\label{eq:proof_PMP_7}
 0 \leq \Psi(\xi,\bg) = - \E \left [\int_0^T \left( p_x(t) \cdot g_x(t) + p_y(t) g_y(t) - g_z(t) \right) \mathrm{d}t \right] \quad \textnormal{for every } \bg \in \mathfrak{G}.
\end{equation}
Let $\tilde u \in L^2_\F([0,T] \times \Omega; U)$. Since $\bff(t,\bx(t),\tilde u(t)) \in \Phi(t,\bx(t))$ and $\Phi(t,\bx(t))$ is convex by \cref{lem:PMP_gen}, the bounded progressively measurable process
\begin{align*}
 \bg(t) & \triangleq \bff(t,\bx(t),\tilde u(t)) - \bff(t,\bx(t),u(t)) \\
 & = \left( f(t,x(t),\tilde u(t)) - f(t,x(t),u(t)), \, 0, \, \psi(t,\tilde u(t)) - \psi(t,u(t)) \right)
\end{align*}
satisfies $\bg \in \mathfrak{G}$. Plugging it into \eqref{eq:proof_PMP_7} and recalling the definition of $H$, we obtain
\begin{multline}\label{eq:proof_PMP_8}
 \E \left[ \int_0^T  H(t,x(t),y(t),\tilde u(t), p_x(t), p_y(t), q_x(t)) \mathrm{d}t \right] \\ - \E \left[ \int_0^T H(t,x(t),y(t),u(t), p_x(t), p_y(t), q_x(t)) \mathrm{d}t \right] \leq 0
\end{multline}
for every $\tilde u \in L^2_\F([0,T] \times \Omega; U)$.
We then obtain the pointwise condition as in \cite{Bonalli2023}. Set
\[
 [0,T] \times U \ni (t,v) \mapsto h(t,v) \triangleq H(t,x(t),y(t),v,p_x(t),p_y(t),q_x(t)) \in \R,
\]
and, for $m \geq 1$, consider the set-valued mapping $\tilde U_m \colon [0,T] \times \Omega \rightrightarrows U$ defined by
\[
 \tilde U_m(t,\omega) \triangleq \left\{ v \in U \textnormal{ such that } h(t,v) \geq h(t,u(t)) + \frac{1}{m} \right\}.
\]
Notice that $\tilde U_m$ is progressively measurable with closed values. Define also the progressively measurable set
\[
 E_m \triangleq \left \{(t,\omega) \in [0,T] \times \Omega : \tilde U_m(t,\omega) \neq \varnothing \right\}.
\]
If $(\mathrm{d}t \otimes \mathrm{d}\Pp)(E_m) > 0$, then, by \cite[Theorem 2.6]{Bonalli2023}, there exists $\tilde u_m \in L^2_\F([0,T] \times \Omega; U)$ such that $\tilde u_m(t,\omega) \in \tilde U_m(t,\omega)$ for a.e. $(t,\omega) \in E_m$ and $\tilde u_m(t,\omega) = u(t,\omega)$ otherwise, so that the left-hand side of \eqref{eq:proof_PMP_8} with $\tilde u = \tilde u_m$ is bounded from below by $\frac{1}{m} (\mathrm{d}t \otimes \mathrm{d}\Pp)(E_m) > 0$, a contradiction. Hence $\bigcup_{m \geq 1} E_m$ is $\mathrm{d}t \otimes \mathrm{d}\Pp$-negligible, so that \eqref{eq:maximization_gen} holds almost everywhere.
\end{proof}

\section{Some standard estimates for degenerate second-order Hamilton--Jacobi equations}
\label{section:estimates_HJ}

In this section we gather some classical results and estimates for classical solutions to Hamilton--Jacobi equations of the following form
 \begin{equation}\label{eq:HJ_gen}
  \begin{cases}
    \partial_t v - \tr\left(A(x) D^2 v \right) + \bH(t,x,\nabla v) = 0 \quad & \textnormal{in } (0,T] \times \R^n \\
    v(0,\cdot) = v_0,
  \end{cases}
 \end{equation}
 where $T>0$, $\bH \in C([0,T] \times \R^n \times \R^n)$, $v_0 \in C_b(\R^n)$ and $A = \sigma \sigma^\top \geq 0$ for some bounded and Lipschitz continuous $\sigma \colon \R^n \to \R^{n \times m}$ and some $m \geq 1$.
We make the following assumption.

 \begin{enumerate}[label={\rm\textbf{(HJ\arabic*)}},leftmargin=*]
  \setcounter{enumi}{\value{assumptions}}
  \item \label{h:modulus} We assume that, for every $R > 0$, there exists a nondecreasing function $\omega_R \colon \R_+ \to \R_+$ such that $\omega_R(r) \xrightarrow{r \to 0} 0$ and
  \begin{equation}\label{eq:modulus}
    \sup_{(t,x) \in [0,T] \times \R^n} \module{\bH(t,x,p) - \bH(t,x,q)} \leq \omega_R(\module{p - q}) \quad \textnormal{for all } p,q \in \bar B_{\R^n}(0,R).
 \end{equation}
 \end{enumerate}

 We first recall the following comparison principle.
\begin{thm}[Comparison principle]\label{thm:comparison}
Let $v, \, w \in C^{1,2}((0,T] \times \R^n) \cap C_b([0,T] \times \R^n)$ be sub- and super-solutions to
 \begin{equation}
    \partial_t v - \tr\left(A(x) D^2 v \right) + \bH(t,x,\nabla v) = 0 \quad \textnormal{in } (0,T] \times \R^n,
 \end{equation}
 respectively.
 Assume that one of the following holds:
 \begin{enumerate}[label={\rm(\roman*)}]
  \item \label{item:comparison_1} \ref{h:modulus} holds and $\nabla v, \, \nabla w \in C_b([0,T] \times \R^n; \R^n)$;
  \item \label{item:comparison_2} there exists $C_\bH > 0$ such that
  \[
   \module{\bH(t,x,p) - \bH(t,x,q)} \leq C_\bH \module{p - q}
  \]
  for every $p, \, q \in \R^n$.
 \end{enumerate}
 Then
 \[
    v(t,x) - w(t,x) \leq \sup_{x \in \R^n} \left \{ \left[v(0,x) - w(0,x) \right]_+ \right \} \quad \textnormal{for all } (t,x) \in [0,T] \times \R^n.
 \]
\end{thm}
\begin{proof}
 We prove the result in the case of \ref{item:comparison_1}, the other one being simpler. Set
 \[
    M_0 \triangleq \sup_{x \in \R^n} \left(v(0,x) - w(0,x) \right)_+
 \]
 and define
 \[
    V(t,x) = \left(v(t,x) - w(t,x) \right)e^{-\epsilon t} - \delta \langle x \rangle - M_0,
 \]
 where $\epsilon, \, \delta > 0$ and $\langle x \rangle = \sqrt{1 + \module{x}^2}$. Notice that
 \begin{multline}\label{eq:comparison_1}
  \partial_t V(t,x) - \tr(A(x) D^2V(t,x)) + \epsilon V(t,x) \\ \leq \left(\bH(t,x,\nabla w(t,x)) - \bH(t,x,\nabla v(t,x))\right) e^{-\epsilon t} + \delta \tr(A(x) \Psi(x))
 \end{multline}
 for all $(t,x) \in (0,T] \times \R^n$, where
 \[
    \Psi(x) = \langle x \rangle^{-1} \left(I_n - \frac{x \otimes x}{1 + \module{x}^2}\right).
 \]
 Set also
 \[
    M_{\epsilon,\delta} \triangleq \sup_{(t,x) \in [0,T] \times \R^n} V(t,x)
 \]
 and notice that $M_{\epsilon,\delta}$ is decreasing in $\delta$ for fixed $\epsilon$.
 We claim that
 \begin{equation}\label{eq:comparison_2}
    \lim_{\delta \searrow 0} M_{\epsilon,\delta} \leq 0 \quad \textnormal{for all } \epsilon > 0.
 \end{equation}
 Indeed, fix $\epsilon > 0$ and let $(\delta_n)_{n \in \N}$ be a sequence converging to zero. We may assume that $M_{\epsilon, \delta_n} \geq \eta > 0$ for all $n \in \N$, since otherwise there is nothing to prove. Since $v$ and $w$ are bounded, we have $\lim_{\module{x} \to +\infty}V(t,x) = -\infty$, so that there exists a sequence $(t_n, x_n)_{n \in \N}$ such that $M_{\epsilon,\delta_n} = V(t_n,x_n)$. Moreover, since $V(0,x) \leq 0 < \eta$ for all $x \in \R^n$, we deduce that $t_n > 0$ for all $n \in \N$. It then follows from \eqref{eq:comparison_1} and the optimality conditions that
 \begin{equation}
  \begin{split}
  \epsilon \eta &\leq \left(\bH \left(t_n,x_n, \nabla v(t_n,x_n) - \delta_n e^{\epsilon t_n} \langle x_n \rangle^{-1} x_n \right) - \bH(t_n,x_n, \nabla v(t_n,x_n)) \right)e^{-\epsilon t_n}\\
  & \quad + \delta_n \tr(A(x_n) \Psi(x_n)).
  \end{split}
 \end{equation}

 Using \ref{h:modulus} and the fact that $\langle x_n \rangle^{-1} \module{x_n} \leq 1$ and $\tr(A(x) \Psi(x)) \leq \tr(A(x)) \leq C \norm{A}{\infty}$, we deduce that
 \[
    \epsilon \eta \leq \omega_L(\delta_n e^{\epsilon T}) + \delta_n C \norm{A}{\infty},
 \]
 where $L = \max\{ \norm{\nabla v}{\infty}, \norm{\nabla w}{\infty} \}$.
 We obtain a contradiction by passing to the limit $n \to \infty$, which proves the claim.

Hence, we have
\[
  v(t,x) - w(t,x) \leq  M_0 e^{\epsilon t}.
\]
We conclude the proof by passing to the limit $\epsilon \searrow 0$.
\end{proof}

In what follows, we recall three classical estimates for second-order Hamilton--Jacobi equations which are used in \cref{section:hjb}. We prove them in the framework of classical solutions for the sake of simplicity, since this is sufficient for our purpose, but they can be naturally generalized to viscosity solutions.
The first one uses the comparison principle to deduce a time derivative estimate from a spatial Lipschitz estimate. See also \cite[Proposition 1.5]{D2019} in the case where $\bH$ does not depend on $t$.
\begin{prop}[Estimate on $\partial_t v$]\label{prop:estimate_vt}
 Assume \ref{h:modulus} and that, for every $R > 0$ there exists $C_R > 0$ such that
 \begin{equation}\label{eq:H_lip_t}
    \sup_{(x,p) \in \R^n \times \bar B_{\R^n}(0,R)} \module{\bH(t,x,p) - \bH(s,x,p)} \leq C_R \module{t -s} \quad \textnormal{for all } t, \, s \in [0,T]
 \end{equation}
 and
 \[
    \sup_{(t,x,p) \in [0,T] \times \R^n \times \bar B_{\R^n}(0,R)} \module{\bH(t,x,p)} \leq C_R.
 \]
 Then, for every solution $v \in C^{1,2}((0,T] \times \R^n) \cap C_b([0,T] \times \R^n)$ with $\nabla v \in C_b([0,T] \times \R^n; \R^n)$ to \eqref{eq:HJ_gen} with $v_0 \in C^2_b(\R^n)$ such that
 \[
  \sup_{(t,x) \in (0,T) \times \R^n} \left \{\module{v(t,x)} + \module{\nabla v(t,x)} \right\} \leq L
 \]
for some $L >0$, we have
\[
  \norm{\partial_t v}{\infty} \leq C_L \left(1 + e^T \right) + \norm{A}{\infty} \norm{D^2 v_0}{\infty}.
\]
\end{prop}
\begin{proof}
Let $h > 0$ and set $v_h(t,x) = v(t+h,x) - C_L h e^t$ for $(t,x) \in [0,T-h] \times \R^n$. Notice that
 \begin{multline*}
  \partial_t v_h(t,x) - \tr\left(A(x) D^2 v_h(t,x) \right) + \bH(t,x,\nabla v_h(t,x)) \\
  = \left(\bH(t,x,\nabla v_h(t,x)) - \bH(t+h ,x,\nabla v_h(t,x)) \right) - C_L h e^t
 \end{multline*}
  for all $(t,x) \in (0,T-h] \times \R^n$. From \eqref{eq:H_lip_t}, it follows that
  \[
      \partial_t v_h(t,x) - \tr\left(A(x) D^2 v_h(t,x) \right) + \bH(t,x,\nabla v_h(t,x)) \leq 0
  \]
  and we deduce from the comparison principle \cref{thm:comparison} that
  \begin{equation}
  \begin{split}
   v(t+h,x) - v(t,x) - C_L h e^t & \leq \sup_{x\in \R^n} \left(v(h,x) - v(0,x) - C_L h \right)_+ \\
   & \leq \sup_{x\in \R^n} \left(v(h,x) - v(0,x) \right)_+
  \end{split}
  \end{equation}
  for all $(t,x) \in [0,T-h] \times \R^n$. Similarly, for
  \[
    w_h(t,x) = v(t+h,x) + C_L he^t,
  \]
  we have
  \[
      \partial_t w_h(t,x) - \tr\left(A(x) D^2 w_h(t,x) \right) + \bH(t,x,\nabla w_h(t,x)) \geq 0,
  \]
  so that
  \[
    v(t,x) - v(t+h,x) - C_L he^t \leq \sup_{x \in \R^n}(v(0,x) - v(h,x))_+
  \]
  for all $(t,x) \in [0,T-h] \times \R^n$. This proves that
  \begin{equation}
   \module{v(t+h,x) - v(t,x)} \leq \norm{v(h,\cdot) - v(0,\cdot)}{\infty} + C_L e^T h
  \end{equation}
  for all $(t,x) \in [0,T-h] \times \R^n$. Set
  \[
    \bar C \triangleq \sup_{(t,x,p) \in [0,T] \times \R^n \times \bar B(0,\norm{D v_0}{\infty})} \module{\bH(t,x,p)} + \norm{A}{\infty} \norm{D^2 v_0}{\infty}.
  \]
  Then the functions
  \[
    [0,T] \times \R^n \ni (t,x) \mapsto v_0(x) \pm \bar C t
  \]
  are super- and sub-solutions to \eqref{eq:HJ_gen}. It follows from \cref{thm:comparison} that
  \[
    v_0(x) - \bar C t \leq v(t,x) \leq v_0(x) + \bar C t,
  \]
  and hence
  \[
    \module{v(h,x) - v_0(x)} \leq \bar C h.
  \]
  We conclude that
  \[
    \module{v(t+h,x) - v(t,x)} \leq \left(\bar C + C_Le^T\right) h
  \]
  for all $(t,x) \in [0,T-h] \times \R^n$. We conclude the proof by dividing by $h$, using \linebreak $\bar C \leq C_L + \norm{A}{\infty} \norm{D^2 v_0}{\infty}$, and passing to the limit $h \to 0$.
\end{proof}

If we drop \eqref{eq:H_lip_t} in the previous result, it is still possible to prove the following Hölder in time estimate.
\begin{prop}[Hölder in time estimate]\label{prop:estimate_holder}
 Assume \ref{h:modulus} and that, for every $R > 0$
 \[
   C_R \triangleq \sup_{(t,x,p) \in [0,T] \times \R^n \times \bar B_{\R^n}(0,R)} \module{\bH(t,x,p)} < \infty.
 \]
 Then, for every solution $v \in C^{1,2}((0,T] \times \R^n) \cap C_b([0,T] \times \R^n)$ to \eqref{eq:HJ_gen} such that
 \[
  \sup_{(t,x) \in (0,T) \times \R^n} \left \{\module{v(t,x)} + \module{\nabla v(t,x)} \right\} \leq L
 \]
for some $L >0$, there exists $C >0$, depending on $n$, $\norm{v}{\infty}$ and $\norm{A}{\infty}$, such that
\[
  \module{v(t+h,x) - v(t,x)}\leq C(L + C_L) \sqrt{h}
\]
for every $(t,x) \in [0,T] \times \R^n$ and $h > 0$ such that $t + h \leq T$.
\end{prop}
\begin{proof}
 We argue by comparison with barrier functions. Fix $(t_0,x_0) \in [0,T) \times \R^n$, $h \in (0,1)$ and let $\xi \in C^2_b(\R)$ be nondecreasing with $\xi(s) = s$ for all $\module{s} \leq 2L$, $0 \leq \xi' \leq 1$, $\xi \geq 2L$ on $[2L,+\infty)$ and $\xi'' \leq 0$ on $[0,+\infty)$. Define
 \[
    w_h(t,x) \triangleq v(t_0,x_0) + K \left(1 + \frac{1}{\sqrt{h}} \right)(t - t_0) + \xi\left(L \sqrt{h + \module{x - x_0}^2} \right).
 \]
 Notice that $w_h \in C^{1,2}((t_0,T) \times \R^n) \cap C_b([t_0,T] \times \R^n)$, that $w_h(t_0,x) \geq v(t_0,x)$ for all $x \in \R^n$. Observe also that
 \begin{gather*}
  \nabla w_h (t,x) = L \xi'\left(L \sqrt{h + \module{x - x_0}^2} \right) \frac{x - x_0}{\sqrt{h + \module{x - x_0}^2}}
 \end{gather*}
 and
 \begin{multline*}
  D^2 w_h(t,x) = \frac{L \xi'\left(L \sqrt{h + \module{x - x_0}^2} \right)}{\sqrt{h + \module{x - x_0}^2}} \left(I_n - \frac{(x - x_0) \otimes (x - x_0)}{h + \module{x - x_0}^2} \right) \\ + L^2 \xi''\left(L \sqrt{h + \module{x - x_0}^2} \right)\frac{(x - x_0) \otimes (x - x_0)}{h + \module{x - x_0}^2},
 \end{multline*}
 so that
 \[
    \module{\nabla w_h} \leq L \quad \textnormal{and } \quad \tr\left(A(x)D^2w_h(t,x)\right) \leq \frac{n L \norm{A}{\infty}}{\sqrt{h}},
 \]
 where we used that $A \geq 0$ and $\xi'' \leq 0$ on $[0,+\infty)$. It follows that $w_h$ satisfies
 \begin{align*}
  \partial_t w_h - \tr\left(A(x) D^2 w_h \right) + \bH(t,x,\nabla w_h) & \geq K\left(1 + \frac{1}{\sqrt{h}} \right) - \frac{n L \norm{A}{\infty}}{\sqrt{h}} - C_{L} \\
  & \geq 0
 \end{align*}
 for $K \geq \max \left \{n L \norm{A}{\infty},\, C_L \right \}$. It then follows from the comparison principle \cref{thm:comparison} that $v(t,x) \leq w_h(t,x)$ in $[t_0,T] \times \R^n$. In particular
 \[
    v(t_0 +h ,x_0) - v(t_0,x_0) \leq K(h + \sqrt{h}) + \xi(L \sqrt{h}).
 \]
 Similarly, we may build a subsolution to \eqref{eq:HJ_gen} and conclude that
 \[
   \module{v(t_0 + h,x_0) - v(t_0,x_0)} \leq K(h + \sqrt{h}) + \xi(L \sqrt{h}) \leq (2K + L) \sqrt{h}.
 \]
 Since $K$ is independent of $(t_0,x_0)$, this concludes the proof for $h \in (0,1)$, while, for $h \geq 1$, we simply have $\module{v(t_0 + h,x_0) - v(t_0,x_0)} \leq 2L \sqrt{h}$. Choosing $K = \max\{nL\norm{A}{\infty}, C_L\}$, we have $2K + L \leq (2n\norm{A}{\infty} + 2)(L + C_L)$, so that the result holds with $C = 2n \norm{A}{\infty} + 2$.
\end{proof}

We also recall the following semiconcavity estimate whose proof is adapted from \cite[Theorem VII.3]{IL1990} where the result is proved for an elliptic equation under slightly more restrictive assumptions.
\begin{thm}[Semiconcavity]\label{thm:semiconcavity}
 Assume that \ref{h:modulus} holds and that, for every $R > 0$, there exists $\kappa_R > 0$ such that
 \begin{multline}\label{h:semiconvex}
     \bH(t,x+h_1,p + k_1) + \bH(t,x-h_2,p - k_2) - 2 \bH(t,x,p) \\ \geq - \frac{\kappa_R}{2} \left( \module{h_1 - h_2} + \module{k_1 - k_2} + \module{h_1}^2 + \module{h_2}^2 + \module{h_1}\module{k_1} + \module{h_2}\module{k_2} \right)
 \end{multline}
 for every $(t,x,p) \in [0,T] \times \R^n \times \bar B_{\R^n}(0,R)$ and $(h_i,k_i) \in \R^n \times \R^n$ such that $p + k_1,\, p - k_2 \in \bar B_{\R^n}(0,R)$. Assume also that $v_0 \in W^{2,\infty}(\R^n)$  and that $\sigma \in W^{2,\infty}(\R^n; \R^{n \times m})$.
 Then, for every solution $v \in C^{1,2}((0,T] \times \R^n) \cap C_b([0,T] \times \R^n)$ to \eqref{eq:HJ_gen} such that
 \[
  \sup_{(t,x) \in (0,T) \times \R^n} \module{\nabla v(t,x)} \leq L
 \]
for some $L >0$, we have
\[
  \sup_{(t,x)\in [0,T] \times \R^n} \left\{v(t,x+h) + v(t,x-h) - 2 v(t,x) \right\} \leq C \left(1 + \norm{v_0}{W^{2,\infty}}\right) \module{h}^2
\]
for some $C >0$ depending on $L$, $T$, $\kappa_{L + 1}$ and $\norm{\sigma}{W^{2,\infty}}$.
\end{thm}

\begin{rmk}\label{rem:semiconcavity}
 Notice that $\bH$ satisfies \eqref{h:semiconvex} if it is convex in $p$ and of class $C^2$ with respect to $(x,p)$ and if, for every $R > 0$, $\bH_x$, $\bH_p$ and $\bH_{xp}$ are bounded and $\bH_{xx}$ is bounded from below on $[0,T] \times \R^n \times \bar B_{\R^n}(0,R)$.
\end{rmk}

\begin{proof}[Proof of \cref{thm:semiconcavity}]
We are going to prove that there exists $ C > 0$ such that
\begin{equation}\label{eq:semiconcavity_6}
  v(t,x) + v(t,y) - 2v(t,z) \leq C \left(\delta + \frac{1}{\delta} \left(\module{x - z}^4 + \module{y - z}^4 + \module{x + y - 2z}^2 \right) \right)
\end{equation}
for all $\delta > 0$ and $(t,x,y,z) \in [0,T] \times \R^{3n}$. Indeed, if \eqref{eq:semiconcavity_6} holds, the conclusion follows from the choice $x = z+h$, $y = z - h$ and $\delta = \module{h}^2$.

 Let $\delta > 0$ and define $\Phi \colon \R^{3n} \to \R$ and $V \colon [0,T] \times \R^{3n} \to \R$ by
 \begin{align*}
  \Phi(x,y,z) & = \bar C \left(\delta + \frac{1}{\delta} \left(\module{x - z}^4 + \module{y - z}^4 + \module{x + y - 2z}^2 \right) \right), \\
  V(t,x,y,z) & = \left(v(t,x) + v(t,y) - 2 v(t,z)\right) e^{- \lambda t} - \Phi(x,y,z) - \eta \langle z \rangle,
 \end{align*}
 where $\bar C \triangleq 1 + \norm{v_0}{W^{2,\infty}}$, $\lambda > 0$, $0< \eta \leq 1$ and $\langle z \rangle \triangleq \sqrt{1 + \module{z}^2}$.
 Notice first that
 \begin{multline}\label{eq:semiconcavity_1}
  \partial_t V - \tr(\mathbf{A}(x,y,z) D^2 V) + \lambda V \\ = - \left(\bH(t,x,\nabla v(x)) + \bH(t,y,\nabla v(y)) - 2 \bH(t,z,D v(z)) \right)e^{-\lambda t} \\ + \tr(\mathbf{A}(x,y,z) D^2\Phi(x,y,z)) + \eta \langle z \rangle^{-1}\tr(A( z) \Psi( z)) - \lambda \Phi(x,y,z) - \lambda \eta \langle z \rangle,
 \end{multline}
 where
 \[
    \mathbf{A}(x,y,z) \triangleq \begin{pmatrix} \sigma(x) \sigma(x)^\top & \sigma(x) \sigma(y)^\top & \sigma(x) \sigma(z)^\top \\ \sigma(y) \sigma(x)^\top & \sigma(y) \sigma(y)^\top & \sigma(y) \sigma(z)^\top \\ \sigma(z) \sigma(x)^\top & \sigma(z) \sigma(y)^\top & \sigma (z) \sigma(z)^\top \end{pmatrix} \geq 0,
 \]
 \begin{align*}
  & D^2\Phi(x,y,z) =
  \frac{4 \bar C}{\delta}\begin{pmatrix}
  \module{x - z}^2 I_n & 0 & - \module{x - z}^2 I_n \\ 0 & \module{y-z}^2 I_n & - \module{y - z}^2 I_n \\
  - \module{x - z}^2 I_n & - \module{y - z}^2 I_n & (\module{x - z}^2 + \module{y - z}^2) I_n
  \end{pmatrix}
  \\ & \quad + \frac{8 \bar C}{\delta} \begin{pmatrix}(x - z) \otimes (x-z) & 0 & -(x - z) \otimes (x - z)\\
                                0 & (y - z) \otimes(y - z) & - (y - z) \otimes (y - z) \\
                                -(x - z) \otimes (x - z) & -(y - z) \otimes (y-z) & (x - z) \otimes (x - z) + (y-z) \otimes (y - z)
                               \end{pmatrix} \\
  & \quad + \frac{2 \bar C}{\delta} \begin{pmatrix} I_n & I_n & - 2I_n \\ I_n & I_n & -2I_n \\ - 2I_n & -2 I_n & 4I_n  \end{pmatrix}
 \end{align*}
 and
 \[
  \Psi(z) = I_n - \frac{z \otimes z}{1 + \module{z}^2}.
\]
 Since $v$ is bounded, we have
 \[
    \lim_{\module{(x,y,z)} \to + \infty} V(t,x,y,z)= - \infty,
 \]
 so that there exists $(\bar t, \bar x, \bar y, \bar z) \in [0,T] \times \R^{3n}$ such that
 \[
    M_\eta \triangleq \sup_{(t,x,y,z)\in[0,T]\times\R^{3n}} V(t,x,y,z) = V(\bar t, \bar x, \bar y, \bar z).
 \]
If $\bar t = 0$, we directly obtain $ M_\eta \leq 0$.
On the other hand, if $\bar t >0$, we have
 \begin{gather*}
    \nabla v(\bar t, \bar x) = e^{\lambda \bar t} D_x \Phi(\bar t, \bar x, \bar y, \bar z) , \quad \nabla v(\bar t, \bar y) = e^{\lambda \bar t} D_y \Phi(\bar t, \bar x, \bar y, \bar z), \\ \nabla v(\bar t, \bar z) = - \frac{e^{\lambda \bar t}}{2} \left(D_z \Phi(\bar t, \bar x, \bar y, \bar z) + \eta \langle \bar z \rangle^{-1} \bar z \right),\\
    \partial_t V(\bar t, \bar x, \bar y, \bar z) \geq 0, \quad D^2 V(\bar t, \bar x, \bar y, \bar z) \leq 0.
 \end{gather*}
In particular, we have
\[
  \max \left \{ e^{\lambda \bar t }\module{D_x \Phi(\bar t, \bar x, \bar y, \bar z)}, \, e^{\lambda \bar t} \module{D_y \Phi(\bar t, \bar x, \bar y, \bar z)}, \, \frac{e^{\lambda \bar t}}{2} \module{D_z \Phi(\bar t, \bar x, \bar y, \bar z) + \eta \langle \bar z \rangle^{-1} \bar z}  \right\} \leq L.
\]

Setting $\bar p = \frac{2\bar C}{\delta}(\bar x + \bar y - 2 \bar z)$, it then follows from \eqref{eq:semiconcavity_1} that
\begin{equation}\label{eq:semiconcavity_5}
\begin{split}
 \lambda M_\eta & \leq - \bH\left(\bar t, \bar x, e^{\lambda \bar t} \left(\bar p + 4 \delta^{-1} \bar C(\bar x - \bar z) \module{\bar x - \bar z}^2 \right) \right) e^{-\lambda \bar t} \\
 & \quad  - \bH \left(\bar t, \bar y, e^{\lambda \bar t} \left(\bar p + 4 \delta^{-1}\bar C(\bar y - \bar z)\module{\bar y - \bar z}^2\right) \right) e^{-\lambda \bar t} \\
 & \quad + 2\bH\left(\bar t, \bar z, e^{\lambda \bar t} \left(\bar p + 2\bar C \delta^{-1}((\bar x - \bar z) \module{\bar x - \bar z}^2 + (\bar y - \bar z)\module{\bar y- \bar z}^2) - \frac{\eta}{2} \langle \bar z \rangle^{-1} \bar z \right) \right) e^{- \lambda \bar t} \\
 & \quad + \tr(\mathbf{A}(\bar x, \bar y, \bar z) D^2 \Phi(\bar x, \bar y, \bar z)) + \eta \langle \bar z \rangle^{-1}\tr(A(\bar z) \Psi( \bar z)) - \lambda \Phi(\bar t, \bar x, \bar y, \bar z).
\end{split}
\end{equation}
Since $\module{\langle \bar z \rangle^{-1} \bar z} \leq 1$ and $\module{\nabla v(\bar t, \bar z)} \leq L$, choosing $\eta \leq 2 e^{-\lambda T}$, we deduce from \ref{h:modulus} that
\begin{equation}\label{eq:semiconcavity_7}
\begin{split}
 \lambda M_\eta & \leq - \bH\left(\bar t, \bar x, e^{\lambda \bar t} \left(\bar p + 4 \delta^{-1} \bar C(\bar x - \bar z) \module{\bar x - \bar z}^2 \right) \right)  e^{-\lambda \bar t} \\
 & \quad - \bH \left(\bar t, \bar y, e^{\lambda \bar t} \left(\bar p + 4 \delta^{-1}\bar C(\bar y - \bar z)\module{\bar y - \bar z}^2\right) \right) e^{-\lambda \bar t} \\
 & \quad + 2\bH\left(\bar t, \bar z, e^{\lambda \bar t} \left(\bar p + 2\bar C \delta^{-1}((\bar x - \bar z) \module{\bar x - \bar z}^2 + (\bar y - \bar z)\module{\bar y- \bar z}^2) \right) \right) e^{- \lambda \bar t} \\
 & \quad + \tr(\mathbf{A}(\bar x, \bar y, \bar z) D^2 \Phi(\bar x, \bar y, \bar z)) + \eta \langle \bar z \rangle^{-1}\tr(A(\bar z) \Psi( \bar z)) - \lambda \Phi(\bar t, \bar x, \bar y, \bar z) \\
 & \quad + 2\omega_{L+1}\left(e^{\lambda T}\eta/2\right).
\end{split}
\end{equation}
From \eqref{h:semiconvex}, applied with $x = \bar z$, $h_1 = \bar x - \bar z$, $h_2 = \bar z - \bar y$,
\begin{align*}
 p & = e^{\lambda \bar t} \left(\bar p + 2\bar C \delta^{-1}\left((\bar x - \bar z) \module{\bar x - \bar z}^2 + (\bar y - \bar z)\module{\bar y- \bar z}^2 \right)\right) \\
 k_1 = k_2 & = 2 \bar C \delta^{-1} e^{\lambda \bar t} \left((\bar x - \bar z) \module{\bar x - \bar z}^2 - (\bar y - \bar z)\module{\bar y- \bar z}^2\right)
\end{align*}
so that $p + k_1 = \nabla v(\bar t, \bar x)$, $p - k_2 = \nabla v(\bar t, \bar y)$ and $\module{p} \leq L + 1$, we have
\begin{align*}
 &- \bH\left(\bar t, \bar x, e^{\lambda \bar t} \left(\bar p + 4 \delta^{-1} \bar C(\bar x - \bar z) \module{\bar x - \bar z}^2 \right) \right)  e^{-\lambda \bar t} \\
 & \qquad - \bH \left(\bar t, \bar y, e^{\lambda \bar t} \left(\bar p + 4 \delta^{-1}\bar C(\bar y - \bar z)\module{\bar y - \bar z}^2\right) \right) e^{-\lambda \bar t} \\
 & \qquad  + 2\bH\left(\bar t, \bar z, e^{\lambda \bar t} \left(\bar p + 2\bar C \delta^{-1}((\bar x - \bar z) \module{\bar x - \bar z}^2 + (\bar y - \bar z)\module{\bar y- \bar z}^2) \right) \right) e^{- \lambda \bar t} \\
 & \quad \leq \frac{\kappa_{L+1}}{2} \left( \module{\bar x + \bar y - 2 \bar z} + \module{\bar x - \bar z}^2 + \module{\bar y - \bar z}^2 \right) \\
 & \qquad + \frac{\kappa_{L+1} \bar C}{\delta} \left(\module{\bar x - \bar z}^4 + \module{\bar y - \bar z}^4 + \module{\bar x - \bar z}\module{\bar y - \bar z}^3 + \module{\bar y - \bar z} \module{\bar x - \bar z}^3 \right) \\
 & \quad \leq C_1 \Phi(\bar t, \bar x, \bar y, \bar z)
\end{align*}
for some $C_1 > 0$ depending only on $\kappa_{L+1}$, where we have used Young's inequality to obtain the last inequality.
It then follows from \eqref{eq:semiconcavity_7} that
\begin{multline}\label{eq:semiconcavity_8}
 \lambda M_\eta \leq  \tr(\mathbf{A}(\bar x, \bar y, \bar z) D^2\Phi(\bar x, \bar y, \bar z)) + \eta \langle \bar z \rangle^{-1}\tr(A(\bar z) \Psi( \bar z)) \\ + (C_1 - \lambda) \Phi(\bar t, \bar x, \bar y, \bar z) + 2\omega_{L+1}\left(e^{\lambda T}\eta/2\right).
\end{multline}
We then compute
\begin{align*}
  & \tr(\mathbf{A}(\bar x, \bar y, \bar z) D^2\Phi(\bar x, \bar y, \bar z)) \\
  & \quad = \frac{4 \bar C}{\delta}\left[ \module{\bar x - \bar z}^2 \tr \left( \left(\sigma(\bar x) - \sigma(\bar z) \right) \left(\sigma(\bar x) - \sigma(\bar z) \right)^\top \right) \right] \\
  & \qquad + \frac{4 \bar C}{\delta}\left[ \module{\bar y - \bar z}^2 \tr \left( \left(\sigma(\bar y) - \sigma(\bar z) \right) \left(\sigma(\bar y) - \sigma(\bar z) \right)^\top \right)\right] \\
  & \qquad + \frac{8 \bar C}{\delta}  \tr \left[(\bar x - \bar z) \otimes (\bar x - \bar z)\left( \left(\sigma(\bar x) - \sigma(\bar z) \right) \left(\sigma(\bar x) - \sigma(\bar z) \right)^\top \right) \right] \\
  & \qquad +  \frac{8 \bar C}{\delta} \tr \left[(\bar y - \bar z) \otimes (\bar y - \bar z) \left( \left(\sigma(\bar y) - \sigma(\bar z) \right) \left(\sigma(\bar y) - \sigma(\bar z) \right)^\top \right) \right]\\
  & \qquad + \frac{2 \bar C}{\delta} \tr \left[\left(\sigma(\bar x) + \sigma(\bar y) - 2 \sigma(\bar z) \right) \left(\sigma(\bar x) + \sigma(\bar y) - 2 \sigma(\bar z) \right)^\top \right] \\
  & \quad \leq C_2 \Phi(\bar t, \bar x, \bar y, \bar z)
\end{align*}
for some $C_2 > 0$ depending only on $\norm{\sigma}{W^{2,\infty}}$. It follows that
\begin{equation}
 \lambda M_\eta \leq  (C_1 + C_2 - \lambda) \Phi(\bar t, \bar x, \bar y, \bar z) + \eta \langle \bar z \rangle^{-1}\tr(A(\bar z) \Psi(\bar z)) + 2\omega_{L+1}\left(e^{\lambda T}\eta/2\right).
\end{equation}
Notice that
\[
  \tr(A(\bar z) \Psi(\bar z)) = \tr(A(\bar z)) - \frac{1}{1 + \module{\bar z}^2} \tr(A(\bar z)(\bar z \otimes \bar z)) \leq  C \norm{A}{\infty},
\]
so that
\[
  \eta\langle \bar z \rangle^{-1} \tr(A \Psi(\bar z)) \leq \eta C \norm{A}{\infty}.
\]
Thus, for $\lambda \geq C_1 + C_2$,
\[
 \limsup_{\eta \searrow 0} \lambda M_{\eta} \leq 0.
\]
Since $V \leq M_\eta$ on $[0,T] \times \R^{3n}$, letting $\eta \to 0$ yields
\[
 v(t,x) + v(t,y) - 2v(t,z) \leq e^{\lambda T} \Phi(x,y,z).
\]
This proves \eqref{eq:semiconcavity_6} with $C = \bar C e^{\lambda T}$ and concludes the proof.
\end{proof}

Finally, we recall the following standard fact.
\begin{lem}\label{lem:bootstrap}
 Assume that $A \in C^3_b(\R^n; \R^{n \times n})$ with $A \geq \nu I_n$ for some $\nu > 0$ and let \linebreak $\bH \in C([0,T] \times \R^n \times \R^n)$ be of class $C^2$ with respect to the last two variables. Assume that $\bH_{x}$, $\bH_{p}$, $\bH_{xx}$, $\bH_{pp}$ and $\bH_{xp}$ are jointly locally $\alpha$-Hölder continuous on $[0,T] \times \R^n \times \R^n$ for some $\alpha \in (0,1]$. Let $v \in C^{1+\alpha/2,2+\alpha}_{\loc}((0,T] \times \R^n) \cap C_b([0,T] \times \R^n)$ be a solution to \eqref{eq:HJ_gen} and set $v_i = \partial_{x_i} v$ and $w_{ij} = \partial^2_{x_ix_j} v$. Then $v_i,\, w_{ij} \in C^{1,2}((0,T) \times \R^{n})$ and satisfy
 \[
  \partial_t v_i - \tr(A(x) D^2 v_i)  + \bH_p(t, x, \nabla v) \cdot D v_i = \tr \left(A_{x_i}(x)D^2 v \right) -\bH_{x_i}(t, x, \nabla v) \quad \textnormal{in } (0,T) \times \R^n
 \]
 and
 \begin{multline*}
\partial_t w_{ij} - \tr(A(x) D^2 w_{ij}) + \bH_p(t,x,\nabla v) \cdot \nabla w_{ij}  \\ = \tr \left(A_{x_i}(x) D^2 v_j + A_{x_j}(x) D^2 v_i + A_{x_i x_j}(x) D^2v \right) - \bH_{x_jx_i}(t, x, \nabla v) \\ -  \left \langle \bH_{pp}(t, x, \nabla v) \nabla v_i, \nabla v_j \right \rangle  - \bH_{x_i p}(t, x, \nabla v) \cdot \nabla v_j - \bH_{x_jp}(t,x,\nabla v) \cdot \nabla v_i
 \end{multline*}
 in $(0,T) \times \R^n$, respectively.
\end{lem}
\begin{proof}
 For $1 \leq i \leq n$, $0 < \module{h} \leq 1$ let $v_i^h \colon [0,T] \times \R^n \to \R$ be defined by
 \[
  v_i^h(t,x) \triangleq h^{-1}\left(v(t,x + h e_i) - v(t,x)\right)
 \]
 where $(e_1, \dots, e_n)$ is the canonical basis of $\R^n$. Then, each $v_i^h$ is a classical solution to
\begin{equation}\label{eq:bootstrap_1}
  \partial_t v_i^h - \tr\left(A(x) D^2 v_i^h \right) + b_i^h(t,x) \cdot \nabla v_i^h = f_i^h(t,x) \quad \textnormal{in } (0,T] \times \R^n,
 \end{equation}
 with
 \begin{align*}
  b_i^h(t,x) & \triangleq \int_0^1 \bH_p\left(t, x + h e_i, \theta \nabla v(t,x + h e_i) + (1 - \theta) \nabla v(t,x) \right) \mathrm{d} \theta
 \end{align*}
 and
 \begin{multline*}
  f_i^h(t,x) \triangleq \tr\left( \left(\int_0^1 A_{x_i}(x + \theta h e_i) \mathrm{d} \theta \right) \, D^2 v(t,x + h e_i)\right)  - \int_0^1 \bH_{x_i}\left(t, x + \theta h e_i, \nabla v(t,x)\right) \mathrm{d} \theta.
 \end{multline*}
 For $\tau \in (0,T)$ and $R > 0$, we also set $Q_{\tau,R} \triangleq (\tau,T] \times B_{\R^n}(0,R)$.
 Since
 \[
  v \in C^{1+\alpha/2,2+\alpha}(Q_{\tau/2,R+2}), \quad A \in C^3_b(\R^n; \Spazo(n))
 \]
 and $\bH_p$, $\bH_x$ are locally $\alpha$-Hölder continuous, the functions $b_i^h$ and $f_i^h$ are bounded in $C^{\alpha/2,\alpha}(Q_{\tau/2,R+1})$ uniformly with respect to $h$, and $$\norm{v_i^h}{L^\infty(Q_{\tau/2,R+1})} \leq \norm{\nabla v}{L^\infty(Q_{\tau/2,R+2})}.$$ It then follows from the interior Schauder estimates \cite[Theorem 8.11.1]{K1996} that $v_i^h$ is bounded in $C^{1+\alpha/2,2+\alpha}(Q_{\tau,R})$ uniformly with respect to $h$. Since $v_i^h \to v_i$ pointwise as $h \to 0$, the Arzelà--Ascoli theorem yields $v_i \in C^{1+\alpha/2,2+\alpha}(Q_{\tau,R})$ and
 \[
  \partial_t v_i^h \to \partial_t v_i, \quad \nabla v_i^h \to \nabla v_i, \quad \textnormal{and} \quad D^2 v_i^h \to D^2 v_i
 \]
 uniformly on $Q_{\tau,R}$. Moreover,
 \[
  b_i^h \to \bH_p(\cdot,\cdot,\nabla v) \quad \textnormal{and} \quad f_i^h \to \tr(A_{x_i} D^2 v) - \bH_{x_i}(\cdot,\cdot,\nabla v)
 \]
uniformly on $Q_{\tau,R}$. Passing to the limit $h \to 0$ in \eqref{eq:bootstrap_1} we obtain the equation for $v_i$ in $Q_{\tau,R}$. Since $\tau$ and $R$ are arbitrary, we deduce that $v_i \in C^{1+\alpha/2,2+\alpha}_\loc((0,T] \times \R^n)$ and that the equation for $v_i$ holds in $(0,T) \times \R^n$. The equation for $w_{ij}$ is obtained similarly.
\end{proof}

\section{Bernstein's method for gradient bounds}
\label{section:bernstein}

In this section we consider a solution $v \in C^{1,2,2}((0,T] \times \R^d \times \R) \cap C_b([0,T] \times \R^d \times \R)$ to
\begin{equation}\label{eq:lin_berstein_1}
 \begin{cases}
 \begin{aligned}
  \partial_t v(t,x,y)& - \tr\left(A(x) D^2_x v(t,x,y)\right) - \nu \partial_y^2 v(t,x,y) \\ & \qquad  \qquad + b(t,x,y) \cdot \nabla v(t,x,y) = R_0(t,x,y)
  \end{aligned} \quad \textnormal{in } Q_T, \\
  v(0,\cdot,\cdot) = v_0 \quad \textnormal{in } \R^d \times \R,
 \end{cases}
\end{equation}
where $Q_T = (0,T) \times \R^d \times \R$, $A \in C_b^1(\R^d; \Spazo(d))$, $\nu > 0$, $b \in C_b([0,T] \times \R^d \times \R; \R^{d+1})$,\linebreak $v_0 \in C_b(\R^d \times \R)$ and $R_0 \in C_b([0,T] \times \R^d \times \R)$. We also consider, for $1 \leq i \leq d$, solutions\linebreak $v_i  \in C^{1,2,2}((0,T] \times \R^d \times \R) \cap C_b([0,T] \times \R^d \times \R)$ to
\begin{equation}\label{eq:lin_berstein_2}
 \begin{cases}
 \begin{aligned}
  \partial_t v_i(t,x,y) - & \tr\left(A(x) D^2_x v_i(t,x,y)\right) - \nu \partial_y^2 v_i(t,x,y) \\
  & \quad + b(t,x,y) \cdot \nabla v_i(t,x,y) = \tr\left(A_i(x) D_x^2 v(t,x,y) \right) + R_i(t,x,y)
  \end{aligned}\quad \textnormal{in } Q_T, \\
  v_i(0,\cdot,\cdot) = v_0^i \quad \textnormal{in } \R^d \times \R,
 \end{cases}
\end{equation}
for $A_i = \partial_{x_i} A$, $v_0^i \in C_b(\R^d \times \R)$ and $R_i \in C_b([0,T] \times \R^d \times \R)$. The following lemma constitutes the core of Bernstein's method for proving gradient bounds, adapted to the setting of \cref{section:hjb}.

\begin{lem}\label{lem:bernstein}
 Let $v \in C^{1,2,2}((0,T] \times \R^d \times \R) \cap C_b([0,T] \times \R^d \times \R)$ be a solution to \eqref{eq:lin_berstein_1} such that $\partial_y v \in C_b([0,T] \times \R^d \times \R)$ and define $v_i \colon [0,T] \times \R^d \times \R$ for $1 \leq i \leq d$ by
 \[
  v_i(t,x,y) \triangleq \partial_{x_i} v(t,x,y).
 \]
 Assume that $v_i \in C^{1,2,2}((0,T] \times \R^d \times \R) \cap C_b([0,T] \times \R^d \times \R)$ is a solution to \eqref{eq:lin_berstein_2} with $v_0^i = \partial_{x_i} v_0$ for each $1 \leq i \leq d$, that the diffusion matrix $A$ satisfies \ref{h:diffusion} and that there exist $K_0, \, K_1, \, K_2 \geq 0$ such that
 \begin{align*}
  \norm{v}{\infty} & \leq K_0, \\
  \norm{R_0}{\infty} & \leq K_1\left(1 + \norm{\nabla_x v}{\infty}^2 \right), \\
  \sum_{i=1}^d \norm{R_i}{\infty} & \leq K_2\left(1 + \norm{\nabla_x v}{\infty} \right) + K_1 \norm{\nabla_x v}{\infty}^2.
 \end{align*}
 Then
 \[
  \norm{\nabla_x v}{\infty} \leq C \left(1 + K_2 + \norm{\nabla_x v_0}{\infty} \right)
 \]
 for some $C >0$ depending only on $\sigma_0$, $\norm{DA}{\infty}$, $K_0$, $K_1$ and $d$.
\end{lem}
\begin{proof}
 Set
   \[
    V(t,x,y) \triangleq \frac{1}{2} \phi(v(t,x,y)) \module{\nabla_x v(t,x,y)}^2 - \eta \left(\langle x \rangle + \langle y \rangle  \right),
   \]
   where $\phi \in C^2\left([-K_0,K_0]\right)$ will be fixed below, $\langle z \rangle \triangleq \sqrt{1 + \module{z}^2}$ and $\eta > 0$. Multiplying by $v_i \phi(v)$ in \eqref{eq:lin_berstein_2} and summing over $1 \leq i \leq d$, we deduce that
   \begin{equation}\label{eq:bernstein_1}
   \begin{split}
    \Lpazo V & = \phi(v) \sum_{i=1}^d \left( v_i \left(R_i + \tr \left(A_i D_x^2 v \right) \right) - \left \langle A \nabla_x v_i, \nabla_x v_i \right \rangle  - \nu \module{\partial_y v_i}^2 \right) \\
    & \quad + \phi'(v) \left( \frac{1}{2} \module{\nabla_x v}^2 R_0 - 2 \sum_{i=1}^d v_i \left(\left \langle A \nabla_x v, \nabla_x v_i \right \rangle + \nu \partial_y v \partial_y v_i \right) \right) \\
    & \quad - \frac{1}{2} \phi''(v) \module{\nabla_x v}^2 \left( \left \langle A(x) \nabla_x v, \nabla_x v \right \rangle + \nu \module{\partial_y v}^2 \right)  - \eta Q
   \end{split}
   \end{equation}
   in $Q_T$, where
   \begin{gather*}
    \Lpazo \psi \triangleq \partial_t \psi - \tr \left(A(x) D_x^2 \psi \right) - \nu \partial_y^2 \psi + b(t,x,y) \cdot \nabla \psi, \\
    Q\triangleq \Lpazo \left( \langle x \rangle + \langle y \rangle \right).
   \end{gather*}
   Since $v$ and $\nabla_x v$ are bounded, we have
   \[
    \lim_{\module{(x,y)} \to + \infty} V(t,x,y) = \lim_{\module{(x,y)} \to + \infty} \frac{1}{2} \phi(v(t,x,y)) \module{\nabla_x v(t,x,y)}^2 - \eta \left(\langle x \rangle + \langle y \rangle  \right) = - \infty
   \]
  so that there exists $(\bar t, \bar x ,\bar y) \in [0,T] \times \R^d \times \R$ such that
   \[
    M_\eta \triangleq \sup_{(t,x,y) \in [0,T] \times \R^d \times \R} V(t,x,y) = V(\bar t, \bar x, \bar y).
   \]
   We first consider the case where $\bar t > 0$. From the first and second-order optimality conditions and assuming that $\phi > 0$, we have $\Lpazo V(\bar t, \bar x, \bar y) \geq 0$ and
   \begin{equation}\label{eq:bernstein_2}
   \begin{gathered}
     \sum_{i=1}^d v_i \nabla_x v_i = - \frac{\phi'(v)}{2 \phi(v)} \module{\nabla_x v}^2 \nabla_x v + \frac{\eta}{\phi(v) \langle \bar x \rangle} \bar x, \\
     \sum_{i=1}^d v_i \partial_y v_i =  - \frac{\phi'(v)}{2 \phi(v)} \module{\nabla_x v}^2 \partial_y v + \frac{\eta}{\phi(v) \langle \bar y \rangle} \bar y
   \end{gathered}
   \end{equation}
  at $(\bar t, \bar x, \bar y)$. Substituting \eqref{eq:bernstein_2} into \eqref{eq:bernstein_1}, we obtain
  \begin{equation}\label{eq:bernstein_3}
   \begin{split}
    0 & \leq \sum_{i=1}^d \left( v_i \left( R_i + \tr \left(A_i(x) D_x^2 v \right) \right) - \left \langle A(x) \nabla_x v_i, \nabla_x v_i \right \rangle \right) + \frac{1}{2} \frac{\phi'(v)}{\phi(v)} \module{\nabla_x v}^2 R_0 \\
    & \quad  + \left( \left(\frac{\phi'(v)}{\phi(v)} \right)^2 - \frac{\phi''(v)}{2 \phi(v)} \right)  \module{\nabla_x v}^2 \left( \left \langle A(x) \nabla_x v, \nabla_x v \right \rangle  + \nu \module{\partial_y v}^2 \right) + O(\eta)
   \end{split}
  \end{equation}
   at $(\bar t, \bar x, \bar y)$, where the term $O(\eta)$ is uniform since $\nabla v$ and $Q$ are bounded.
   Observe that
   \begin{align*}
    \module{\sum_{i=1}^d v_i \tr \left(A_i(x) D_x^2 v \right) } \leq \module{\nabla_x v} \norm{DA}{\infty} \module{D^2_x v} \leq \frac{\sigma_0^2}{2} \module{D^2_x v}^2 + \frac{\norm{DA}{\infty}^2}{2 \sigma_0^2} \module{\nabla_x v}^2,
   \end{align*}
   and, using \ref{h:diffusion},
   \begin{align}
    \sum_{i=1}^d \left \langle A(x) \nabla_x v_i, \nabla_x v_i \right \rangle & \geq \sigma_0^2 \sum_{i=1}^d \module{\nabla_x v_i}^2 = \sigma_0^2 \module{D^2_x v}^2, \label{eq:bernstein_4}
   \end{align}
   so that
   \begin{equation}\label{eq:bernstein_5}
    \sum_{i=1}^d \left( v_i \tr \left(A_i(x) D^2_x v \right) - \left \langle A(x) \nabla_x v_i, \nabla_x v_i \right \rangle \right) \leq \frac{\norm{DA}{\infty}^2}{2 \sigma_0^2} \module{\nabla_x v}^2.
   \end{equation}
   Moreover, notice that
   \begin{gather}
    \module{\sum_{i=1}^d v_i R_i} \leq \module{\nabla_x v} \left( K_2 \left(1 + \norm{\nabla_x v}{\infty}\right) + K_1 \norm{\nabla_x v}{\infty}^2 \right), \label{eq:bernstein_6} \\
    \left \langle A(x) \nabla_x v, \nabla_x v \right \rangle  + \nu \module{\partial_y v}^2 \geq \sigma_0^2 \module{\nabla_x v}^2. \label{eq:bernstein_7}
   \end{gather}
    We now fix $\phi$. For $\lambda > 0$, set
    \[
     \xi(s) \triangleq e^{\lambda(s - K_0)}, \qquad \phi(s) \triangleq \exp\left(\int_{-K_0}^s \xi(\tau) \mathrm{d}\tau \right) \qquad \textnormal{for all } s \in [-K_0,K_0],
    \]
    so that $\xi = \frac{\phi'}{\phi}$, $e^{-2\lambda K_0} \leq \xi \leq 1$ and $1 \leq \phi \leq e^{2K_0}$ on $[-K_0,K_0]$.
    Since
    \[
     \lim_{\eta \to 0} M_\eta = M_0 \triangleq \sup_{Q_T} \frac{1}{2} \phi(v) \module{\nabla_x v}^2
    \]
    and
    \[
     M_\eta \leq \frac{1}{2} \phi(v(\bar t, \bar x, \bar y)) \module{\nabla_x v(\bar t, \bar x, \bar y)}^2,
    \]
    we have
    \begin{equation}\label{eq:bernstein_8}
     \norm{\nabla_x v}{\infty}^2 \leq 2 M_0 \leq e^{2K_0} \module{\nabla_x v(\bar t, \bar x, \bar y)}^2 + 2 \left(M_0 - M_\eta \right).
    \end{equation}
    Combining \eqref{eq:bernstein_3}, \eqref{eq:bernstein_5}, \eqref{eq:bernstein_6}, \eqref{eq:bernstein_7}, \eqref{eq:bernstein_8}, the bound on $R_0$ and the fact that $\frac{\phi''}{\phi} = \xi' + \xi^2$, we deduce that
    \begin{equation}
    \begin{split}
    & \frac{1}{2}\sigma_0^2 \left(\xi'(\bar s) - \xi^2(\bar s) - \frac{K_1 e^{2K_0}}{\sigma_0^2} \xi(\bar s) \right) \module{\nabla_x v(\bar t, \bar x, \bar y)}^4 \\ & \qquad \leq \left( \frac{\norm{DA}{\infty}^2}{2 \sigma_0^2} + \frac{K_1}{2} \right) \module{\nabla_x v(\bar t, \bar x, \bar y)}^2 \\ & \qquad \quad + \module{\nabla_x v(\bar t, \bar x, \bar y)} \left(K_2 \left(1 + \norm{\nabla_x v}{\infty}\right) + K_1 \norm{\nabla_x v}{\infty}^2 \right) + o(1),
    \end{split}
    \end{equation}
    where $\bar s \triangleq v(\bar t, \bar x, \bar y)$ and $o(1) \to 0$ as $\eta \to 0$. Since
    \[
     \xi'(s) - \xi^2(s) - \frac{K_1 e^{2K_0}}{\sigma_0^2} \xi(s) = \xi(s) \left(\left(\lambda - \frac{K_1e^{2K_0}}{\sigma_0^2} \right) - \xi(s) \right) \geq  \xi(s) \left(\lambda - \frac{K_1e^{2K_0}}{\sigma_0^2}  - 1 \right)
    \]
    for $s \in [-K_0,K_0]$ and $\xi \geq e^{-2\lambda K_0}$, we obtain for $\lambda = 2 + \frac{K_1e^{2K_0}}{\sigma_0^2}$, using also \eqref{eq:bernstein_8}, that
    \[
     \begin{aligned}
     \frac{1}{2}\sigma_0^2 e^{-2\lambda K_0} \module{\nabla_x v(\bar t, \bar x, \bar y)}^4 & \leq \left( \frac{\norm{DA}{\infty}^2}{2 \sigma_0^2} + \frac{K_1}{2} + e^{K_0} K_2 \right) \module{\nabla_x v(\bar t, \bar x, \bar y)}^2 \\
     & \quad + K_2 \module{\nabla_x v(\bar t, \bar x, \bar y)} + e^{2K_0} K_1 \module{\nabla_x v(\bar t, \bar x, \bar y)}^3 + o(1).
     \end{aligned}
    \]
    If $\module{\nabla_x v(\bar t, \bar x, \bar y)} \geq 1$, dividing by $\module{\nabla_x v(\bar t, \bar x, \bar y)}^3$, we deduce that
    \[
     \module{\nabla_x v(\bar t, \bar x, \bar y)} \leq C_3 (1 + K_2) + o(1),
    \]
    where $C_3 > 0$ depends only on $\sigma_0$, $\norm{DA}{\infty}$, $K_0$ and $K_1$, and this estimate also holds if $\module{\nabla_x v(\bar t, \bar x, \bar y)} < 1$, provided that $C_3 \geq 1$. Hence
    \[
      M_\eta \leq \frac{1}{2} e^{2K_0} \module{\nabla_x v(\bar t, \bar x, \bar y)}^2 \leq \frac{1}{2} e^{2K_0} \left( C_3(1 + K_2) + o(1)\right)^2.
    \]
    In addition, in the case $\bar t = 0$, we directly obtain $M_\eta \leq \frac{1}{2} e^{2K_0} \norm{\nabla_x v_0}{\infty}^2$.
    Since
    \[
     \lim_{\eta \to 0} M_\eta = M_0 \geq \frac{1}{2} \norm{\nabla_x v}{\infty}^2,
    \]
    we conclude that
    \[
      \norm{\nabla_x v}{\infty} \leq e^{K_0} \max\left\{C_3(1 + K_2), \norm{\nabla_x v_0}{\infty} \right\},
    \]
    which yields the result.
\end{proof}
\end{appendices}

\paragraph{Acknowledgment.} The authors are grateful to Beno\^it Bonnet-Weill for his insight regarding the proof of the risk-averse Pontryagin maximum principle of \cref{section:PMP_gen} and to Ziad Kobeissi for valuable discussions about Bernstein's method. The Agence Nationale de la Recherche (grant ANR-22-CE48-0006) provided funds to assist the authors with their research.

\paragraph{Use of large language models (LLMs).} Anthropic's Claude Opus~5 was used during the preparation of this work to review the language and the mathematical arguments. All statements and proofs were written by the authors and submitted to the LLM for review once completed. In \cref{section:hjb,section:bernstein}, the LLM was additionally used to help track the dependence of the constants on the data in the authors' proofs. The arguments themselves are unchanged but this more careful bookkeeping turned the authors' preliminary non-explicit bound into the $O(1/\epsilon)$ bound on the Lipschitz constant in \cref{thm:main}-\ref{item:main_3}. The authors verified and edited all output and take full responsibility for the content of this work.

\bibliographystyle{abbrv}
\bibliography{ref}
\end{document}